\documentclass[12pt]{article}

\usepackage{grundgesetze}
\usepackage[hang,splitrule]{footmisc}
\usepackage{textcomp}
\usepackage[latin9]{inputenc}
\usepackage{amssymb, stackengine}
\usepackage{amsfonts}
\usepackage{amsmath}
\usepackage{eurosym}
\usepackage[nointegrals]{wasysym}
\usepackage{amsmath}
\usepackage{mathrsfs}
\usepackage{amstext}
\usepackage[polutonikogreek, english]{babel}
\usepackage{amssymb}
\usepackage{begriff}
\usepackage[nottoc]{tocbibind}
\usepackage{latexsym}
\usepackage{graphics}
\usepackage{graphicx}
\usepackage{wrapfig}
\usepackage{color}
\usepackage{titlesec}
\usepackage{xcolor}
\usepackage{natbib}
\usepackage{tikz}
\usepackage{tikz-cd}
\usepackage[T1]{fontenc}
\usepackage{cjhebrew}
\usepackage{amsthm}
\usepackage{yfonts}
\usepackage{fontawesome}
\usepackage{tipa}
\usepackage{fge}
\usepackage{longtable}
\usepackage{hyperref}

\makeatletter

\numberwithin{equation}{section}
\begin{document}

\title{Frege's Definition of Real
Numbers is Consistent}
\author{Marco Panza \\
Chapman University \\ IHPST - CNRS, and Univ. of Paris 1 \\}
\maketitle

\begin{abstract}
\noindent The second and third volumes of \textit{Grundgesetze} were intended to include a definition of the real numbers based on the same underlying formal system as that used for the definition of the natural numbers. Just before the publication of the second volume, however, Frege received Russell's letter informing him of the infamous paradox. This paradox undermines the entire system and, despite Frege's (unsuccessful) attempt to resolve it, led him to abandon the project.

What remains is the formal definition of domains of magnitudes, presented in the second volume, along with a general indication that real numbers were to be defined as ratios over such domains. The definition of domains of magnitudes relies on Basic Law V and employs a highly permissive rule for substituting (Roman) function-letters with (Roman) function-markers and vice versa---a rule we now recognize as equivalent to full second-order comprehension. This renders the system formally inconsistent.

I show that all of Frege's impredicative uses of this substitution rule are, in fact, dispensable, thereby yielding a reformulation of his definition within a suitable predicative and consistent second-order system. 

In the absence of any precise indication from Frege regarding how to proceed with the definition of real numbers, I then explore the possibility of completing this definition within the same predicative (and consistent) framework, or within some other akin systems.
\end{abstract}

\pagebreak

\noindent More than forty years ago, in his seminal work (\citeyear{w83}), C.~Wright proposed a consistent strategy to vindicate Frege's definition of natural numbers. This proposal marked the beginning of a broad and influential research program---known as the neo-logicist (also referred to as `Neo-Fregean' or `abstractionist') program---which encompasses both mathematical (or logical) and philosophical aspects. This program was further developed in various works, notably those collected in \cite{Hale&Wright2001}, and continues to be the subject of extensive discussion, critique, and appreciation. Its formal culmination is a second-order theory now known as Frege Arithmetic (hereafter $\mathsf{FA}$).

In his most common formulation, this theory is obtained by:
\begin{description}
\item \textit{i}) Replacing Frege's original formal system---based on the duality of objects and functions---with a predicate system of full second-order logic, incorporating both monadic and dyadic second-order variables (where Frege's terms are replaced by formulas)\footnote{In what follows, I will use the adjective `predicate' (not to confused with `predicative') to allude to this crucial shift from Frege's term-based system to a modern formula-based system.\label{ft.Pred}};
\item \textit{ii}) Omitting Frege's Basic Law V (hereafter BLV), and consequently, his terms for value-ranges or extensions (which, in Frege's terminology, are the value-ranges of those particular functions identified with first-level concepts or relations);
\item \textit{iii}) Introducing, in place of BLV, a single proper axiom---now known as Hume Principle (hereafter HP)---which shares the same logical form as BLV, renders, within the new logical framework, a pair of theorems that Frege originally derived from BLV, and enables the formation of appropriate terms to denote numbers of concepts (where Frege had instead used extension-terms).
\end{description}

This revised framework is provably consistent. Within it, Frege's definition of the successor relation over the whole domain of objects can be reformulated, and zero can be defined as the number of the concept\footnote{Throughout, I use $\left[x: \varphi\right]$' and $\left[x,y: \psi\right]$' to designate, respectively, the concept of being an object satisfying the formula $\varphi$' and the relation holding between pairs of objects satisfying the formula $\psi$'.} $\left[x:x \neq x\right]$---i.e., the concept of being distinct from oneself. This enables the definition of natural numbers as those numbers of concepts that stand in the ancestral of the successor relation to this initial number, thereby allowing the derivation of suitable \textit{aliases} of Peanos second-order axioms. This result is commonly referred to as the Frege Theorem, for its proof relies on a reformulation of Frege's own derivation of (his version of) these axioms.

Despite its divergence from Frege's original system, this new framework preserves the core of Frege's foundational insights into the nature of natural numbers. Indeed, Frege's original system can be reconstructed within this framework, given certain assumptions that are Fregean in spirit and do not compromise the relevant proofs. Accordingly, I shall adopt this framework in what follows.

However, adopting this framework is not sufficient to ensure that the strategy employed by neo-logicists to vindicate Frege's definition of natural numbers can be successfully extended to his envisaged definition of real numbers. This latter definition was broadly outlined at the end of Part III.1 of the \textit{Grundgesetze}---included in the second volume of the treatise (\citealt{FregeGG}, III.1.\textit{f-g}, \S\S~II.156-164)---and only partially developed in the subsequent Part III.2, which concludes this same volume (\textit{ibid.}, III.2, \S\S~II.165-245).\footnote{Frege uses Roman numerals to label both the three parts of his treatise and its two volumes: Part I is entirely contained in Volume I; Part II spans both volumes; Part III is entirely contained in Volume II. Subparts and sections (which I will indicate using the symbol `\S') are labeled with Arabic numerals, and the numbering of sections restarts in Volume II. I consequently use `\S~II.156' to refer to Section 156 of Volume II, and `Part III.1' or, shortly, `III.1' to refer to Subpart 1 of Part III. The same applies to other sections and subparts.} Presumably, Frege intended to complete his definition in a third projected volume, which was never published. Just prior to the release of the second volume, he received Russell's letter revealing the infamous paradox. This paradox undermines the entire system upon which Frege's definitions of both natural and real numbers were based. After an unsuccessful attempt to address the paradox in the \textit{Nachwort} of the second volume, Frege ultimately abandoned the project.

The outline provided at the end of Part III.1 makes it clear that the strategy neo-logicists apply to the case of natural numbers cannot be extended to that of real numbers. There are several reasons for this. The most fundamental of them are the following: 
\begin{description}
\item \textit{iv}) This strategy relies entirely on the possibility---already mentioned in point (\textit{iii})---of replacing the extension-terms used by Frege to denote numbers of concepts with alternative terms that directly denote these numbers as HP-\textit{abstracta}, thereby avoiding any appeal to value-ranges or extensions, and consequently to BLV; 
\item \textit{v}) These new terms, governed by HP, are not suitable for replacing the value-range terms that appear in the initial fragment of Frege's definition of real numbers, as developed in Part III.2 of the \textit{Grundgesetze}
\end{description}

Appealing to HP is therefore neither sufficient nor necessary for consistently reformulating this fragment of the definition. Three alternative strategies may be considered for this purpose: one may either replace Frege's relevant value-range terms with appropriate predicates; or conceive a substitute for BLV entirely distinct from HP; or, finally, one may suitably restrict either the relevant comprehension schema or BLV itself, and show that this allows for the use of those value-range terms that are indispensable for the task. A proposal for pursuing the first strategy has been put forward in \cite{PanzaBoccuniRN}. To the best of my knowledge, no attempt has been made to pursue the second. The aim of the present paper is to suggest a way to pursue the third.

\section{Reals as Ratios of Magnitudes\label{Sect.RRM}}

The advantage of this third strategy over the other two lies in its greater fidelity to Frege's original approach. To appreciate this more fully, some further remarks are in order.

Frege's proposal was to define real numbers as ratios of magnitudes, thereby identifying them directly with measures of magnitudes. He did not, however, offer a proper definition of magnitudes themselves, nor did he attempt to identify them with specific objects or relations. Instead, he provided a structural definition of domains of magnitudes, which is fully developed in \S\S~II.165-198 of Part III.2.

This definition aims to specify a structure that the objects falling under a (first-level) concept must instantiate for the extension of that concept to qualify as a domain of magnitudes. Crucially, this structure is not conceived as a purely algebraic system. The definition requires that only extensions of (first-level) binary relations---functioning as permutations over an underlying domain of objects---fall under a concept whose extension is a domain of magnitudes. This ensures that the elements of such a domain possess a specific nature, which is independent of the relations they are required to bear to one another.

This non-algebraic approach is essential and unavoidable for Frege's purpose. Indeed:
\begin{description}
\item \textit{vi}) The relevant structure must be additive, and its definition requires the presence of additive inverses and an additive identity;
\item \textit{vii}) In Frege's view, ensuring sufficient generality requires that the definition of the structure avoid imposing the existence of the identity and implicitly defining addition;
\item \textit{viii}) Addition and identity are instead derived from the logical properties of binary functional relations.
\end{description}

Having provided this definition, Frege devotes \S\S~II.199-244 to proving that positive classes and their domains---which are just domains of magnitudes (as will be clarified below)---satisfy the Archimedean condition and that the additive operation on them is commutative (which is not explicitly required by the definition itself). Then, he concludes the volume with the brief \S~II.245, where he outlines the tasks to be addressed to complete the definition of real numbers. Among other things, he writes (\citealt{FregeGG}, \S~II.245; \citeyear{FregeGG}, p.~243$_2$):
\begin{quote}
The next task will now be to show that there is a positive class, as indicated in \S~164. This will open the possibility of defining the real number as a ratio of magnitudes
of a domain that belongs to a positive class. 
\end{quote}

As will become clear in what follows, by referring to a ``positive class'', Frege implicitly means a nonempty such class. The existence of a nonempty positive class immediately entails the existence of its domain, which, in Frege's terminology, is a nonempty domain of magnitudes. The first task, then, is to prove the existence of such a positive class, and, by consequence, of its domain; the second is to define real numbers as ratios on it---or more precisely, as will also be clarified later, on any such domain.

Regarding the first task, Frege refers the reader to \S~II.164 of his treatise. In this \S, he informally sketches the required existence proof by outlining a method for constructing a numerical instance of a nonempty positive class. I will return to this proof in \S~\ref{EDM} below. For now, it is sufficient to note that this proof presupposes the existence of natural numbers and is essentially independent of the preceding definition of domains of magnitudes and of the results established in \S\S~II.199---244. To clarify this point, a comparison with the case of natural numbers is instructive.

After defining the natural numbers and while proving his version of the Peano axioms, Frege shows that for any such number, it is possible to define---on the basis of that very number---an appropriate concept whose number is also a natural number, functions as the successor of the former, and is distinct from it as well as from any preceding natural number. By granting that defining a number as the number of an explicitly identified concept\footnote{That is, a concept designated by an appropriate expression explicitly displayed and constructed from already given terms.} is \textit{ipso facto} sufficient to guarantee its existence, and taking zero to exist since it is the number of the concept $\left[x:x \neq x\right]$, it follows immediately that all natural numbers exist. The existence proof for natural numbers thus coincides with the proof that they satisfy the conditions characterizing them---namely, Peano axioms.

Nothing comparable can be done to prove the existence of nonempty positive classes and domains of magnitudes, and, consequently, of the real numbers: their existence does not follow from the fact that these numbers satisfy the conditions that characterize them as such---namely, the axioms of a totally ordered and Dedekind-complete field. When real numbers are identified---or encoded---with specific entities defined in terms of other objects already assumed to exist (as in Dedekind's constructions \text{via} cuts or in Cantor's one \text{via} Cauchy sequences of rationals), their existence is typically taken to be guaranteed by their very definition. Conversely, when they are identified with the elements of the structure of totally ordered and Dedekind-complete fields, their existence is generally considered to require proof through the construction of an instance of such a field. Frege's definition occupies, as it were, an intermediate position between these two approaches.

The structure of a nonempty domain of magnitudes is that of an additive, totally ordered, and Dedekind-complete group. That of a nonempty positive class is that of the positive semigroup of such a group. To prove the existence of such a domain or class, Frege proposes constructing a particular instance: what he sketches in \S~II.164 is precisely the construction of such an instance. Since real numbers are to be defined as ratios within a domain of magnitudes, he would presumably have regarded their existence as ensured by that of such domains. 

I say `presumably' because Frege provides no explicit indication of how to carry out the second task, nor of how to ensure the existence of real numbers. Completing this part of the definition thus depends on more or less plausible speculations based on a few scattered hints in his writings.

The main aims of my paper are as follows. In \S~\ref{FDDM}, I will show how Frege's definition of domains of magnitudes can be rendered within a consistent framework,\footnote{By `consistent definition', as used both in the title and throughout the paper, I mean, of course, a definition formulated within a consistent framework.} remaining as close as possible to the original, to the point of suggesting that the rendering is nothing more than a locally amended version of Frege's original definition. In \S~\ref{EDM}, I will examine how the existence of nonempty domains of magnitudes might be established---by constructing an appropriate instance of them---within this consistent framework or within a suitable extension of it. Also, I will discuss whether such an existence proof is actually required. Finally, in \S~\ref{Sect.RN}, I will propose a way to define real numbers as ratios over such domains, in in keeping with what Frege might plausibly have envisaged. To better contextualize these tasks, I will begin in \S~\ref{Sect.AA} with a brief overview of alternative approaches to defining real numbers from a Fregean perspective.

Before proceeding, a further proviso is necessary. It is far from my intention to claim that the approach developed here constitutes a vindication of Frege's logicist program for real numbers, and, consequently, an extension of the neo-logicist program to them. I have elsewhere (in \citealt{PanzaSereniFC} and \citealt{PanzaBoccuniRN}) questioned whether Frege's proposed definition of real numbers genuinely reflects a logicist intent, at least as that intent is commonly understood. \textit{A fortiori}, I do not consider my reformulation of this definition to reflect such an intent either. More than that, I have even questioned---on several occasions, and will continue to do so in a forthcoming book---that Frege's definition of natural numbers, and thus his entire foundational program, genuinely embodies a logicist purpose. Furthermore, I do not regard HP, in any of its formulations, as an analytic principle (according again to the usual notion of analyticity at work in the discussion on this matter), and I therefore do not subscribe to the view that $\mathsf{FA}$ provides the mathematical basis for a genuinely logicist foundation of arithmetic. The fact that this paper does not engage with these complex issues should not be taken as a tacit endorsement of the view that the results presented here contribute to the cause of logicism or neo-logicism in any of their forms. The philosophical significance of these results---if any---I believe lies elsewhere, and will be shortly addressed in the concluding \S~\ref{Conc}.

\section{Alternative Options\label{Sect.AA}}

This significance will become clearer when considered alongside a brief overview of the alternative strategies that, to the best of my knowledge, have been proposed for defining real numbers within a broadly Fregean framework, while preserving consistency.

The first strategy dates back to Hilbert and Bernays (\citeyear{HilbertBernays1934}), specifically to \S~C of Supplement IV to the second volume. The idea is to define real numbers within second-order arithmetic by adapting Frege's sketch of an existence proof for nonempty domains of magnitudes.

Although Hilbert and Bernays do not suggest any connection to Frege's work, a close look at their definition reveals clear similarities with the core ideas underlying Frege's sketch. In their approach, real numbers are directly defined, \textit{mutatis mutandis}, as elements of Frege's arithmetical instance of his additive structure, upon which a suitable multiplication can then be defined. A similar idea is proposed by F. von Kutschera (\citeyear{Kutschera1966}), and I have myself presented a simplified version in (\citeyear{PanzaSC}). In its most developed form (see \citealt{Panza2026}, chapter 11), real numbers are encoded as pairs consisting of a natural number $\mathbf{n}$ and an infinite property $\mathbf{N}$ of natural numbers---that is, a first-level property satisfied by infinitely many such numbers. These pairs mimic a bicimal expansion. They are implicitly defined within an extension of $\mathsf{FA}$ by means of an appropriate abstraction principle. While this approach employs Fregean tools, the definition is fundamentally non-Fregean, as it treats real numbers as arithmetical objects rather than as measures of magnitudes.

The same holds for the strategy proposed by S. Shapiro (\citeyear{Shapiro2000a}), although in this case the reference to Frege is explicit. Shapiro also begins with $\mathsf{FA}$, but proceeds in a markedly different direction, introducing three successive abstraction principles. These are designed to define: integer numbers, as the \textit{abstract}a of the first principle applied to natural numbers; rational numbers, as the  \textit{abstracta} of the second principle applied to integer numbers; real numbers, as suitable \textit{abstracta} of the third principle applied to appropriate properties of rational numbers. The resulting definition mimics Dedekind's construction via cuts, but is carried out using Fregean tools. As Shapiro himself acknowledges, however, these tools are employed within a perspective that is deeply non-Fregean.

A closer alignment with Frege's original approach informs another strategy, proposed by B. Hale (\citeyear{Hale2000}) and anticipated in a typewritten manuscript by D.~Scott presenting his 1958 lectures at the University of Chicago (\citeyear{Scott1958}). The idea here is to provide an algebraic and quasi-set-theoretical definition of the structure of positive domains of magnitudes, conceived as totally ordered and complete additive semigroups. An abstraction principle, inspired by Euclid's definition of proportionality (\textit{Elements}, Book V, Def. 5)\label{p.Eucl}, is then used to define positive real numbers as ratios within any instance of such a structure. This is done in such a way that any ratio defined within any instance of the structure is identified with a ratio on any other instance, thereby ensuring cross-instance identity of ratios.

A fourth strategy has been proposed independently, with some notable differences, by F.~Boccuni and myself in (\citeyear{PanzaBoccuniRN}), and by P.~Roeper in (\citeyear{Roeper2020}). As briefly mentioned above, this approach closely follows Frege's original definition of domains of magnitudes, avoiding contradiction by eliminating extensions and replacing them with first- or higher-level properties and relations, treated directly within a suitable higher-order framework. An appropriate abstraction principle is then used to define real numbers as ratios over these domains. Structurally, this yields a definition that remains very close to Frege's original, with the crucial difference that neither magnitudes nor their domains are intended to be genuine objects, and that the framework requires not only second-order but also higher-order logic (though without higher-order comprehension, in the case of Boccuni's and my proposal)\footnote{ Among other differences between Boccuni's and my definition and Roeper's, one concerns the abstraction principle used to move from domains of magnitudes to ratios defined over them. In the former case, this principle is formulated as a suitable variant of Euclid's definition of proportionality. Roeper, by contrast, proposes to take the ratio of two magnitudes $\mathbf{R}$ and $\mathbf{S}$ in a domain to be the same as the ratio of two magnitudes $\mathbf{R}'$ and $\mathbf{S}'$ in another (or the same) domain if and only if there exists an injective, additive, and odd function $f$---that is, an appropriate isomorphism---such that $\mathbf{R}' = f(\mathbf{R})$ and $\mathbf{S}' = f(\mathbf{S})$.
When domains of magnitudes are defined in accordance with Frege's indications---by replacing extensions of first-level relations with the relations themselves---they correspond, as noted above, to totally ordered and Dedekind-complete additive groups of permutations (more on this below). It is then straightforward to show (using arguments that mirror elementary techniques from real analysis) that if $\mathbf{R}$, $\mathbf{S}$, $\mathbf{R}'$, and $\mathbf{S}'$ belong to the positive parts of the respective groups, Roeper's condition is equivalent to Euclid's proportionality condition, according to which $\mathbf{R} : \mathbf{S} = \mathbf{R}' : \mathbf{S}'$ if and only if $n\mathbf{R}<m\mathbf{S} \Leftrightarrow n\mathbf{R}'<m\mathbf{S}'$ for all natural numbers $n$ and $m$ (more on this, later, too). Mathematically speaking, Roeper's abstraction principle is, thus, equivalent to the more usual one adopted by Boccuni and myself---and vice versa. Although Roeper's formulation may be closer to Frege's idea of using bijections between concepts in the definition of natural numbers, in the present context (where the elements of the relevant groups are first-level relations), this approach requires expressing the relevant isomorphism via a second-level relation rather than a first-level one. Nevertheless, Roeper's abstraction principle functions analogously to ours, in that it enables the transition from relations to objects in the passage from magnitudes to real numbers.}.

The departure from Frege's idea of treating mathematical entities as genuine objects, in this fourth strategy, applies only to magnitudes and their domains---which Frege identifies with appropriate extensions of first-level relations and concepts---and not to real numbers. However, this is not sufficient to render the definition fully faithful to Frege's original. That said, there is no doubt that it remains significantly closer to Frege's approach than the definitions resulting from the other three strategies discussed above.

\section{Frege's Definition of Domains of Magnitudes in a Consistent Setting\label{FDDM}}

After these preliminaries, it is time to turn to my first main task: restating Frege's definition of domains of magnitudes within a consistent framework, while remaining as close as possible to the original. The core idea is to reformulate this definition within a system of predicative dyadic second-order logic, enriched by an appropriate (unrestricted) version of BLV. By predicative dyadic second-order logic, I mean a system that includes a predicative form of comprehension---namely, two comprehension axiom schemas for monadic and dyadic predicates, respectively---where the comprehension formulas are required not to involve second-order quantification.

The very purpose of restating any definition or proof that Frege developed within his own formal system (in its most mature form, as presented in the \textit{Grundgesetze}) using a system of predicate logic---whether first- or higher-order---requires significant adjustments. These are necessary to translate Frege's functional language, in which statements are expressed through appropriate terms (see \citealt{CadetPanza} for a detailed account), into the predicate language of such a logical system. This is the transformation referred to in point (\textit{i}) above. While these adjustments are substantial in many respects, I will not dwell on them here. Instead, I will follow a common practice in contemporary Fege scholarship by referring directly to Frege's original definition of domains of magnitudes as if it had already been reformulated within such a framework.

With this proviso in place, we might say that accomplishing this task implicitly shows that Frege's implicit but pervasive appeals to impredicative comprehension throughout his definition are, in fact, dispensable. However, this claim conceals an important aspect of the matter---one that explains why it would have been difficult for Frege to conceive of the possibility of formulating his definition in the way I propose (aside from the aforementioned adjustments). Recognizing this difficulty is crucial, as overlooking it might lead one to believe that Frege deliberately chose to operate within an impredicative framework in order to enhance the deductive power of his system.

To have envisioned this alternative, Frege would have needed to recognize the non-innocence of his substitution rule for (Roman) function-letters and (Roman) function-markers. Acknowledging this would have had implications for his (intensional) conception of a function as an unsaturated expression (as I have argued in \citeyear{Panza2015}). Moreover, he would have had to realize that this rule is just as responsible for the contradiction as BLV itself, namely that the contradiction arises not from BLV alone, but from its conjunction with this substitution rule. Crucially, he would have needed not only to question the rule rather than BLV, thereby modifying his system at a more fundamental (and arguably purely logical) level, but also to see that restricting the substitution rule to function-markers free from second-order quantification---thus aligning it with predicative comprehension---would have preserved the consistency of his system. In short, he would have had to grasp the very notion of comprehension, which was entirely absent from his conceptual framework.

But there is more. To conceive of the possibility of reformulating his definition as I propose, Frege would also have had to accept not defining domains of magnitudes, real numbers, or positive classes by explicitly specifying appropriate concepts, but rather by identifying them with the objects satisfying certain open formulas.\label{p.ODRTC} This would have required assigning a central role in his system to analogues of our predicate\footnote{See footnote \ref{ft.Pred}, above.} formulas, which in fact, play no role in his original framework.

Setting these differences aside, the definition that follows of domains of magnitudes is essentially Frege's original one.

\subsection{The Predicative System\label{Sect.GP}}

Within a system of second-order logic that includes both monadic and dyadic second-order variables, Frege's substitution rule can be rendered as two axiom-schemas of full comprehension with parameters, respectively, for monadic and dyadic predicates:
\begin{equation}
\forall \dots \exists X\forall x [Xx \Leftrightarrow \phi] ,
\tag{\sc{Compr}$^\mathsf{M}_2$} 
\end{equation}
\begin{equation}
\forall \dots \exists R\forall x,y [xRy \Leftrightarrow \psi] ,
\tag{\sc{Compr}$^\mathsf{D}_2$} 
\end{equation}
where `$\phi$' and `$\psi$' stand for whatsoever formulas of the language of this system in which `$X$' and `$R$' do not occur free, respectively, while the prefix `$\forall \dots$' stands for universal first- or second-order quantifiers binding any free variables that may appear in these formulas.
 
 Adding (a predicate version of) BLV to a second-order system that includes these comprehension schemas renders the system notoriously inconsistent. This inconsistency does not arise, however, if the schemas are restricted to apply only when the formulas $\phi$ and $\psi$ do not involve second-order quantification. 
 
For clarity, let us call {\sc{Compr}$^\mathsf{M}_2$} and {\sc{Compr}$^\mathsf{D}_2$} `predicative' or `full', depending on whether this restriction is imposed or not. Let us also denote by:
\begin{description}
\item --- `{\sf{L}}$^\mathsf{M}_2$' and `{\sf{L}}$_2^{\mathsf{M}^{\sf{PC}}}$' the systems of second-order logic with only monadic second-order variables, incorporating respectively full and predicative {\sc{Compr}}$^\mathsf{M}_2$; 
\item ---  `{\sf{L}}$^\mathsf{D}_2$' and `{\sf{L}}$_2^{\mathsf{D}^{\sf{PC}}}$' the analogous systems with both monadic and dyadic second-order variables, incorporating respectively full and predicative {\sc{Compr}}$^\mathsf{M}_2$ and {\sc{Compr}}$^\mathsf{D}_2$; 
\item ---  `$\mathfrak{L}^{\mathsf{M}_2}$' the common language of {\sf{L}}$^\mathsf{M}_2$ and {\sf{L}}$_2^{\mathsf{M}^{\sf{PC}}}$;
\item ---  `$\mathfrak{L}^{\mathsf{D}_2}$' the common language of {\sf{L}}$^\mathsf{D}_2$ and {\sf{L}}$_2^{\mathsf{D}^{\sf{PC}}}$.
\end{description} 
 
Using this terminology, the key point can be stated as follows: while the systems obtained by adding appropriate predicate\footnote{See, again, footnote \ref{ft.Pred}, above.} versions of BLV to {\sf{L}}$^\mathsf{M}_2$ and {\sf{L}}$^\mathsf{D}_2$ are inconsistent, the systems resulting by adding the same versions of BLV to {\sf{L}}$_2^{\mathsf{M}^{\sf{PC}}}$ and {\sf{L}}$_2^{\mathsf{D}^{\sf{PC}}}$ are consistent. In other words, the restriction on the formulas involved in the comprehension schemas renders BLV harmless. 

Let us be more precise. The appropriate predicate versions of BLV are the following abstraction principles:
\begin{equation}
\forall X,Y \left[ \text{€} X=\text{€} Y \Leftrightarrow \forall x \left[Xx \Leftrightarrow Yx\right]\right],
\tag{\sc{BLV}$^\mathsf{M}_2$} 
\end{equation}
\begin{equation}
\forall R, S \left[ \text{€} R=\text{€} S \Leftrightarrow \forall x,y \left[xRy \Leftrightarrow xSy \right]\right], 
\tag{\sc{BLV}$^\mathsf{D}_2$}
\end{equation}
where `$\text{€}$' is the extension operator implicitly defined by these very principles\footnote{In fact, in the presence of predicative {\sc{Compr}}$^\mathsf{M}_2$ (and \textit{a fortiori} also of full {\sc{Compr}}$^\mathsf{M}_2$, but without taking advantage from the inconsistency of the relevant theory), and through a careful use of first- and second-order parameters, {\sc{BLV}$^\mathsf{D}_2$} can be derived from {\sc{BLV}$^\mathsf{M}_2$}, in line with Frege's own practice. However, for simplicity, I will not pursue this derivation here and instead treat both {\sc{BLV}$^\mathsf{M}_2$} and {\sc{BLV}$^\mathsf{D}_2$} as independent axioms.}. Denote by:
\begin{description}
\item ---  `$\mathfrak{L}^{\mathsf{F}_{\mathsf{M}}}$' and `$\mathfrak{L}^{\mathsf{F}_{\mathsf{D}}}$'  the extensions of $\mathfrak{L}^{\mathsf{M}_2}$ and $\mathfrak{L}^{\mathsf{D}_2}$, respectively obtained by adding to these languages the new terms formed through this same operator;
\item --- `{\sf{F}}$^\mathsf{M}_2$' and  `{\sf{F}}$^\mathsf{D}_2$' the systems respectively obtained by adding {\sc{BLV}$^\mathsf{M}_2$} as a new (proper) axiom to {\sf{L}}$^\mathsf{M}_2$', and both {\sc{BLV}$^\mathsf{M}_2$} and {\sc{BLV}$^\mathsf{D}_2$} as new (proper) axioms to {\sf{L}}$^\mathsf{D}_2$, and by extending full {\sc{Compr}}$^\mathsf{M}_2$ and {\sc{Compr}}$^\mathsf{D}_2$ to formulas of $\mathfrak{L}^{\mathsf{F}_{\mathsf{M}}}$ and `$\mathfrak{L}^{\mathsf{F}_{\mathsf{D}}}$, respectively;
\item --- `{\sf{F}}$^{\mathsf{M}^{\mathsf{PC}}}_2$' and `{\sf{F}}$^{\mathsf{D}^{\mathsf{PC}}}_2$' the systems respectively obtained by adding {\sc{BLV}$^\mathsf{M}_2$} as a new (proper) axiom to {\sf{L}}$_2^{\mathsf{M}^{\sf{PC}}}$, and both  {\sc{BLV}$^\mathsf{M}_2$} and {\sc{BLV}$^\mathsf{D}_2$} as new (proper) axioms to {\sf{L}}$_2^{\mathsf{D}^{\sf{PC}}}$, while admitting the same extension of predicative {\sc{Compr}}$^\mathsf{M}_2$ and {\sc{Compr}}$^\mathsf{D}_2$.
\end{description}
Accordingly, $\mathfrak{L}^{\mathsf{F}_{\mathsf{M}}}$ serves as the common language of $\mathsf{F}^\mathsf{M}_2$ and $\mathsf{F}^{\mathsf{M}^{\mathsf{PC}}}_2$, while $\mathfrak{L}^{\mathsf{F}_{\mathsf{D}}}$ serves as the common language of $\mathsf{F}^\mathsf{D}_2$ and $\mathsf{F}^{\mathsf{D}^{\mathsf{PC}}}_2$.

While {\sf{F}}$^\mathsf{M}_2$ and {\sf{F}}$^\mathsf{D}_2$ are inconsistent, {\sf{F}}$^{\mathsf{M}^{\mathsf{PC}}}_2$ and {\sf{F}}$^{\mathsf{D}^{\mathsf{PC}}}_2$ are provably consistent. Among them, {\sf{F}}$^\mathsf{D}_2$
provides a faithful predicate reformulation of the inconsistent theory in which Frege develops his definition of both natural and real numbers, while {\sf{F}}$^{\mathsf{D}^{\mathsf{PC}}}_2$ provides the predicate reformulation of the consistent restriction of this system in which I will provide my rendering of Frege's envisage definition of real numbers.
 
The consistence of {\sf{F}}$^{\mathsf{M}^{\mathsf{PC}}}_2$ is an immediate consequence of the consistency of ``simple predicative second-order logic, augmented by the schematic version of Axiom V'', as proved in \citealt{Heck1996}, by extending Terence Parsons's (\citeyear{Parsons1987}) consistency proof for the first-order fragment of Frege's formal system (see \citealt{Heck1996}, pp.~210-212;  on this matter, see also \citealt{Burgess2005}, ch. 2). Here, `simple' means `non-ramified', `predicative second-order logic' refers to {\sf{L}}$_2^{\mathsf{M}^{\sf{PC}}}$, and the schematic version of Axiom V (namely BLV) is given by the following axiom-schema:
\begin{equation}
\text{€}_x\phi\left(x\right)=\text{€}_x\psi\left(x\right) \Leftrightarrow \forall x \left[\phi\left(x\right) \Leftrightarrow \psi\left(x\right)\right],
\tag{\sc{SchBLV}$^{\mathbf{M}}$}
\end{equation}
where `$\text{€}_x$' is the extension operator relative to the variable `$x$', implicitly defined by the schema itself, and `$\phi(x)$' and `$\psi(x)$' stand for arbitrary formulas of the extension of $\mathfrak{L}^{\mathsf{M}_2}$ obtained by adding to it the new terms formed through this same operator. The system Heck proves consistent is therefore strictly stronger than {\sf{F}}$_2^{\mathsf{M}^{\sf{PC}}}$. Denote it by `{\sf{FH}}$_2^{\mathsf{M}^{\sf{PC}}}$', and its language by `$\mathfrak{L}^{\mathsf{FH}_{\mathsf{M}}}$'.

As Heck notes, the restriction to a monadic system is not essential for the consistency proof, since ``the extension to richer languages poses no difficulty of principle'', and ``adding variables of more argument places requires almost no change to the proof'' (\citealt{Heck1996}, p.~210, fn. 1). Denote by `{\sf{FH}}$_2^{\mathsf{D}^{\sf{PC}}}$' the extension of {\sf{FH}}$_2^{\mathsf{M}^{\sf{PC}}}$ obtained in this way---namely the extension of {\sf{L}}$_2^{\mathsf{D}^{\sf{PC}}}$ obtained by adding to it, as new (proper) axiom-schemas, both {\sc{SchBLV}$^{\mathbf{M}}$} and
\begin{equation}
\text{€}_{x,y}\phi\left(x,y\right)=\text{€}_{x,y}\psi\left(x,y\right) \Leftrightarrow \forall x,y \left[\phi\left(x,y\right) \Leftrightarrow \psi\left(x,y\right)\right],
\tag{\sc{SchBLV}$^{\mathbf{D}}$}
\end{equation}
where `$\text{€}_{x,y}$' is the extension operator relative to the variables `$x$' and `$y$', implicitly defined by the schema itself, and `$\phi(x,y)$' and `$\psi(x,y)$' stand for arbitrary formulas of the extension of $\mathfrak{L}^{\mathsf{D}_2}$ obtained by adding to it the new terms formed through this same operator. Also, denote by `$\mathfrak{L}^{\mathsf{FH}_{\mathsf{D}}}$', the language obtained through this last extension. It naturally serves as the language of {\sf{FH}}$_2^{\mathsf{D}^{\sf{PC}}}$.

Heck's consistency proof of {\sf{FH}}$_2^{\mathsf{M}^{\sf{PC}}}$ thus extends to {\sf{FH}}$_2^{\mathsf{D}^{\sf{PC}}}$, which is, in turn, strictly stronger than {\sf{F}}$_2^{\mathsf{D}^{\sf{PC}}}$. Hence, this proof also establishes the consistency not only of {\sf{F}}$_2^{\mathsf{M}^{\sf{PC}}}$, but also of {\sf{F}}$_2^{\mathsf{D}^{\sf{PC}}}$.
 
When it is noted that {\sf{F}}$_2^{\mathsf{D}^{\sf{PC}}}$ is consistent, it is also commonly acknowledged that this system is inadequate for completing Frege's foundational project. There are two main reasons for this.

The first is that, given only predicative {\sc{Compr}$^\mathsf{M}_2$}, the axiom {\sc{BLV}$^\mathsf{M}_2$} is insufficient to even formulate a suitable version of HP.  Doing so would require defining the families of concepts $\mathcal{C}_x$ and $\mathcal{C}_X$  by
\begin{equation}
\forall x,z \left[\mathcal{C}_x z \Leftrightarrow \exists X\left[x=\text{€}X \wedge Xz \right]\right],
\label{NumbP}
\end{equation}
\begin{equation}
\forall X \forall x \left[\mathcal{C}_X x \Leftrightarrow \mathcal{C}_x \approx \mathcal{C}_{\text{€}X}\right],
\label{NumbPP}
\end{equation}
then using the latter to define the number of a concept $\mathbf{X}$ as follows
\begin{equation}
\#\mathbf{X} =_{df} \text{€}\mathcal{C}_\mathbf{X} 
\label{Numb}
\end{equation}
and finally allowing HP to be stated as:
\begin{equation}
\forall X,Y \left[\#X = \#Y \Leftrightarrow X \approx Y \right], 
\end{equation}
where $X \approx Y$ abbreviates the standard second-order formula expressing equinumerosity of concepts. 

The issue is that predicative {\sc{Compr}$^\mathsf{M}_2$} and {\sc{BLV}}$^\mathsf{M}_2$ do not licence (\ref{Numb}), since the former does not licence \ref{NumbP} and \ref{NumbPP}\footnote{I will come back on this point in \S~\ref{Sect.FFF}, below.}, and the latter does not permit taking the extension of a concept directly expressed by a formula.

This first limitation can be overcome by moving from {\sf{F}}$^{\mathsf{D}^{\mathsf{PC}}}_2$ to {\sf{FH}}$^{\mathsf{D}^{\mathsf{PC}}}_2$ (or {\sf{FH}}$^{\mathsf{M}^{\mathsf{PC}}}_2$). In the latter system, the number of a concept can be defined as the extension of a formula derived straightforwardly from the right-hand side of (\ref{Numb}), namely as follows:
\begin{equation}
\forall X \left[\# X = \text{€}_x\left(\exists Y\left[x = \text{€}_zYz \wedge Y \approx X\right] \right)\right].
\tag{\sc{NumbCon}[{\sf{FH}}$^{\mathsf{D}^{\mathsf{PC}}}_2$]}
\end{equation}
Once this definition is in place, HP becomes not only expressible but also provable by predicative means, through a suitable reformulation of Frege's original proof (\citealt{Heck1996}, p.~218). 

This, in turn, allows the resulting theory to interpret Robinson Arithmetic, with its axioms relativized to the formula $\exists X\left[x=\#X\right]$ (\textit{ibid.}, pp.~217-219). Moreover, due to the way addition and multiplication are defined in this context, both operations are provably associative and commutative, and multiplication is distributive over addition (\textit{ibid.}, p.~219).

The axioms of Robinson Arithmetic include the successor axiom, which, in the absence of any version of BLV, cannot be proved within predicative $\mathsf{FA}$ (\citealt{Linnebo2004}). In this respect, {\sf{FH}}$^{\mathsf{D}^{\mathsf{PC}}}_2$ offers a clear improvement over predicative $\mathsf{FA}$. However, when this axiom is relativized to the formula `$\exists X\left[x=\#X\right]$', there is no guarantee that the successor of a given number (i.e., of an object satisfying this formula) is distinct from that number---despite the successor relation being defined in accordance with Frege's original definition, as Heck does\footnote{That is, by taking $y$ to be the successor of $x$ if and only if there are two concepts $X$ and $Y$, the latter of which is not empty, such that $x=\#\mathbf{X}$ and $y=\#\mathbf{Y}$ and under $X$ falls all and only those objects falling under $\mathbf{Y}$, except one. See abbreviation-clause (\ref{eq.4.1}), above.}. The issue is that an object satisfying this formula is not required to be the number of a finite concept.

Furthermore, {\sf{FH}}$^{\mathsf{D}^{\mathsf{PC}}}_2$ fails to prove ``any interesting class of induction axioms'' (\textit{ibid.}, p.~219)---that is, any form of induction relativized to the ancestral successors of zero. 

These two limitations preclude any hope of recovering Peano Arithmetic, whether first- or second-order, within {\sf{FH}}$^{\mathsf{D}^{\mathsf{PC}}}_2$. This is the second, and by far the most significant, reason why impredicative versions of Frege's system are inadequate for completing his foundational project.

It might seem natural to conclude that predicative systems are, \textit{a fortiori}, too weak to serve as a suitable basis for defining real numbers in Frege's way, and in particular for providing a satisfactory definition of domains of magnitudes. However, this is not the case. In fact, even the weaker system {\sf{F}}$^{\mathsf{D}^{\mathsf{PC}}}_2$ is strong enough to allow reproducing Frege's definition of these domains within itself, and thereby to provide this base. This is what I will show in the following sub-\S\S~of the present \S~\ref{FDDM}.

\subsection{Frege Frown Function and its Rendering within {\sf{F}}$^{\mathsf{D}^{\mathsf{PC}}}_2$\label{Sect.FFF}}

The crucial tool Frege employs in his definitions of both natural and real numbers is the frown function $\xi \frown \zeta$, introduced in \S~I.34 of the \textit{Grungesetze}, via definition {\greektext{A}}\footnote{In Frege's notation, $\xi$ and $\zeta$ serve as placeholders for the arguments of the function named by the expression in which they appear. They are not variables but position markers, and their presence indicates that the expression is unsaturated and thus designates a function.}.
This definition can be rendered as follows:
\begin{equation}
y\frown x=\left\{ 
\begin{array}{ccc}
z & \mathrm{if} & \exists f\left[ x=\text{€}f\wedge f(y) = z\right]
\medskip  \\ 
\oslash  & \mathrm{if} & \lnot \exists f\left[ x=\text{€}f\wedge f(y)=z%
\right] 
\end{array}%
\right. ,
\tag{\greektext{A}}
\end{equation}%
where $\oslash$ is the extension of the empty concept (e.g., $\oslash = \text{€}[x:x \neq x]$), $f$ ranges over first-level monadic functions, and `\text{€}' is the value-ranges operator, acting on functions, in general (so that `\text{€}$\mathbf{f}$' is read as ``the value-range of the function $\mathbf{f}$'').

Frege never uses this function in isolation within his formal system. Instead, he employs it in composition with the horizontal function (or concept, in Frege's terminology) $\underline{\quad }\xi$, which returns the True (treated as a genuine object) when applied to the True, and the False (also treated as a genuine object) when applied to any other object. This yields:
\begin{equation}
\underline{\quad }y\frown x=\left\{ 
\begin{array}{ccc}
\textsc{t} & \mathrm{if} & \exists f\left[ x=\text{€}f\wedge 
f(y)=\textsc{t}\right] \medskip  \\ 
\textsc{f} & \mathrm{if} & \lnot \exists f\left[ x=\text{€}%
f\wedge f(y)=\textsc{t}\right] 
\end{array}%
\right. ,
\tag{{\sc{Hor}}\greektext{A}}
\end{equation}
where `$\textsc{t}$' and `$\textsc{f}$' designate the True and the False, respectively.

If we abstract away from Frege's function-based framework and move to a predicate system, by translating {{\sc{Hor}}\greektext{A}} into $\mathfrak{L}^{\mathsf{F}_{\mathsf{D}}}$, we obtain the following rendering of Frege's definition:
\begin{equation}
\forall x,y\left[ y\frown x\Leftrightarrow \exists X\left[ x=\text{€}%
X\wedge Xy\right] \right] , 
\tag{{\greektext{A}}[{$\mathsf{F}^\mathsf{D}_2$]}}
\end{equation}
which makes `$\frown$' a dyadic predicate constant and `$y\frown x$' an open formula, and renders the horizontal function superfluous.

By also mimicking Frege's extension of the binary functions $\xi \frown \zeta $ and $\underline{\quad } \xi \frown \zeta$ to the ternary functions  $\xi \frown \left( \zeta \frown \eta \right) $, and $\underline{\quad } \xi \frown \left( \zeta \frown \eta \right) $ we moreover conclude that
\begin{equation}
\forall x,y,z\left[ z\frown \left( y\frown x\right) \Leftrightarrow \exists R%
\left[ x=\text{€}R\wedge zRy\right] \right] . 
\tag{{\greektext{A}}$^{\star}$[{$\mathsf{F}^\mathsf{D}_2$]}}
\end{equation}

Both {\greektext{A}}[$\mathsf{F}^\mathsf{D}_2$] and {\greektext{A}}$^{\star}$[$\mathsf{F}^\mathsf{D}_2$] are inadmissible within {\sf{F}}$^{\mathsf{D}^{\mathsf{PC}}}_2$, as they cannot be licensed by predicative {\sc{Compr}$^\mathsf{M}_2$} and {\sc{Compr}$^\mathsf{D}_2$}. In the mere presence of these axiom-schemas, there is no guarantee that the definitions yield a genuine concept or a genuine relation.

One might object that definitions need not be licensed by comprehension---that restricting comprehension merely limits the deductive power of the system by limiting the range of second-order variables and, consequently, the application of universal instantiation and existential generalization to these variables, as well as the possibility of forming constant terms through the application of an appropriate operator to a predicate constant---without affecting the definability of predicate constants. Even if this objection is granted, and the definitions {\greektext{A}}[$\mathsf{F}^\mathsf{D}_2$] and {\greektext{A}}$^{\star}$[$\mathsf{F}^\mathsf{D}_2$] are admitted within {\sf{F}}$^{\mathsf{D}^{\mathsf{PC}}}_2$, along with their counterparts
\begin{equation}
\forall x,y\left[ y\frown x\Leftrightarrow \exists X\left[x=\text{€}_z%
Xz\wedge Xy\right] \right], \label{3.5b}
\end{equation}
\begin{equation}
\forall x,y,z\left[ z\frown \left( y\frown x\right) \Leftrightarrow \exists R%
\left[ x=\text{€}_{w,v}wRv\wedge zRy\right] \right] \label{3.6}
\end{equation}
within {\sf{FH}}$^{\mathsf{D}^{\mathsf{PC}}}_2$, it would remain that asserting $\mathbf{y}\frown \mathbf{x}$ or $\mathbf{z}\frown \left(\mathbf{y}\frown \mathbf{x}\right)$ would not entail that $\exists X[X\mathbf{y}]$ or $\exists R[\mathbf{z}R\mathbf{y}]$, respectively: precisely because of the restrictions imposed by comprehension, these implications cannot be derived from the definitions. Thus, even under this more permissive view, asserting an instance of the left-hand side of either definition is not equivalent to asserting that $\mathbf{y}$ falls under the concept $\_\frown \mathbf{x}$, and that $\mathbf{z}$ and $\mathbf{y}$ stand in the relation  $\_\frown \left(\_\frown \mathbf{x}\right)$. 

The same applies, in general, to any other predicate constant that this permissive view would allow to be explicitly defined. Adopting such a view would, then, delegate to case-by-case decisions---based on parsing the nature of the relevant definitions---the task of admitting or rejecting any application of universal instantiation and existential generalization, as well as any formation of a constant term through the application of an appropriate operator (such as the value-range operator, in the present case) to a given predicate constant. 
By contrast, explicitly submitting the possibility of defining predicate constants to the licensing of the comprehension schemas makes it perfectly clear from the outset what can and cannot be done with respect to universal instantiation, existential generalization, and term formation. For this reason, I find it conceptually clearer to choose the latter option, both in the present case and more generally, when working within {\sf{F}}$^{\mathsf{D}^{\mathsf{PC}}}_2$ and {\sf{FH}}$^{\mathsf{D}^{\mathsf{PC}}}_2$.

This brings me to explicitly deny that definitions \ref{3.5b} and \ref{3.6} are licensed within these systems, at least insofar as they are intended to define a particular concept and a particular relation (or two particular relations), or the corresponding predicate constants.

This does not preclude, within {\sf{F}}$^{\mathsf{D}^{\mathsf{PC}}}_2$, the adoption of the following two abbreviation-clauses:
\begin{equation}
\frown \left( y,x\right) =_{abbr.}\exists X\left[ x=\text{€}X\wedge Xy%
\right]  
\tag{{\greektext{A}}[{\sf{F}}$^\mathsf{D^{\mathsf{PC}}}_2$]}
\end{equation}
and
\begin{equation}
\frown \left( z,y,x\right) =_{abbr.}\exists R\left[ x=\text{€}R\wedge zRy%
\right].
\tag{{\greektext{A$^{\star}$}}[{\sf{F}}$^\mathsf{D^{\mathsf{PC}}}_2$]}
\end{equation}
Still, these clauses should not be regarded as definitions of any relation that would render the corresponding predicate constants available---that is, as genuine linguistic and intra-theoretical (explicit) stipulations. Rather, they should be understood as meta-linguistic and extra-theoretical conventions, which merely license the use of typographic shortcuts for certain relevant formulas, thereby shortening the expression of these and other formulas.

Accordingly, in what follows, these clauses will be used not to define (via comprehension) appropriate analogues of Frege's concepts $\fgef\xi$ and $\fged\xi$\footnote{The notation is Frege's; `$\fgef$' and `$\fged$' are atomic symbols used to succinctly designate these concepts.}---namely, the concepts of being a ``positival'' and a ``positive class'', respectively---but instead to identify these classes with the objects (in particular, the extensions of concepts) that satisfy appropriate open formulas. This has two important consequences.

First: while the adoption of {\greektext{A}}[{$\mathsf{F}^\mathsf{D}_2$}] and {\greektext{A$^{\star}$}}[{$\mathsf{F}^\mathsf{D}_2$}] requires justification via (impredicative) comprehension, no such justification---whether through comprehension or any other preliminary assumption---is required for the adoption of {\greektext{A}}[{\sf{F}}$^\mathsf{D^{\mathsf{PC}}}_2$] and {\greektext{A$^{\star}$}}[{\sf{F}}$^\mathsf{D^{\mathsf{PC}}}_2$].

Second: as a direct outcome of the first consequence, while {\greektext{A}}[{$\mathsf{F}^\mathsf{D}_2$}] and {\greektext{A$^{\star}$}}[{$\mathsf{F}^\mathsf{D}_2$}] introduce new potential arguments to which the extension operator `\text{€}' (as defined by {\sc{BLV}$^\mathsf{M}_2$} and {\sc{BLV}$^\mathsf{D}_2$}) may be applied, this is not the case for {\greektext{A}}[{\sf{F}}$^\mathsf{D^{\mathsf{PC}}}_2$] and {\greektext{A$^{\star}$}}[{\sf{F}}$^\mathsf{D^{\mathsf{PC}}}_2$], which leave the range of possible arguments for this operator (and for second-order quantification) entirely unchanged. It is precisely because of this fact that, in the new framework, there is no room to define positival and positive classes---as well as domains of magnitudes and real numbers themselves---as objects falling under explicitly defined concepts (as Frege did). Instead, we must characterize these objects as those satisfying explicitly identified open formulas.

This last point is clarified by a further remark.

Frege calls `class [\textit{Klasse}]' the extension of a first-level concept (\citealt{FregeGG}, II.99). In his terminology, both a positival and a positive class are thus the extensions of two particular such concepts. However, in defining these classes, he does not identify two specific concepts of which they are the extensions. Doing so would render them particular objects, which is not his intention. His aim is instead to specify the conditions a concept must satisfy for its extension to qualify as a positival or a positive class. This enables him to define not two objects, but two concepts: $\fgef\xi$ and $\fged\xi$---the concepts of being a positival and a positive class, respectively.

To this purpose he introduces two unsaturated composite expressions---refer to them as `$\fgef\left( \xi \right)$' and `$\fged\left( \xi \right)$', by using the same symbols Frege uses for the corresponding concepts, but distinguished by placing `$\xi$ in parentheses---and states that the schematic identities `$\fgef\left( s \right) = \fgef s$' and `$\fged\left( s \right) = \fged s$ are true'---or, more precisely, in Frege's framework, refer to the True---when the schematic letter `$s$' is replaced by whatever individual constant. The core of the definitions thus lies in appropriately specifying the expressions `$\fgef\left( \xi \right)$' and `$\fged\left( \xi \right)$'.

As will be shown in \S\S~\ref{sect.PVC} and \ref{sect.PC}, these expressions are implications whose principal antecedent is false if the placeholder `$\xi$' is occupied by an object other than a value-range (of a first-level one-argument function). Strictly speaking, this would make any such object both a positival and a positive class. Frege, however, is far from explicit about the existence (or presence within the first-order domain of his system) of such objects, and seems instead to implicitly assume that there are none\footnote{See \cite{Panza2021} on this point.}. He consistently operates under the assumption that this placeholder is occupied by the extension of a first-level concept. This assumption allows the identification of these classes with extensions of concepts, in accordance with his own claims, and thereby ensures that $\fgef\xi$ and $\fged\xi$ are concepts under which fall all and only the extensions of the concepts satisfying the relevant conditions. In what follows, I will also adopt this assumption.

Let `$\mathbf{x}$' be whetever individual constant. The nature of the expressions `$\fgef\left( \mathbf{x} \right)$' and `$\fged\left( \mathbf{x} \right)$ ensures that they denote either the True or the False. In Frege's terms, this is what makes $\fgef\xi$ and $\fged\xi$ concepts. In modern terms, this means that `$\fgef\left( \xi \right)$' and `$\fged\left( \xi \right)$' are open formulas, \textit{mutatis mutandis}. We may then say that $\mathbf{x}$ is a positival or a positive class---that is, it falls under the concepts $\fgef\xi$ and $\fged\xi$---if and only if it satisfies these formulas. This occurs (under the aforementioned tacit assumption) if and only if $\mathbf{x}$ is the extension of a concept that meets the condition expressed by these formulas. Moreover, these formulas are such that all positive classes are positival, that is, the former are those among the latter that satisfy more restrictive conditions.

This is Frege's way for specifying two structures, which we can readily recognize as the structures of ordered additive semigroups of (extensions of) permutations and of dense and complete such semigroups, respectively.
 
To reproduce his definitions within $\mathsf{F}_{2}^{\mathsf{D}^{\mathsf{PC}}}$, one must use $\mathfrak{L}^{\mathsf{F}_{\mathsf{D}}}$ to write \textit{in extenso} the open formulas previously abbreviated by `$\fgef \left( \xi \right)$' and `$\fged \left( \xi \right)$', by replacing `$\xi$' with `$x$', in accordance with the notation typically used in a predicate system. These formulas will have to be such that an object $\mathbf{x}$ satisfies them if and only if it is the extension of a concept under which fall the extensions of permutations that, taken collectively, form an ordered additive semigroup and a dense and complete such semigroup, respectively.

\subsection{Inversion and Composition}

The first step toward this goal is to reproduce Frege's definitions {\greektext{G}}, {\greektext{E}}, and {\greektext{B}}, respectively introduced in \S\S~I.37, I.39, and I.54.

When faithfully rewritten in $\mathfrak{L}^{\mathsf{F}_{\mathsf{D}}}$, definition {\greektext{G}} takes the following form:
\begin{equation}
\forall x \left[
\mathbf{I}x  \Leftrightarrow
\forall y,z \left[
y \frown \left( z \frown x\right) \Rightarrow
\forall w \left[
y \frown \left( w \frown x\right) \Rightarrow z=w
\right]
\right]
\right] .
\tag{{\greektext{G}}[${\mathsf{F}}^{\mathsf{D}}_{2}$]}
\end{equation}
This definition, however, is inadmissible within $\mathsf{F}_{2}^{\mathsf{D}^{\mathsf{PC}}}$, since definition {\greektext{A$^{\star}$}}[{$\mathsf{F}^\mathsf{D}_2$}] is not available. It can, however, be replaced by the following abbreviation-clause, which safely fulfills a similar function: 
\begin{equation}
\mathbf{I}\left( x\right) =_{abbr.} \forall y,z,w\left[ 
\left(
\frown \left(y,z,x\right) \wedge \frown \left(y,w,x\right) 
\right)
\Rightarrow 
z=w
\right].
\tag{{\greektext{G}}[$\mathsf{F}_{2}^{\mathsf{D}^{\mathsf{PC}}}$]}
\end{equation}

Based on {\sc{BLV}$^\mathsf{D}_2$} and {\greektext{A$^{\star}$}}[{\sf{F}}$^\mathsf{D^{\mathsf{PC}}}_2$], one easily deduces from this clause that: 
\begin{equation} 
\forall x\left[ \mathbf{I}\left( x \right)
\Leftrightarrow  \exists R\left[ x=\text{€}R\wedge
\forall y,z,w\left[ \left( yRz\wedge yRw\right) \Rightarrow z=w\right] %
\right] \right], \label{2.2}
\end{equation}
from which it follows that asserting that $\mathbf{I}\left( \mathbf{x} \right)$ amounts to asserting that $\mathbf{x}$ is the extension of a functional relation.

The cases of Frege's definitions {\greektext{E}} and {\greektext{B}} are more problematic. Although Frege presents the latter as the introduction of an ``abbreviate notation [\textit{abgekürzt Bezeichnung}]'' (\citealt{FregeGG}, \S~I.54), both this and the former are in fact definitions of functions. The former defines the first-level monadic function $\fgeU \xi$, which takes the extension of a first-level binary relation and returns the extension of its inverse. The latter defines the first-level dyadic function $ \xi \rotatebox{90}{[} \zeta $, which takes the extensions of two first-level binary relations and returns the extension of their composition.

When fully and faithfully rewritten in $\mathfrak{L}^{\mathsf{F}_{\mathsf{D}}}$, these definitions take the following form:
\begin{equation}
\forall x \left[ 
\fgeU x =  \text{€}
\left[
z,y : y \frown \left( z \frown x \right) 
\right]
\right],
\tag{{\greektext{E}}[${\mathsf{F}}^{\mathsf{D}}_{2}$]}
\end{equation}
and
\begin{equation}
\forall x,y \left[ 
x  \rotatebox{90}{[} y =  \text{€}
\left[
w,v : \exists z \left[
w \frown \left( z \frown x \right)
\wedge
z \frown \left( v \frown y \right)
\right]
\right]
\right].
\tag{\greektext{B}[${\mathsf{F}}^{\mathsf{D}}_{2}$]}
\end{equation}
It is clear, however, that these definitions are inadmissible within $\mathsf{F}_{2}^{\mathsf{D}^{\mathsf{PC}}}$, not only because they rely on the inadmissible definitions {\greektext{A}}[${\mathsf{F}}^{\mathsf{D}}_{2}$] and {{\greektext{A$^{\star}$}}[${\mathsf{F}}^{\mathsf{D}}_{2}$]}, but also because the definitions: 
\begin{equation}
\forall x \left[ 
\fgeU x =  \text{€}
\left[
z,y : \, \frown \left(y, z, x \right) 
\right]
\right],
\tag{\greektext{E$^{\mathsf{PC}}$}}
\end{equation}
and
\begin{equation}
\forall x,y \left[ 
x  \rotatebox{90}{[} y =  \text{€}
\left[
w,v : \exists z \left[
\frown \left(w, z , x \right)
\wedge
\frown \left(z, v, y \right)
\right]
\right]
\right],
\tag{\greektext{B$^{\mathsf{PC}}$}}
\end{equation}
which result from replacing the predicate constants defined by {\greektext{A}}[${\mathsf{F}}^{\mathsf{D}}_{2}$] and {{\greektext{A$^{\star}$}}[${\mathsf{F}}^{\mathsf{D}}_{2}$]} with the corresponding open formulas fixed by {{\greektext{A}}[{\sf{F}}$^\mathsf{D^{\mathsf{PC}}}_2$]} and {\greektext{A$^{\star}$}}[{\sf{F}}$^\mathsf{D^{\mathsf{PC}}}_2$], are also inadmissible within this theory, since they involve extensions of relations whose definitions may only be licensed by full {\sc{Compr}$^\mathsf{D}_2$}.

To proceed with the reconstruction of Frege's definition of domains of magnitudes within $\mathsf{F}_{2}^{\mathsf{D}^{\mathsf{PC}}}$, we must slightly depart from his original path and instead appeal to the following auxiliary definitions:
\begin{equation}
\forall R \forall x,y\left[ xR^{-}y\Leftrightarrow yRx\right]
\tag{\sc{Inv}}
\end{equation}
and
\begin{equation}
\forall R,S\forall x,y\left[ xR\sqcup Sy\Leftrightarrow \exists z\left[
xRz\wedge zSy\right] \right],
\tag{\sc{Comps}}
\end{equation}
both of which are licensed by predicative {\sc{Compr}$^\mathsf{D}_2$} (with second-order parameters).

Based on these, we can then (slightly unfaithfully) reproduce Frege's definitions {\greektext{E}} and {\greektext{B}} in the form of the following abbreviation-clauses\footnote{According to my usage, the sign` $=_{abbr.}$' separates the left-hand side from the right-hand side of the relevant stipulation. Hence, when the sign `$=$' appears on the left of ` $=_{abbr.}$', it should be understood as part of the left-hand formula that the stipulation equates to the right-hand one. `$\ldots=\ldots =_{abbr.} \varphi$' should thus be read as `($\ldots=\ldots) =_{abbr.} \varphi$'.}:
\begin{equation}
x^{-}=y=_{abbr.}\exists R\left[ x=\text{€}R\wedge y=\text{€}R^{-}%
\right]
\tag{\greektext{E}[${\mathsf{F}}^{\mathsf{D}^{\mathsf{PC}}}_{2}$]}
\end{equation}
and
\begin{equation}
x\sqcup y=z=_{abbr.}\exists R,S\left[ x=\text{€}R\wedge y=\text{€}%
S\wedge z=\text{€}R\sqcup S\right] .
\tag{\greektext{B}[${\mathsf{F}}^{\mathsf{D}^{\mathsf{PC}}}_{2}$]}
\end{equation}

Although these clauses do not, in themselves, require any form of comprehension to be licensed, they nonetheless allow the use of the terms `$x^{-}$' and `$x\sqcup y$' within the open formulas in {\sf{F}}$^{\mathsf{D}^{\mathsf{PC}}}_2$ to express, respectively, the additive inverse and the additive operation of the relevant structures, in line with Frege's practice.

Together with the shift from defining positival and positive classes, as well as domains of magnitudes and real numbers, by identifying them with the objects falling under appropriate concepts to characterizing them as the objects satisfying appropriate open formulas (see p.~\pageref{p.ODRTC}, below), this constitutes the most significant (or least innocent) departure from Frege's original path that my present reconstruction of his definition of domains of magnitudes is compelled to admit.

Unlike Frege's definitions {\greektext{E}} and {\greektext{B}}, definitions {\sc{Inv}} and {\sc{Comps}} define second-level functions that take and return binary relations, rather than extensions. More precisely, they define these functions by specifying appropriate families of binary relations, depending respectively on two and one second-order parameters, and must be licensed by comprehension. This use of comprehension is indispensable, as there is no way within a second-order logical system to render Frege's definitions {\greektext{E}} and {\greektext{B}} without appealing to second-level functions. Crucially, however, only predicative comprehension is required here, and this is what allows us to proceed as just outlined.

Alhough definitions {\sc{Inv}} and {\sc{Comps}} do not fully and faithfully reproduce Frege's definitions {\greektext{E}} and {\greektext{B}}---and indeed enter my reconstruction as auxiliary tools used to transform the latter into appropriate abbreviation-clauses---the form of definitions {\sc{Inv}} and {\sc{Comps}} is not entirely foreign to Frege's practice.

If we compare these definitions with definitions {\greektext{A}}[${\mathsf{F}}^{\mathsf{D}}_{2}$] and {\greektext{G}}[${\mathsf{F}}^{\mathsf{D}}_{2}$], we can easily see that the only difference in logical form lies in the fact that the former involve parameters, while the latter do not. As such, this difference does not appear so fundamental as to suggest that Frege could not have, \textit{mutatis mutandis}, admitted definitions like {\sc{Inv}} and {\sc{Comps}}, had he perceived a pressing need for them.

This is not the whole story, however, nor is it the most significant point. What matters more is that the relevant parameters are second-order, which means that these definitions function not only as definitions of second-level functions, but more importantly, as definitions of functions with second-order values---that is, functions whose values are relations.

Frege explicitly admitted second-level functions into his formal system. The first-order (universal) quantifier and the value-range operator are second-level functions, and he explicitly identifies them as such---for instance, in \S~I.31, where he also describes the second-order (universal) quantifier as a third-level function. The distinction between first- and second-level functions is further discussed in detail in \S\S~I.21-23.

It remains true, however, that Frege systematically used the frown function to avoid explicitly defining any other special higher-order function. As a result, the only special higher-order functions he explicitly engages with are these three fundamental ones, which are not formally defined within his system but are instead introduced informally during its preparatory exposition. This was certainly a deliberate and carefully considered choice. Still, I do not believe it would have prevented him from adopting definitions like {\sc{Inv}} and {\sc{Comps}}, had he recognized their need for completing his definition of real numbers without falling into inconsistency.

The situation changes when we consider the nature of the values that a function may take.

Frege's practice of unsaturation or partial completion of a function-name or function-marker can be used to transform such a name or marker into another unsaturated expression. This, combined with his view that any unsaturated expression serves as a name or marker of a function, makes it easy to identify within his system and practice something analogous to a function (or function-name or marker) that, upon completion, yields another function (or function-name or marker). One might then argue that functions whose values are other functions are commonplace in such a system and practice.

This would be mistaken, however, since Frege never explicitly acknowledges a function as having other functions as values. On the contrary, he seems to assume that the value of a function is always an object, thereby tacitly denying that the procedures just mentioned actually result in a function being the value of another function.

The cases of the functions $R \mapsto R^-$ and $R,S \mapsto R \sqcup S$ defined by {\sc{Inv}} and {\sc{Comps}} is, moreover, crucially distinct from the previous cases arising from Frege's practice. In these cases, the relevant second-level functions are converted into their values by full completion. These functions do not admit any form of partial completion. Their completion consists solely in filling the empty places in `$\varphi^-$' and `$\varphi \sqcup \chi$' by appropriate function-names `$\mathbf{R}$' and `$\mathbf{S}$', thereby getting the new function-names  $`\mathbf{R}^-$' and `$\mathbf{R} \sqcup \mathbf{S}$'. In other words, if two relations $\mathbf{R}$ and $\mathbf{S}$ (or the corresponding predicate constants) are given, all these functions do is transform them into two other relations $\mathbf{R}^-$ and $\mathbf{R}\sqcup\mathbf{S}$ (or the corresponding predicate constants).

One might therefore argue that definitions such as {\sc{Inv}} and {\sc{Comps}} were simply inconceivable within Frege's formal framework, and propose this as an explanation for why, when confronted with Russells paradox, Frege did not follow, \textit{mutatis mutandis}, the path I am outlining here, but instead abandoned his foundational program for real analysis. However, it is also possible that he simply did not perceive the possibility of correcting his definition of domains of magnitudes by adopting definitions like {\sc{Inv}} and {\sc{Comps}} and by replacing his impredicative definitions with appropriate abbreviation clauses---or that, even if he did perceive it, he considered it not worth pursuing because of more fundamental difficulties, such as those connected with the possibility of proving the existence of nonempty domains of magnitudes, which I will discuss in \S~\ref{EDM} below.

\subsection{Preliminary Formulas}

This having been said, let us return to our reconstruction.

Once abbreviation-clauses
{\greektext{A}}[${\mathsf{F}}^{\mathsf{D}^{\mathsf{PC}}}_{2}$],
{\greektext{A}}$^{\star}$[${\mathsf{F}}^{\mathsf{D}^{\mathsf{PC}}}_{2}$],
{{\greektext{G}}[${\mathsf{F}}^{\mathsf{D}^{\mathsf{PC}}}_{2}$]},
{{\greektext{E}}[${\mathsf{F}}^{\mathsf{D}^{\mathsf{PC}}}_{2}$]} and
{{\greektext{B}}[${\mathsf{F}}^{\mathsf{D}^{\mathsf{PC}}}_{2}$]}
along with definitions {\sc{Inv}} and {\sc{Comps}}, have been adopted, the following additional abbreviation-clauses subsequently result from them:
\begin{equation}
x^{-}=\text{€}R=_{abbr.}\exists S\left[ x=\text{€}S\wedge \forall
y,z\left[ 
\frown\left(y,z,x\right) 
\Leftrightarrow \, 
\frown \left(z,y, \text{€}R \right) 
\right] \right] ;  \label{2.3}
\end{equation}
\begin{equation}
\frown \left(y,z,x^-\right) 
=_{abbr.} 
\exists R\left[ x^-=\text{€}R\wedge yRz%
\right] ;
 \label{2.4}
\end{equation}%
\begin{equation}
\mathbf{I}\left( x^-\right) =_{abbr.} \forall y,z,w\left[ 
\left(
\frown \left(y,z,x^-\right) \wedge \frown \left(y,w,x^-\right) 
\right)
\Rightarrow 
z=w
\right] ;
\label{2.5}
\end{equation}%
\begin{equation}
x\sqcup y^{-}=z=_{abbr.}\exists R,S\left[ x=\text{€}R\wedge y^{-}=\text{%
\euro }S\wedge z=\text{€}R\sqcup S\right] ,  \label{2.6}
\end{equation}%
\begin{equation}
x^{-}\sqcup y=z=_{abbr.}\exists R,S\left[ x^{-}=\text{€}R\wedge y=\text{%
\euro }S\wedge z=\text{€}R\sqcup S\right] ,  \label{2.7}
\end{equation}%
\begin{equation}
X\left( x\sqcup y\right) =_{abbr.}\exists z\left[ x\sqcup y=z\wedge Xz \right],  
\label{2.8}
\end{equation}
\begin{equation}
X\left( x\sqcup y^{-}\right) =_{abbr.}\exists z\left[ x\sqcup y^{-}=z\wedge
Xz \right],  
\label{2.9}
\end{equation}%
\begin{equation}
X\left( x^{-}\sqcup y\right) =_{abbr.}\exists z\left[ x^{-}\sqcup y=z\wedge
Xz \right],  
\label{2.10}
\end{equation}
\begin{equation}
\frown \left( y\sqcup z,x\right) =_{abbr.}\exists X\left[ x=\text{€}%
X\wedge X\left( y\sqcup z\right) \right],  
\label{2.11}
\end{equation}

To better understand the role played by these abbreviation-clauses, let us examine them one by one. Based on {\sc{BLV}$^\mathsf{M}_2$} and {\sc{BLV}$^\mathsf{D}_2$}, it is easy to see that:
\begin{description}
\item --- According to (\ref{2.3}), and given that {\sc{Inv}} entails that $\forall R\forall x,y \left[xR^{-}y \Leftrightarrow yRx\right]$, asserting that $ \mathbf{x}^{-} =\text{€}\mathbf{R}$ is tantamount to asserting that $\mathbf{x}$ is the extension of the inverse relation of $\mathbf{R}$ (whose existence, given $\mathbf{R}$, is warranted by predicative {\sc{Compr}$^\mathsf{D}_2$} via {\sc{Inv}}), which makes `$\mathbf{x}^{-}$' denote the extension of $\mathbf{R}$ itself;
\item ---  According to (\ref{2.4}), asserting that $\frown \left(\mathbf{y},\mathbf{z},\mathbf{x}^-\right)$ is tantamount to asserting that $\mathbf{y}$ bears a binary relation to $\mathbf{z}$ whose extension is $\mathbf{x}^{-}$, and whose inverse thus has $\mathbf{x}$ as its extension;
\item --- According to (\ref{2.5}), asserting that $\mathbf{I}\left( \mathbf{x}^-\right)$ is tantamount to asserting that $\mathbf{x}^{-}$ is the extension of a functional binary relation whose inverse has $\mathbf{x}$ as its extension;
\item --- According to (\ref{2.6}), asserting that $\mathbf{x}\sqcup \mathbf{y}^{-}=\mathbf{z}$ is tantamount to asserting that $\mathbf{z}$ is the extension of the relation resulting from the composition of two binary relations whose extensions are $\mathbf{x}$ and $\mathbf{y}^{-}$, respectively (whose existence is warranted by predicative {\sc{Compr}$^\mathsf{D}_2$} via {\sc{Comps}}), which makes `$\mathbf{x}\sqcup \mathbf{y}^{-}$' denote this extension;
 \item --- Analogously, according to (\ref{2.7}), asserting that $\mathbf{x}^{-}\sqcup \mathbf{y}=\mathbf{z}$ is tantamount to asserting that $\mathbf{z}$ is the extension of the relation resulting from the composition of two binary relations whose extensions are $\mathbf{x}^{-}$ and $\mathbf{y}$, respectively, which makes `$\mathbf{x}^{-}\sqcup \mathbf{y}$' denote this extension;
\item --- According to (\ref{2.8}), asserting that $\mathbf{X}\left(\mathbf{x}\sqcup \mathbf{y}\right)$ is tantamount to asserting that $\mathbf{x}$ and $\mathbf{y}$ are the extensions of two binary relations whose composition yields a relation whose extension falls under the concept $\mathbf{X}$;
\item --- Analogously, according to (\ref{2.9}), asserting that $\mathbf{X}\left(\mathbf{x}\sqcup \mathbf{y^{-}}\right)$ is tantamount to asserting that $\mathbf{x}$ and $\mathbf{y^{-}}$ are the extensions of two binary relations whose composition yields a relation whose extension falls under the concept $\mathbf{X}$;
\item ---  Again, according to (\ref{2.10}), asserting that $\mathbf{X}\left(\mathbf{x^{-}}\sqcup \mathbf{y}\right)$ is tantamount to asserting that $\mathbf{x^{-}}$ and $\mathbf{y}$ are the extensions of two binary relations whose composition yields a relation whose extension falls under the concept $\mathbf{X}$;
\item --- According to (\ref{2.11}), asserting that $\frown\left(\mathbf{y}\sqcup \mathbf{z},\mathbf{x}\right)$ is tantamount to asserting that $\mathbf{x}$ is the extension of a concept under which falls the extension of the binary relation resulting from the composition of two binary relations whose extensions are $\mathbf{y}$ and $\mathbf{z}$.
\end{description}

With these clauses in place it becomes straightforward to prove that
\begin{equation}
\forall R \forall x \left[\left(
\mathbf{I}\left( x^-\right) \wedge 
 x = \text{€}R \wedge
 \forall y \exists z \left[yRz\right]
\right)
\Rightarrow  x\sqcup x^{-} =  \text{€}\mathcal{I}
\right]  \label{2.15a} ,
\end{equation}
where `$\mathcal{I}$' denotes the identity relation, that is:
\begin{equation}
\forall w,v \left[w\mathcal{I}v \Leftrightarrow w=v \right] .
\end{equation}
This amounts to proving that if $\mathbf{x}$ is the extension of a left-total binary relation $\mathbf{R}$ whose inverse is functional, then $\mathbf{x}\sqcup \mathbf{x}^{-}$ is the extension of the identity relation\footnote{To prove it, rely on (\ref{2.4}), (\ref{2.5}), and (\ref{2.6}), and observe that {\greektext{E}}[${\mathsf{F}}^{\mathsf{D}^{\mathsf{PC}}}_{2}$], {\sc{Inv}}, and {\sc{BLV}}$_{2}^{\mathsf{D}}$ entail that $\forall S \forall x \left[x^- =\text{€}S \Leftrightarrow x =\text{€}S^-\right]$,  $\forall R,S\left[ \text{€}R=\text{€}S^- \Leftrightarrow \forall x,y \left[xSy \Leftrightarrow xR^-y\right] \right]$, and
$\forall R\forall x,y \left[x{R^{-}}^{-}y \Rightarrow xRy\right]$, while, from (\ref{2.2}) and {\sc{Comps}}, it follows that $\forall R\forall x \left[\left(\mathbf{I}\left(x^-\right) \wedge x^-=\text{€}R^-\right) \Rightarrow \forall y,z \left[yR \sqcup R^-z \Rightarrow y=z\right] \right]$), then remark that `$\forall y,z \left[y = z \Rightarrow yR \sqcup R^-z\right] $' is equivalent to `$\forall y \left[yR \sqcup R^-y\right]$', that is `$\forall y \exists z \left[yRz\right]$'. Without assuming that $\mathbf{R}$ is left-total, we can only prove that $\forall y,z \left[y\mathbf{R} \sqcup \mathbf{R}^-z \Rightarrow y=z\right]$, but not that  $\forall y\left[y\mathbf{R} \sqcup \mathbf{R}^-y\right]$, which would make $\mathbf{x}\sqcup \mathbf{x}^{-}$ the extension of a relation that bears $\mathbf{y}$ to $\mathbf{z}$ only if they are the same extension, but does not necessarily bear an extension $\mathbf{y}$ to itself (I thank an anonymous referee for bringing this to my attention). Frege does not make explicit the condition that the relation whose extension is $\mathbf{x}$ be left-total for $\mathbf{x}\sqcup \mathbf{x}^{-}$  to be the extension of the identity relation. As I will show in \S~\ref{sect.PVC}, below, he confines himself to shaping his definition of positival classes so as to entail that any such class contains only extensions of permutations, which \textit{ipso facto} makes these extensions the extensions of left-total binary relations.}.
Based on \ref{2.15a}, we can then prove that 
\begin{equation}
\forall R\forall x,y \left[\left(
\begin{array}{l}
\mathbf{I}\left( x^-\right)  \wedge \frown \left( x\sqcup x^{-},y\right) \wedge \medskip \\ 
x\sqcup x^{-} = 
\text{€}R \wedge \forall z \exists w \left[zRw\right]
\end{array}\right) \Rightarrow 
\exists X \left[y=\text{€}X \wedge X \text{€}\mathcal{I}\right]
\right]  
\label{2.13a}
\end{equation}
and 
\begin{equation}
\forall R\forall x,y \left[\left(
\begin{array}{l}
\mathbf{I}\left( x^-\right)  \wedge \lnot \frown \left( x\sqcup x^{-},y\right) \wedge \medskip \\ 
x\sqcup x^{-} = 
\text{€}R \wedge \forall z \exists w \left[zRw\right]
\end{array}\right) \Rightarrow 
\forall X \left[y=\text{€}X \Rightarrow \lnot X \text{€}\mathcal{I}\right]
\right] .
\label{2.14a}
\end{equation}

To proceed, we now need to reproduce Frege's definition {\greektext{Q}}, which he introduces in \S~II.173. This is the definition of the ``domain'' of a class. Although Frege appeals to it only in the case where the relevant class contains only extensions of binary functional relations whose inverses are also functional---that is, this class is the extension of a concept under which only such extensions fall---the definition itself is more general. If definitions {\greektext{E}}[{\sf{F}}$_2^{\mathsf{D}}$] and {\greektext{B}}[{\sf{F}}$_2^{\mathsf{D}}$] were admissible, this definition could be faithfully rewritten in $\mathfrak{L}^{\mathsf{F}_{\mathsf{D}}}$ as follows:
\begin{equation}
\forall x\left[
\text{ð}x =  \text{€}
\left[z: z \frown x \vee \exists y
\left[
y \frown x \wedge 
\left(
z = \fgeU y \vee z =  y \rotatebox{90}{[} \fgeU y
\right)
\right]
\right]
\right].
\tag{{\greektext{Q}}[{\sf{F}}$_2^{\mathsf{D}}$]}
\end{equation}
However, like definitions {\greektext{E}}[{\sf{F}}$_2^{\mathsf{D}}$] and {\greektext{B}}[{\sf{F}}$_2^{\mathsf{D}}$], this definition is not only inadmissible within ${\mathsf{F}}^{\mathsf{D}^{\mathsf{PC}}}_{2}$, but also such that the definition
\begin{equation}
\forall x\left[ \text{ð}x =\text{€}
\left[z: \frown \left(z,x\right) \vee \exists y
\left[
\frown \left(y ,x \right) \wedge 
\left(
z = y^- \vee z =  y \sqcup y^- 
\right)
\right]
\right]\right],
\tag{{\greektext{Q}$^{\mathsf{PC}}$}}
\end{equation}
which results from it by replacing the predicate constants defined by {\greektext{A}}[${\mathsf{F}}^{\mathsf{D}}_{2}$], {\greektext{E}}[{\sf{F}}$_2^{\mathsf{D}}$], and {\greektext{B}}[{\sf{F}}$_2^{\mathsf{D}}$] with the corresponding open formulas fixed by {\greektext{A}}[{\sf{F}}$^\mathsf{D^{\mathsf{PC}}}_2$], {\greektext{E}}[{\sf{F}}$^\mathsf{D^{\mathsf{PC}}}_2$], and {\greektext{B}}[{\sf{F}}$^\mathsf{D^{\mathsf{PC}}}_2$], is also inadmissible within this theory.

In this case, however, no auxiliary definition like {\sc{Inv}} or {\sc{Comps}} is required. The following abbreviation-clause suffices to perform, within ${\mathsf{F}}^{\mathsf{D}^{\mathsf{PC}}}_{2}$, the same task that Frege assigns to his definition {\greektext{Q}}:
\begin{equation}
y=\text{ð}x=_{abbr.}\exists Y\left[ 
\begin{array}{l}
y=\text{€}Y\wedge \medskip  \\
\forall z \left[ Yz  \Leftrightarrow 
\left(
\begin{array}{l}
\frown \left(z,x\right)  \vee  \medskip \\
\exists w 
\left[
\frown \left(w ,x \right) \wedge 
\left(
z = w^- \vee z =  w \sqcup w^- 
\right)
\right]
\end{array}
\right)\right]
\end{array}
\right].
\tag{{{\greektext{Q}}[{\sf{F}}$^\mathsf{D^{\mathsf{PC}}}_2$]}}
\end{equation}%
In Frege's terminology, asserting that $\mathbf{y}=\text{ð}\mathbf{x}$ is thus tantamount to asserting that $\mathbf{y}$ is the ``domain'' of $\mathbf{x}$.

From this abbreviation clause, it immediately follows that only the extension of a concept can serve as the domain $\text{ð}\mathbf{x}$ of whatsoever object $\mathbf{x}$. Suppose that $\mathbf{x}$ is not the extension of a concept. From {\greektext{A}}[${\mathsf{F}}^{\mathsf{D}}_{2}$], it follows that $\forall z \left[ \lnot \frown \left(z, \mathbf{x} \right)\right]$. Hence, if  $\mathbf{x}$ is such an object, then an object $\mathbf{y}$ serves as its domain $\text{ð}\mathbf{x}$ if and only if it is the extension of the empty concept, that is, $\mathbf{y}=\text{€}\left[x : x \neq x \right]$.

Let us then suppose that $\mathbf{x}=\text{€}\mathbf{X}$ and $\mathbf{y}=\text{€}\mathbf{Y}$ for two given concepts $\mathbf{X}$ and $\mathbf{Y}$. From {{\greektext{Q}}[{\sf{F}}$^\mathsf{D^{\mathsf{PC}}}_2$]}, it follows that $\mathbf{y}=\text{ð}\mathbf{x}$ if and only if $\mathbf{Y}$ is such that:
\begin{equation}
\forall z\left[ \mathbf{Y}z  \Leftrightarrow 
\left( \mathbf{X}z \vee 
\exists w \left[
\mathbf{X}w  \wedge 
\left(z = w^- \vee z =  w \sqcup w^- \right)\right]\right)\right].
\end{equation}
If $\mathbf{w}$ is an object whatsoever (if any) other than the extension of a binary relation, then $\forall z\left[z \neq \mathbf{w}^- \wedge z \neq \mathbf{w} \sqcup \mathbf{w}^- \right]$. Hence, if no extension of a binary relation falls under $\mathbf{X}$, then $\mathbf{y}=\text{ð}\mathbf{x}$ if and only if $\mathbf{X}$ and $\mathbf{Y}$ are coextensional.
If, instead, $\mathbf{w}$ is the extension of a binary relation $\mathbf{R}$ and it falls under $\mathbf{X}$, then it also falls under $\mathbf{Y}$, and so do $\mathbf{w}^-$ and $\mathbf{w} \sqcup \mathbf{w}^-$. In this case, $\mathbf{w}^-$ is simply $\text{€}\mathbf{R}^-$; and if $\mathbf{R}^-$ is functional and $\mathbf{R}$ left-total, then $\mathbf{w} \sqcup \mathbf{w}^-$ is, as we have seen above, the extension of the identity relation. Hence, if only extensions of binary left-total relations whose inverses are functional fall under $\mathbf{X}$, then $\mathbf{y}=\text{ð}\mathbf{x}$ if and only if $\mathbf{y}$ is the extension of a concept under which fall all the extensions falling under $\mathbf{X}$, plus the extensions of the inverse relations of those whose extensions fall under $\mathbf{X}$ itself, plus the extension of the identity relation. This is in fact the only relevant case for Frege's definition of domains of magnitudes.

Abbreviation-clause {\greektext{Q}}[{\sf{F}}$^\mathsf{D^{\mathsf{PC}}}_{2}$] licenses the use of the term `$\text{ð}x$' and, in particular, makes the open formula `$\text{ð}x=\text{€}X$' well-formed. This allows us to introduce the following new abbreviation-clauses: 
\begin{equation}
\frown \left( y,\text{ð}x\right) =_{abbr.}\exists X\left[ \text{ð}x=\text{€}X\wedge Xy \right];  
\label{2.16}
\end{equation}%
\begin{equation}
\frown \left( y\sqcup z,\text{ð}x\right) =_{abbr.}\exists X\left[ \text{ð}x=%
\text{€}X\wedge X\left( y\sqcup z\right) \right];
\label{2.17}
\end{equation}%
\begin{equation}
\frown \left( y\sqcup z^{-},\text{ð}x\right) =_{abbr.}\exists X\left[ \text{ð}%
x=\text{€}X\wedge X\left( y\sqcup z^{-}\right) \right]; 
\label{2.18}
\end{equation}%
\begin{equation}
\frown \left( y^{-}\sqcup z,\text{ð}x\right) =_{abbr.}\exists X\left[ \text{ð}%
x=\text{€}X\wedge X\left( y^{-}\sqcup z\right) \right].  
\label{2.19}
\end{equation}

It is easy to see that:
\begin{description}
\item --- According to (\ref{2.16}), asserting that $\frown \left( \mathbf{y},\text{ð}\mathbf{x}\right)$ is tantamount to asserting that $\text{ð}\mathbf{x}$ is the extension of a concept under which $\mathbf{y}$ falls, which makes this concept (and the corresponding class) nonempty;
\item ---  According to (\ref{2.17}), asserting that $\frown \left( \mathbf{y} \sqcup \mathbf{z},\text{ð}\mathbf{x}\right)$ is tantamount to asserting that $\text{ð}\mathbf{x}$ is the extension of a concept under which falls the extension of the relation resulting from the composition of two binary relations whose extensions are $\mathbf{y}$ and $\mathbf{z}$;
\item --- Analogously, according to (\ref{2.18}), asserting that $\frown \left( \mathbf{y} \sqcup \mathbf{z}^-,\text{ð}\mathbf{x}\right)$ is tantamount to asserting that $\text{ð}\mathbf{x}$ is the extension of a concept under which falls the extension of the relation resulting from the composition of two binary relations whose extensions are $\mathbf{y}$ and $\mathbf{z}^-$;
\item --- Again, according to (\ref{2.19}), asserting that $\frown \left( \mathbf{y}^- \sqcup \mathbf{z},\text{ð}\mathbf{x}\right)$ is tantamount to asserting that $\text{ð}\mathbf{x}$ is the extension of a concept under which falls the extension of the relation resulting from the composition of two binary relations whose extensions are $\mathbf{y}^-$ and $\mathbf{z}$.
\end{description}

\subsection{Positival classes\label{sect.PVC}}

We are now able to reproduce Frege's definition of positival classes, namely his definition {\greektext{Y}}, introduced in \S~II.175.

Informally speaking, this definition defines a concept (the concept of a positival class) such that:
\begin{description} 
\item (\textit{a})~The objects falling under it (i.e., the positival classes themselves) are extensions of concepts under which only extensions of binary relations fall;
\item (\textit{b})~These relations are all functional, and their inverses are also functional; 
\item (\textit{c})~Moreover, they are all permutations on the same underlying domain of objects; 
\item (\textit{d})~They do not contain the identity relation (or permutation); 
\item (\textit{e})~If any $x$ is a positival class (that is, it falls under the concept defined by this definition {\greektext{Y}}) and any $y$ and $z$ belong to this class (i.e., they fall under the concept whose extension is $x$), then:
\begin{description} 
\item (\textit{e}$_1$)~$y\sqcup z$ also belongs to this same class (i.e., it falls under the same concept whose extension is $x$); 
\item (\textit{e}$_2$)~$y\sqcup z^{-}$ belongs to the domain of this class (i.e., it falls under the concept whose extension is this domain); 
\item (\textit{e}$_3$)~the same holds for $y^{-}\sqcup z$.
\end{description}
\end{description}

If definitions {\greektext{G}}[{\sf{F}}$_2^{\mathsf{D}}$], {\greektext{E}}[{\sf{F}}$_2^{\mathsf{D}}$], and {\greektext{B}}[{\sf{F}}$_2^{\mathsf{D}}$] had been admitted, this definition could be faithfully rewritten in $\mathfrak{L}^{\mathsf{F}_{\mathsf{D}}}$ as follows:
\begin{equation}
\forall x
\left[
\fgef x\Leftrightarrow \forall y\left[ 
\begin{array}{l}
y\frown x\Rightarrow \medskip \\
\qquad\left[ 
\begin{array}{l}
\forall z\left[ z\frown x\Rightarrow \left[ 
\begin{array}{l}
y \rotatebox{90}{[}\,  z\frown x\, \wedge \medskip \\ 
y \rotatebox{90}{[}\,  \fgeU z \frown \text{ð}x\, \wedge \medskip \\ 
\fgeU y \rotatebox{90}{[}\,  z\frown \text{ð}x\, \wedge \medskip \\ 
\forall w\left[ 
\begin{array}{l}
\exists v\left[ w\frown \left( v\frown y\right) \right]
\Leftrightarrow \medskip \\ 
~~~\exists v\left[ v\frown \left( w\frown z\right) \right]%
\end{array}%
\right]%
\end{array}%
\right] \right] \wedge \medskip \\ 
y=\text{€}\left[ w,v:w\frown \left( v\frown y\right) \right] \wedge
\mathbf{I}\fgeU y \wedge \mathbf{I}y \,\wedge \medskip \\  \lnot \left( y \rotatebox{90}{[}\, \fgeU y \frown
x\right)%
\end{array}%
\right] 
\end{array}
\right] \right],  
\tag{\greektext{Y}[${\mathsf{F}}^{\mathsf{D}}_{2}$]}
\end{equation}%
which, of course, is not admissible within  {\sf{F}}$^\mathsf{D^{\mathsf{PC}}}_2$.

To render this definition within {\sf{F}}$^\mathsf{D^{\mathsf{PC}}}_2$, it is not sufficient to rely on the aforementioned abbreviation-clauses to replace all occurrences of predicate constants that appear in this definition, but are not definable within this theory, with the corresponding formulas fixed by those clauses. The issue lies with the conjunct  `$y=\text{€}\left[w,v : w \frown \left(v\frown y\right)\right] $', since the extension $\text{€}\left[w,v: w \frown \left(v\frown \mathbf{y}\right)\right]$ of the relation $\left[w,v: w \frown \left(v\frown \mathbf{y}\right)\right]$, defined via {\greektext{A}}$^{\star}$[{$\mathsf{F}^\mathsf{D}_2$]}, is not only ill-defined within {\sf{F}}$^\mathsf{D^{\mathsf{PC}}}_2$, but also such that the  extension $\text{€}\left[w,v: \, \frown \left(w,v, \mathbf{y}\right)\right]$ of the relation $\left[w,v: \, \frown \left(w,v, \mathbf{y}\right)\right]$ fixed via the abbreviation-clause {\greektext{A}}$^{\star}$[${\mathsf{F}}^{\mathsf{D}^{\mathsf{PC}}}_{2}$] is likewise ill-defined within this same theory. The reason is simply that the right-hand side of {\greektext{A}}$^{\star}$[{\sf{F}}$_2^{\mathsf{D}}$] is identical to that of {\greektext{A}}$^{\star}$[${\mathsf{F}}^{\mathsf{D}^{\mathsf{PC}}}_{2}$], and involves a second-order quantifier.

This problem cannot be resolved, but it can be circumvented. To this end, it suffices to observe that the conjunct in question---namely, `$y=\text{€}\left[w,v:\exists R\left[y=\text{€}R\wedge wRv\right]\right]$', according to {\greektext{A}}$^{\star}$[{\sf{F}}$_2^{\mathsf{D}}$]---serves only to express the requirement that $y$ be the extension of a first-level binary relation (as Frege clearly indicates in \S~II.165). This conjunct can therefore be replaced by the simpler one: `$\exists R\left[y= \text{€}R \right]$'. This leads us to the following abbreviation-clause:
\begin{equation}
 \fgef \left( x\right) =_{abbr.} \\
\forall_{\left(\frown x\right)}y
\left[
\begin{array}{l}
\forall_{\left(\frown x\right)}z
\left[
\begin{array}{l}
\frown \left(y \sqcup  z, x\right) \wedge \medskip \\ 
\frown \left( y \sqcup  z^-,  \text{ð}x\right) \wedge \medskip \\ 
\frown \left( y^- \sqcup  z, \text{ð}x\right) \wedge \medskip \\ 
\forall w\left[ 
\begin{array}{l}
\exists v\left[ \frown \left(w, v, y \right)\right] \Leftrightarrow \medskip \\ 
~~~\exists v\left[ 
\frown \left(v, w, z \right)
\right]%
\end{array}%
\right]
\end{array}%
\right] 
\wedge \medskip \\ 
\exists R
\left[y= \text{€}R \right] \wedge
\mathbf{I} \left(y^- \right) \wedge \mathbf{I}\left(y\right) \wedge
\lnot \frown \left( y \sqcup y^-, x\right)%
\end{array}
\right], 
\tag{{{\greektext{Y}}[{\sf{F}}$^\mathsf{D^{\mathsf{PC}}}_2$]}}
\end{equation}
where `$\forall_{\left(\frown x\right)}y\left[\phi\right]$' stands for `$\forall y\left[\frown\left(y,x\right) \Rightarrow \phi\right]$'\footnote{Analogously, I will write in what follows `$\exists_{\left(\frown x\right)}y\left[\phi\right]$' for `$\exists y\left[\frown\left(y,x\right) \wedge \phi\right]$', and, in general, `$\forall_{\left(\psi\right)}x\left[\phi \right]$' and `$\exists_{\left(\psi\right)}x\left[\phi\right]$' for` $\forall x\left[\psi\left(x\right) \Rightarrow \phi\right]$' and `$\exists x\left[\psi\left(x\right) \wedge \phi\right]$', respectively.}.

To compare this clause with the informal characterisation above, observe that:
\begin{description}
\item ---~The conjunct `$\exists R \left[y= \text{€}R \right]$' expresses condition (\textit{a});
\item ---~The conjunct `$\mathbf{I} \left(y^- \right) \wedge \mathbf{I}\left(y\right)$' expresses condition (\textit{b});
\item ---~In the presence of the conjunct `$\lnot \frown \left( y \sqcup y^-, x\right)$', the conjunct $$\text{`}\forall_{\left(\frown x\right)}z\left[\forall w\left[\exists v\left[ \frown \left(w, v, y \right)\right] \Leftrightarrow \exists v\left[ \frown \left(v, w, z \right)\right]\right]\right]\text{'}$$---which reduces to 
$$ 
\text{`}\forall_{\left(\frown x\right)}z\left[\forall w\left[ \exists R,S \left[\left(y=  \text{€}R \wedge z=  \text{€}S \right) \Rightarrow \left[\exists v\left[ wRv \right] \Leftrightarrow \exists v\left[ vSw \right] \right]\right]\right]\right]\text{'}
$$ 
according to {\greektext{A}}$^{\star}$[{\sf{F}}$_2^{\mathsf{D}}$]---expresses condition (\textit{c});
\item ---~In the presence of the conjunct `$\mathbf{I} \left(y^- \right)$', the conjunct `$\lnot \frown \left( y \sqcup y^-, x\right)$' expresses condition (\textit{d});
\item ---~The conjunct `$\forall_{\left(\frown x\right)}z\left[\frown \left(y \sqcup  z, x\right)\right]$' expresses condition (\textit{e}$_1$);
\item ---~The conjunct `$\forall_{\left(\frown x\right)}z\left[\frown \left( y \sqcup  z^-,  \text{ð}x\right) \right]$' expresses condition (\textit{e}$_2$);
\item ---~The conjunct `$\forall_{\left(\frown x\right)}z\left[\frown \left( y^- \sqcup  z, \text{ð}x\right) \right]$' expresses condition (\textit{e}$_3$).
\end{description} 

An explanation may be necessary regarding the expression of condition (\textit{c}). Let $\mathbf{x}$ be an object satisfying the right-hand side of {{\greektext{Y}}[{\sf{F}}$^\mathsf{D^{\mathsf{PC}}}_2$]}. It cannot but be the extension of a concept; let this concept be $\mathbf{X}$. Suppose it is not empty, and let $\mathbf{y}$ be an object falling under it. In that case, $\mathbf{x}$ is a nonempty positival class, and $\mathbf{y}$ is the extension of a binary relation $\mathbf{R}$ belonging to it. Let $\mathbf{z}$ likewise be an object falling under $\mathbf{X}$---whether distinct from $\mathbf{y}$ or not---and let $\mathbf{S}$ be the binary relation of which it is the extension. We will have that  $\forall w\left[\exists v\left[w\mathbf{R}v\right] \Leftrightarrow \exists v\left[v\mathbf{S}w\right]\right]$. It suffices to take $\mathbf{z}$ as identical with $\mathbf{y}$ to conclude that $ \forall w\left[\exists v\left[w\mathbf{R}v\right] \Leftrightarrow \exists v\left[v\mathbf{R}w\right]\right]$. Since $\mathbf{y}$ and $\mathbf{z}$ have been subjected to no condition other than that ot falling under $\mathbf{X}$, it follows that all nonempty (binary) relations (if any) whose extensions belong to $\mathbf{x}$ are (both left- and \mbox{right-)total} over the same domain of objects. This, however, is still insufficient to guarantee that $\mathbf{x}$ is a class of permutations, for nothing prevents $\mathbf{y}$ from being the empty binary relation. If that were the case, we would have that $\forall w, v\left[\lnot w\mathbf{R}v\right]$, and $\mathbf{z}$ would likewise be such that $\forall w,v\left[\lnot v\mathbf{S}w\right]$. It would then coincide with $\mathbf{y}$, and, although nonempty, $\mathbf{x}$ would contain only the extension of the empty binary relation, which is not a permutation. This possibility is ruled out by the conjunct `$\lnot \frown \left( y \sqcup y^-, x\right)$'  (regardless of the requirement that $\mathbf{R}^-$ be functional), since if $\mathbf{y}$ were such a relation, it would coincide with $\mathbf{y}\sqcup \mathbf{y}^-$, and thus fail to satisfy that conjunct. This guarantees that nonempty positival classes (if any) satisfy condition (\textit{c}).

Frege expresses this fact as follows (\citealt{FregeGG}, \S~II.175; \citeyear{FregeGGE}, p.~171$_2$):
\begin{quote}
For every Relation, there is a first class of objects that can occur as first members of the Relation, and a second class of objects that can occur as second members of the Relation\footnote{In agreement with the usage adopted in \cite{FregeGGE}, the English term `Relation', with a capital `R' is used to translate the German `Relation', which Frege employs as a shorthand for the extension of a binary relation---which he names `Beziehung'. We can then take $\mathbf{y}$ and $\mathbf{z}$ to be Relations. According  to Frege's established usage, the objects that can occur as first members of $\mathbf{y}$ and as second members of $\mathbf{z}$ are then the objects $w$ such that $\exists v\left[w\mathbf{R}v\right]$ and $\exists v\left[v\mathbf{S}w\right]$, respectively.}. We now require that the first class belonging to a Relation {\greektext{P}} coincides with the second class belonging to a Relation {\greektext{K}} if {\greektext{P}} and {\greektext{K}} belong to the same positival class. Thereby it is also stated that the first class belonging to {\greektext{P}} coincides with the second. Accordingly, for each positival class {\greektext{S}} there is a single class of objects that can occur both as first and as second members of each Relation belonging to {\greektext{S}}\footnote{At the beginning of \S~II.164, Frege moreover observes that (\citealt{FregeGG}, \S~II.164; \citeyear{FregeGGE}, pp.~160$_2$-161$_2$)
\begin{quote}
[\ldots] the magnitudes whose ratios are irrational [\textit{sic}] numbers [\ldots] will be Relations; and they must not be empty [\ldots]. For such relations have the same extension; there is only one empty Relation. We could not define any real number with it. If $q$ is the empty Relation, then $\fgeU q$ is the same; likewise $q  \rotatebox{90}{[}  \fgeU q$. Also the composition of Relations on our domain of magnitudes cannot result in the empty Relation; yet that would happen if there were no object to which some object stood in the first Relation and which also stood to some object in the second Relation.
\end{quote}}.
\end{quote}

Consider now condition (\textit{a}). The replacement of `$y=\text{€}\left[w,v : w \frown \left(v\frown y\right)\right]$' with `$\exists R \left[y= \text{€}R \right]$' could not have been straightforwardly performed within Frege's system, since this system does not include quantification restricted to binary relations, rather than to two-argument functions in general. This is not a reason to conclude that Frege lacked any appropriate means to analogously circumvent the problem. He might indeed have had recourse to several alternative ways of expressing the requirement that $y$ be the extension of a binary relation, without appealing to an impredicative use of his substitution rule. He could have resorted, for instance, to a conjunction like the following:
$$
\text{`}\GGnot\GGquant{\mathfrak{f}}\GGconditional{y=\text{\greektext{>a}}\text{\greektext{>e}}\mathfrak{f}\left(\text{\greektext{a}},\text{\greektext{e}}\right)}
{\GGnot\GGquant{\mathfrak{a}}\GGquant{\mathfrak{b}}\GGquant{\mathfrak{c}}\GGconditional{\mathfrak{f}\left(\mathfrak{b},\mathfrak{c}\right)=\mathfrak{a}}{\GGconditional{\GGnot\mathfrak{a}=\GGquant{\mathfrak{d}}\mathfrak{d}=\mathfrak{d}}{\mathfrak{a}=\GGnot\GGquant{\mathfrak{d}}\mathfrak{d}=\mathfrak{d}}}}\text{'}~\raisebox{-20pt}{,}
$$
which, in his language, expresses the condition that $y$ is the value-range of a first-level binary function whose value is either the True (here denoted by `$\GGquant{\mathfrak{d}}\mathfrak{d}=\mathfrak{d}$') or the False (here denoted by `$\GGnot\GGquant{\mathfrak{d}}\mathfrak{d}=\mathfrak{d}$'), that is, the extension of a first-level binary relation, as required. Hence, this does not appear to be a difficulty that could have prevented Frege from restating his definition in a way that avoids inconsistency.

Taken together, conditions (\textit{d}) and (\textit{e}$_1$) entail that if the extension of a permutation belongs to a positival class, the extension of its inverse does not. Conditions (\textit{d}) and (\textit{e}) entail that if the extensions of two permutations belong to the domain of a positival class, then so does the extension of their composition. The case in which one of these permutations is the identity relation is trivial. If both extensions belong to the class, this is ensured directly by condition (\textit{e}$_1$). If the first belongs to the class and the second does not, this is ensured by condition (\textit{e}$_2$). If the second belongs to the class and the first does not, this is ensured by condition (\textit{e}$_3$). Finally, if neither extension belongs to the class, their inverses do; hence, if the former two are $\mathbf{x}$ and $\mathbf{y}$, then by condition (\textit{e$_1$}), $\mathbf{y}^- \sqcup \mathbf{x}^- = \left(\mathbf{x} \sqcup \mathbf{y}\right)^-$ belongs to the class, and $\mathbf{x} \sqcup \mathbf{y}$ belongs then to its domain. 

Since the composition of binary relations is, by definition, associative, it is easy to see that the abbreviation-clause {{{\greektext{Y}}[{\sf{F}}$^\mathsf{D^{\mathsf{PC}}}_2$]}} characterises positival classes as, in modern terms, additive semigroups of (extensions of) permutations, whose addition is the operation $\sqcup$ induced by the composition of binary relations, and whose domains are the groups they generate, with the extension of the identity relation as the identity element, and $x^{-}$ as the inverse of any element $x$ in the group.

The distinction between the semigroup given by the positival class and the full group given by its domain also makes it straightforward to define a total order both on the semigroup and on the group as a whole (as shown in the next \S).
 
Finally, note that condition (\textit{e}$_3$) is independent of the others (as proved in \citealt{ADN1987}), and is required to prove that the domain of a positival class is closed under $\sqcup$ in the case where the second extension belongs to the class and the first does not (see \citealt{Dummett1991}, p.~288). Frege does not state this explicitly, but he appeals to this condition in \S~II.217---while proving (in \S\S~II.215-244) that $\sqcup$ is commutative on a positival class---by observing that, without this condition, he was unable to infer that $\mathbf{y}^- \sqcup \mathbf{x}$ belongs to the class if $\mathbf{x}^- \sqcup \mathbf{y}$ does not (which is, instead, obvious if one assumes that from this last fact it follows that $\mathbf{x}^- \sqcup \mathbf{y}$ belongs to the domain of the class).

\subsection{Positive Classes\label{sect.PC}}

We are now ready to move on to the definition of positive classes. In short, these are positival classes that are both dense and Dedekind-complete. To make these two additional conditions meaningful, we need to define an order on positival classes.

To this end, Frege simply observes (in \S~II.187) that if $\Pi$ and $\text{K}$ belong to a positival class $\Sigma$, then one can ``read'' `$\Pi \rotatebox{90}{[} \fgeU \text{K} \frown \Sigma$' as `$\Pi$ is greater than $\text{K}$ in the $\Sigma$-domain'. Rephrased in the language of {\sf{F}}$^\mathsf{D^{\mathsf{PC}}}_2$, this means that if $\mathbf{y}$ and $\mathbf{z}$ belong to a positival class $\mathbf{x}$, then the relation that $\mathbf{y}$ bears to $\mathbf{z}$ when $\frown \left(\mathbf{y}\sqcup \mathbf{z}^-, \mathbf{x}\right)$ functions as a (total) strict order on $\text{ð}\mathbf{x}$, and thus also on $\mathbf{x}$ itself.

This is both easy to grasp---since this relation mimics the idea that the sum of $\mathbf{y}$ and the inverse of $\mathbf{z}$ is positive---and easy to prove. It is also clear that the condition requiring $\mathbf{y}$ and $\mathbf{z}$ to belong to a positival class (as opposed to its domain) is dispensable: one could equivalently state that the same relation functions as a (total) strict order on the domain of such a class, even if $\mathbf{y}$ and $\mathbf{z}$ merely belong to that domain. It is, however, significant that Frege does not exploit this fact, choosing instead to work directly with positival (and subsequently positive) classes as such.

This motivates the following abbreviation-clause, which corresponds to no explicit definition given by Frege (who limits himself to the informal remark above), but facilitates the expression of the order-relation on the domain of a positival class: 
\begin{equation}
<_{\left(x\right)}\hspace{-.1cm}\left(z,y\right) =_{abbr.} \fgef \left(x\right) \wedge \frown \left(y,x \right) \wedge \frown \left(z,x \right)
\wedge \frown \left(y \sqcup z^-, x\right).
\tag{{\sc{StOrd}}[{\sf{F}}$^\mathsf{D^{\mathsf{PC}}}_2$]}
\end{equation}

For future reference, it is important to note that this clause immediately implies that the order is right-invariant. If $\mathbf{x}$ is a positival class and $\mathbf{y}$, $\mathbf{z}$, and $\mathbf{t}$ belong to it, then according to this clause, asserting that $<_{\left(x\right)}\hspace{-.1cm}\left(\mathbf{z}\sqcup \mathbf{t},\mathbf{y} \sqcup \mathbf{t}\right)$ is equivalent to asserting that
$$
\left(\mathbf{y} \sqcup \mathbf{t}\right) \sqcup \left(\mathbf{z} \sqcup \mathbf{t}\right)^{-} =
\left(\mathbf{y} \sqcup \mathbf{t}\right) \sqcup \left(\mathbf{t}^{-} \sqcup \mathbf{z}^{-} \right) =
\mathbf{y} \sqcup \mathbf{z}^{-}
$$
belongs to the class, that is, $<_{\left(x\right)}\hspace{-.1cm}\left(\mathbf{z},\mathbf{y}\right)$. The same argument does not apply to show that the order is also left-invariant. Frege proves this later, in \S~II.222 (Theorem 646), by appealing to condition (\textit{e}$_3$), and only for positive classes.

With clause {\sc{StOrd}}[{\sf{F}}$^\mathsf{D^{\mathsf{PC}}}_2$] in hand, we can introduce another abbreviation-clause, which likewise does not correspond to any explicit definition by Frege (who instead directly expresses the corresponding condition through the correlate of its right-hand side in his own notation, without resorting to any new constant):
\begin{equation}
\text{\DH }\left( x\right) =_{abbr.} \\ \fgef\left( x\right) \wedge \forall_{\left(\frown x\right)}y%
 \exists_{\left(\frown x\right)} z\left[<_{\left(x\right)}\hspace{-.1cm}\left(z,y\right) ) \right].
\tag{{\sc{Dens}}[{\sf{F}}$^\mathsf{D^{\mathsf{PC}}}_2$]}
\end{equation}
This makes asserting that $\text{\DH }\left( \mathbf{x}\right)$ tantamount to asserting that $\mathbf{x}$ is a positival class such that, for any extension (of a permutation) in it, there exists another such extension in it that is smaller---i.e., a dense positival class.

 Expressing the Dedekind-completeness condition within {\sf{F}$^\mathsf{D^{\mathsf{PC}}}_2$} requires more work. Frege expresses it by requiring that any downward-closed and non-total (i.e. proper) subclass of a positival class have an ``\textit{obere Grenze}'' (\citealt{FregeGG}, \S\S~II.175 and 193). The term admits various literal translations, and is rendered in \cite{FregeGGE} both as `upper bound' (p.~170) and `upper limit' (pp.~171 and 187). As noted by Dummett (\citeyear{Dummett1991}, p.~289), Frege uses this term to refer to what we would now call `least upper bound'. In particular, this is the least upper bound of a bounded and non-total subset of a totally ordered set. However, rather than considering such a subset, Frege considers a downward-closed subclass of a positival class. In what follows, I will therefore refer to Frege's ``\textit{obere Grenze}'' as the least upper bound (if any) of such a subclass.

If a positival class is identified with an additive totally ordered semigroup, as explained above, Frege's way of expressing the Dedekind-completeness condition might appear surprising. The surprise vanishes when one reasons as follows. A downward-closed subclass of a positival class is a subclass of it that contains all elements of this class that are smaller than a certain element of it, say $\mathbf{z}$. This condition says nothing about the elements greater than $\mathbf{z}$. If the subclass in question also contains some of those, then $\mathbf{z}$ is, of course, not its least upper bound; if it contains none of them, then $\mathbf{z}$ is its least upper bound. Hence, supposing that such a downward-closed subclass is non-total makes it coincide---or, at least include as a proper sub-class---the left partition of a Dedekind cut on the totally ordered semigroup given by the relevant positival class---except for the (usual, but not mandatory) condition that this partition contains no greatest element. Frege's requirement is thus equivalent to the Dedekind-like condition that a positival class contains the least upper bound for the left partition of any cut on it. This makes the equivalence between Frege's condition and that of Dedekind-completeness manifest\footnote{What may cause a downward-closed, non-total subclass $\mathbf{y}$ of a positival class $\mathbf{x}$ to include the left partition of a Dedekind cut on the corresponding semigroup as a proper subclass, rather than coincide with it, is not only the possibility that $\mathbf{y}$ contains the greatest element of that partition (if any)---while this is not intended to belong to the partition itself---but also the possibility that $\mathbf{y}$ contains some element of $\mathbf{x}$ greater than some other element of $\mathbf{x}$ that does not itself belong to $\mathbf{y}$. In set-theoretic terms, a simple case is given by the set $\left\{w: w<\mathbf{r} \vee \mathbf{r}'<w\right\}$, where $\mathbf{r}$ and $\mathbf{r}'$ are any two elements of $\mathbf{x}$ such that $\mathbf{r} < v < \mathbf{r}'$ for some other element $v$ of $\mathbf{x}$. It is clear that this possibility in no way affects the equivalence between Freges condition and that of Dedekind completeness.\label{ft.FDCCDC}}

To express this condition, Frege appeals to definition {\greektext{W}}, which he introduces in \S~II.193. As in the case of definition {\greektext{Q}}, this is a fully general definition that applies to any class, not just to positival ones. When faithfully rewritten in $\mathfrak{L}^{\mathsf{F}_{\mathsf{D}}}$, it takes the following form:
\begin{equation}
\forall x,y \left[x \Finv y = \text{€}\left[z: \forall w \left[
\left(w \frown x \wedge z \sqcup \fgeU w \frown x \right) 
\Rightarrow w \frown y  \right] \right]
\right].
\tag{{\greektext{W}}[${\mathsf{F}}^{\mathsf{D}}_{2}$]}
\end{equation}

If $\mathbf{x}$ is a positival class and $\mathbf{y}$ a subclass of it, this definition makes $\mathbf{x} \Finv\mathbf{y}$ the extension of the concept $\mathbf{Z_\mathbf{y}}$ under which $z$ falls if and only if every extension $w$ (if any) that belongs to $\mathbf{x}$ and is smaller than $z$ in it also belongs to $\mathbf{y}$. According to this definition, asserting that $\mathbf{z}$ falls under this concept---namely, that $\mathbf{z} \frown \mathbf{x} \Finv\mathbf{y}$ (i.e., that it belongs to $\mathbf{x} \Finv\mathbf{y}$)---is not tantamount to asserting that $\mathbf{z}$ falls under the concept of which $\mathbf{y}$ is the extension, i.e., that it belongs to $\mathbf{y}$ itself. As we will see below, this is, in particular, not necessarily the case for the least upper bound of $\mathbf{y}$\footnote{For a more general, though irrelevant, case in the present context, see footnote \ref{ft.FDCCDC}, above.}. Rather, as Dummett aptly puts it, this means that $\mathbf{z}$ is an ``upper rim'' of $\mathbf{y}$ (\citealt{Dummett1991}, p.~288). In other words, $\mathbf{y}$ and $\mathbf{x} \Finv\mathbf{y}$ do not necessarily coincide: the former is a downward-closed subclass of $\mathbf{x}$, the latter is the class of its upper rims, and they may differ---and, indeed, they do whenever the latter contains the least upper bound of the former, while the former does not.

Once again, this definition is not admissible within $\mathsf{F}^{\mathsf{D}^{\mathsf{PC}}}_{2}$, nor is the definition obtained from it by replacing the predicate constants defined by {\greektext{A}}[${\mathsf{F}}^{\mathsf{D}}_{2}$] and {\greektext{E}}[{\sf{F}}$_2^{\mathsf{D}}$] with the open formulas fixed by {{\greektext{A}}[{\sf{F}}$^\mathsf{D^{\mathsf{PC}}}_2$]} and {{\greektext{E}}[{\sf{F}}$^\mathsf{D^{\mathsf{PC}}}_2$]}.

However, what matters for Frege's definition of positive classes is neither the downward-closed subclass of a positival class nor the class of its upper rims, but rather the condition that obtains when a subclass of a positival class is downward-closed---namely, it admits an upper rim. This condition can be safely expressed within $\mathsf{F}_{2}^{\mathsf{D}^{\mathsf{PC}}}$ through the following abbreviation-clause:
\begin{equation}
\Finv _{\left( x\right) }\left( y\right) \left( z\right) =_{abbr.}
\left\{ 
\begin{array}{l}
\fgef \left( x\right) \wedge  \frown \left( z,x\right) \wedge
\forall_{\left(\frown y\right)}v\left[\frown \left(
v,x\right) \right] \wedge \medskip  \\ 
\forall_{\left(\frown x\right)} w\left[<_{\left(x\right)}\hspace{-.1cm}\left(w,z\right)
\Rightarrow \ \frown \left( w,y\right) \right]
\end{array}%
\right. .
\tag{{\greektext{W}}[${\mathsf{F}}^{\mathsf{D}^{\mathsf{PC}}}_{2}$]}
\end{equation}
According to this clause, asserting that $\Finv _{\left( \mathbf{x}\right) }\left( \mathbf{y}\right) \left( \mathbf{z}\right)$ is tantamount to asserting that $\mathbf{x}$ is a positival class containing $\mathbf{z}$, $\mathbf{y}$ is a downward-closed subclass of $\mathbf{x}$, and $\mathbf{z}$ is an upper rim of it.

We encounter a similar issue with the definition of the least upper bound (if any) of a downward-closed subclass of a positival class. Again, Frege defines it as the extension of a concept---namely, the concept under which such a least upper bound uniquely falls. He does so through definition {\greektext{AA}}, introduced in \S~II.193. When faithfully rewritten in $\mathfrak{L}^{\mathsf{F}_{\mathsf{D}}}$, this definition takes the following form:
\begin{equation}
\forall x,y \left[x \text{\textltilde} y = \text{€}\left[z: \left\{
\begin{array}{l}
\fgef x \wedge z \frown x \wedge z \frown  x \Finv y \wedge \medskip \\
\lnot \exists w \left[
w \frown x \Finv y \wedge w \frown x \wedge w \rotatebox{90}{[}  \fgeU z \frown x
\right]
\end{array}
\right.
\right]
\right].
\tag{{\greektext{AA}}[${\mathsf{F}}^{\mathsf{D}}_{2}$]}
\end{equation}
According to this definition, the least upper bound $\mathbf{x} \text{\textltilde} \mathbf{y}$ of the downward-closed subclass $\mathbf{x} \Finv \mathbf{y}$ of the positival class $\mathbf{x}$ is the extension of the concept $\mathbf{Z_\mathbf{y}}$ under which $z$ (uniquely) falls if and only if it is the greatest upper rim of this subclass.

This definition is again inadmissible within ${\mathsf{F}}^{\mathsf{D}^{\mathsf{PC}}}_{2}$. Moreover, it cannot even be reformulated using only well-formed open formulas of this theory, since the theory provides no well-formed term suitable to rephrase the term $x \Finv y$ occurring in the definition. The problem can, however, be resolved by avoiding such a term and instead resorting to an open formula that expresses the condition of being the relevant least upper bound. Here it is:
\begin{equation} 
\text{\textltilde}_{\left( x\right) }\left( y, z\right) =_{abbr.}%
\fgef\left( x\right) \wedge \medskip \\
\Finv _{\left( x\right) }\left( y\right) \left(
z\right) \wedge 
\lnot \exists w\left[ \Finv _{\left( x\right) }\left(
y\right) \left( w\right) \wedge <_{\left(x\right)}\hspace{-.1cm}\left(z,w\right)%
\right].
\tag{{\greektext{AA}}[$\mathsf{F}^{\mathsf{D}^{\mathsf{PC}}}_{2}$]}
\end{equation}
According to this clause, asserting that $\text{\textltilde}_{\left( \mathbf{x}\right)}\left( \mathbf{y},\mathbf{z}\right)$ is tantamount to asserting that $\mathbf{x}$ is a positival class, $\mathbf{y}$ is a subclass of it, and $\mathbf{z}$ is an upper rim of this subclass (which makes the subclass downward-closed), and it is even the greatest upper rim of this subclass---namely, its least upper bound.

We can then easily express Frege's completeness condition through the following abbreviation-clause, which again corresponds to no explicit definition advanced by Frege (who, also in this case, merely expresses the corresponding condition through the correlate of its right-hand side in his own notation, without resorting to any new constant):
\begin{equation}
\text{\c{C}}\left( x\right) =_{abbr.}\forall y\left[ \left[ 
\begin{array}{l}
\exists v\left[ \Finv _{\left( x\right) }\left( y\right) \left( v\right) %
\right] \wedge \medskip  \\ 
\exists w_{\left(\frown x\right)}\left[\lnot \frown \left(
w,y\right) \right] 
\end{array}%
\right] \Rightarrow \exists z\left[ \text{\textltilde}_{\left( x\right)
}\left( y, z\right) \right] \right].
\tag{{\sc{Compl}}[{\sf{F}}$^\mathsf{D^{\mathsf{PC}}}_2$]}
\end{equation}
According to this abbreviation-clause, asserting that $\text{\c{C}}\left( \mathbf{x}\right)$ is tantamount to asserting that, if $\mathbf{x}$ is a positival class, then any nonempty and non-total downward-closed subclass $\mathbf{y}$ of it has a least upper bound.

All is now in place to render Frege's definition of positive classes.  This is the definition {\greektext{AB}} that he advances in \S~II.197.  When it is fully faithfully rewritten in  $\mathfrak{L}^{\mathsf{F}_{\mathsf{D}}}$, this definition takes the following form:
\begin{equation}
\forall x \left[
\fged x \Leftrightarrow  
\left\{
\begin{array}{l}
\fgef x \, \wedge \medskip \\
 \forall y \left[
\left[ 
\begin{array}{l}
\exists v \left[ v \frown x \Finv y \wedge v \frown x\right] %
\wedge \medskip  \\ 
\exists w\left[w \frown x \wedge \lnot w \frown y \right]  
\end{array}%
\right] \Rightarrow \exists z \left[
z \frown x \text{\textltilde} y
\right]
\right] \wedge  \medskip \\
\forall t \left[t \frown x \Rightarrow \exists u 
\left[u \frown x \wedge 
t \rotatebox{90}{[}  \fgeU u \frown x
\right]\right]
\end{array}
\right.
\right].
\tag{{\greektext{AB}}[${\mathsf{F}}^{\mathsf{D}}_{2}$]}
\end{equation}

With the help of the previous abbreviation-clauses, it can be easily rendered within $\mathsf{F}^{\mathsf{D}^{\mathsf{PC}}}_{2}$ by:
\begin{equation}
\fged\left( x\right) =_{abbr.}\fgef\left( x\right) \wedge \text{\c{C}}\left( x\right) \wedge \text{\DH }\left(
x\right).
\tag{{\greektext{AB}}[{\sf{F}}$^\mathsf{D^{\mathsf{PC}}}_2$]}
\end{equation}%
Asserting that $\fged\left( \mathbf{x}\right)$ is, then, tantamount to asserting that $\mathbf{x}$ is a dense and Dedekind-complete positival class, namely a positive class.

\subsection{The Final Step: Domains of Magnitudes}

It is now immediate to identify domains of magnitudes with the domains of positive classes. Once again, Frege does not provide any explicit formal definition of them.
However, nothing prevents us from reproducing his informal indications within $\mathsf{F}^{\mathsf{D}^{\mathsf{PC}}}_{2}$ through the following quite simple abbreviation-clause:
\begin{equation}
\forall x \left[
\mathcal{M}\left(x\right) =_{abbr.}
\exists_{\left(\fged\right)}y
\left[x=\text{ð}y
\right] 
\right].
\tag{{\sc{DomMagn}}[{\sf{F}}$^\mathsf{D^{\mathsf{PC}}}_2$]}
\end{equation}
According to this clause, asserting that $\mathcal{M}\left(\mathbf{x}\right)$ is tantamount to asserting that $\mathbf{x}$ is the domain of a positive class---that is, a domain of magnitudes.

\subsection{An Interlude about Proofs}

This marks the final stage of Frege's envisaged definition of the real numbers that he actually completes. Before closing the second volume of his treatise---without ever returning to this topic---he provides two crucial proofs intended to demonstrate the adequacy of his preceding definitions of positive classes and domains of magnitudes. Specifically, he shows that positive classes are Archimedean and commutative, and thus so are domains of magnitudes (as well as the corresponding semigroups and groups).

However, these are not the only proofs that would have been required. As previously noted in \S~\ref{Sect.RRM}, Frege also emphasized the need to establish the existence of nonempty domains of magnitudes. After defining ratios on these domains---which are to be identified with the real numbers---he would have needed to define order, addition, and multiplication over these ratios, and to demonstrate that these operations endow them with the structure of a totally ordered and Dedekind-complete field. It is also plausible that he intended to conclude his work by proving foundational theorems of real analysis within this field, based on these definitions.

Successfully reconstructing Frege's definitions of positive classes and domains of magnitudes within {\sf{F}}$^\mathsf{D^{\mathsf{PC}}}_2$ does not guarantee that all of these proofs can likewise be recovered within this predicative framework. The question of the existence proof will be addressed in \S~\ref{EDM} below. As for the proofs of certain theorems of real analysis, these may be left to future investigations in the spirit of reverse mathematics. Nonetheless, for my reconstruction of Frege's definitions to be considered adequate, it is essential to ensure that the remaining proofs can also be recovered within {\sf{F}}$^\mathsf{D^{\mathsf{PC}}}_2$.

There is insufficient space here to render these proofs in full detail. Doing so would not only require extensive elaboration but would also exceed the scope of this work. I will therefore restrict myself to outlining them. Since the devil is in the details, one might reasonably worry that these sketches are insufficient to guarantee that no subtle appeal to impredicative comprehension is, in fact, required to complete the proofs in any detail. This concern is particularly relevant for the proofs that rely on the density and completeness of positive classes, as these properties are existential in nature. To address this concern, I note that these conditions are expressed within {\sf{F}}$^\mathsf{D^{\mathsf{PC}}}_2$ via appropriate formulas. Thus, invoking them does not require explicitly constructing the relevant magnitudes, but only demonstrating that the corresponding instances of these formulas hold. While the former might plausibly require impredicative comprehension, the latter does not.

A clear illustration of this point will be provided in \S~\ref{Sect.IRN}, in connection with the proof of the key theorem {\sc{4thProp}}[$\sf{FR}_{2}^{\sf{D}^{\sf{PC}}}$], for which I will offer a more substantial sketch---one that should suffice to dispel any lingering doubts.
 
\subsection{Archimedeanicity and Commutativity\label{Sect.AetC}}

Frege undertakes the task of proving that positive classes are Archimedean in Part III.2.$\Delta$.\textit{b} (\S~199-214) of his treatise, whose goal is to establish Theorem (635). When reformulated in $\mathfrak{L}^{\mathsf{F}_{\mathsf{D}}}$, this theorem takes the following form:
\begin{equation*}
\forall x,y,z\left[ \left[ \fged x\wedge y\frown x\wedge z\frown x\right]
\Rightarrow z\frown \left( y\frown x\fgeeszett y\right) \right] , \tag{635[{\sf{F}}$^\mathsf{D}_2$]}
\end{equation*}%
where%
\begin{equation}
\forall x,y\left[ x\fgeeszett y=\text{€}\left[ v,z:\exists w\left[
v\frown \left( w\frown \ _{\acute{\smile}\ast }y\right) \wedge \lnot z%
\rotatebox{90}{[} \fgeU w\frown x\right] \right] \right],  \tag{{\greektext{AG}}[{\sf{F}}$^\mathsf{D}_2$]}
\end{equation}%
and, for any extension $\mathbf{y}$ of a binary relation, `$_{\acute{\smile}\ast }\mathbf{y}$' denotes the extension of the weak ancestral of the relation that bears the extensions $\mathbf{w}$ and $\mathbf{v}$ of two binary relations when $\mathbf{z}=\mathbf{y}\rotatebox{90}{[}\mathbf{w}$.

This theorem can be rendered within $\mathsf{F}^{\mathsf{D}^{\mathsf{PC}}}_{2}$ as:
\begin{equation*}
\forall x,y,z\left[ \left[ \fged\left( x\right) \wedge \ \frown \left(
y,x\right) \wedge \ \frown \left( z,x\right) \right] \Rightarrow \left(
x\right)\fgeeszett_{\left(y\right)\left(z\right)}\hspace{-.1cm}\left(y\right) \right] ,\tag{635[{\sf{F}}$^{\mathsf{D}^{\mathsf{PC}}}_2$]}
\end{equation*}%
where%
\begin{equation}
 \left(x\right)\fgeeszett_{\left(v\right)\left(z\right)}\hspace{-.1cm}\left(y\right)
 =_{abbr}\exists
w\left[\left(v\right)^{~\ast}_{\left(y\right)}\hspace{-.1cm}\left(w\right) \wedge \lnot \frown \left(z\sqcup w^-,x \right)
\right] , \tag{{\greektext{AG}}[{\sf{F}}$^{\mathsf{D}^{\mathsf{PC}}}_2$]}
\end{equation}%
\begin{equation}
\left(v\right)^{~\ast}_{\left(y\right)}\hspace{-.1cm}\left(w\right) =_{abbr}\forall X\left[ \left(
Xv\wedge X\overset{\left(\sqcup_y \right)}{\longrightarrow }X\right) \Rightarrow Xw%
\right], \label{Mult}
\end{equation}%
and
\begin{equation}
X\overset{\left(\sqcup_y \right)}{\longrightarrow }X=_{abbr}\forall u,t\left[ \left(
Xu\wedge t=y\sqcup u\right) \Rightarrow Xt\right]. \label{Anc+}
\end{equation}%

It is straightforward to see that (\ref{Anc+}) makes asserting that $\mathbf{X}\overset{\left(\sqcup_\mathbf{y} \right)}{\longrightarrow }\mathbf{X}$ equivalent to stating that, if $\mathbf{y}$ and $\mathbf{u}$ are extensions of binary relations and $\mathbf{u}$ falls under the concept $\mathbf{X}$, then $\mathbf{y}\sqcup\mathbf{u}$ does as well. Consequently, (\ref{Mult}) implies that asserting that $\left(\mathbf{v}\right)^{~\ast}_{\left(\mathbf{y}\right)}\hspace{-.1cm}\left(\mathbf{w}\right)$ amounts to asserting that $\mathbf{w}=s\sqcup\mathbf{v}$, where $s$ is some indeterminate $\sqcup$-multiple of $\mathbf{y}$. Therefore, if $\mathbf{x}$ is any positive class containing $\mathbf{y}$ and $\mathbf{v}$, and $s$ is again some indeterminate $\sqcup$-multiple of $\mathbf{y}$, asserting that $\left(\mathbf{x}\right)\fgeeszett_{\left(\mathbf{v}\right)\left(\mathbf{z}\right)}\hspace{-.1cm}\left(\mathbf{y}\right)$ amounts to asserting that this class contains an indeterminate extension $w=s\sqcup\mathbf{v}$ that is not smaller than $\mathbf{z}$ over $\mathbf{x}$. It then becomes clear that (635[{\sf{F}}$^\mathsf{D}_2$]) expresses the statement that, for any $y$ and $z$ within it, every positive class contains a $\sqcup$-multiple of $y$ that is equal to or greater than $z$---that is, it is Archimedean.

I will not delve into the details of Frege's proof. It will suffice to outline its structure, which Frege presents in \S~201, to show that it is a proof by \textit{reductio} and requires no appeal to impredicative comprehension. Consequently, it can be formalized within $\mathsf{F}^{\mathsf{D}^{\mathsf{PC}}}_{2}$.

Before proceeding, a preliminary observation is in order. Consider the extension $\oslash$ of the empty concept. A quick glance at definition {{\greektext{Y}}[{\sf{F}}$^\mathsf{D}_2$]} reveals that it trivially qualifies as a positival class. It is equally easy to verify that the left-hand side of clause {\greektext{Y}}[{\sf{F}}$^\mathsf{D^{\mathsf{PC}}}_2$] is satisfied by this extension. Thus, both in Frege's original framework and within $\mathsf{F}^{\mathsf{D}^{\mathsf{PC}}}_{2}$, $\oslash$ is to be regarded as a positival class---specifically, the empty one. The same observation applies to definition {{\greektext{AB}}[{\sf{F}}$^\mathsf{D}_2$]} and clause {\greektext{AB}}[{\sf{F}}$^\mathsf{D^{\mathsf{PC}}}_2$], as well as to statements (635[{\sf{F}}$^{\mathsf{D}}_2$]) and (635[{\sf{F}}$^{\mathsf{D}^{\mathsf{PC}}}_2$]). These collectively imply that $\oslash$ is also to be taken as the empty positive class (which, sccording to clause {\sc{DomMagn}}[{\sf{F}}$^\mathsf{D^{\mathsf{PC}}}_2$], entails that the concept $\left[x: x = \text{€}\left[y,z: y = z\right]\right]$ of being the extension of the identity relation works as the corresponding domain of magnitudes). Moreover, this class is to be regarded as Archimedean.

Hence, although no proof has yet been provided for the existence of nonempty positive classes (I will return to this issue in \S~\ref{EDM}), Frege is fully justified in assuming that a positive class is nonempty when proving that it is Archimedean. More than that, since any positive class containing an extension $\mathbf{v}$ also contains the extensions $\mathbf{v}\sqcup\mathbf{v}$, $\mathbf{v}\sqcup\mathbf{v}\sqcup\mathbf{v}$, and so on---which are clearly distinct from $\mathbf{v}$, as $\mathbf{v}$ cannot be the extension of the identity relation---Frege is also justified in assuming that such a class contains multiple distinct extensions.

Let $\mathbf{x}$ be a (nonempty) positive class, and let $\mathbf{y}$ and $\mathbf{v}$ be two of its elements. When formalized within $\mathsf{F}^{\mathsf{D}^{\mathsf{PC}}}_{2}$, Frege's strategy proceeds as follows. Consider the subclass of $\mathbf{x}$ consisting of those elements $z$ of $\mathbf{x}$ such that $\left(\mathbf{x}\right)\fgeeszett_{\left(\mathbf{v}\right)\left(z\right)}\hspace{-.1cm}\left(\mathbf{y}\right)$. If all members of the series $\mathbf{v}, \mathbf{y}\sqcup\mathbf{v}, \mathbf{y}\sqcup\mathbf{y}\sqcup\mathbf{v}, \ldots$ were smaller than some element of $\mathbf{x}$ over this same positive class, then this subclass would admit a least upper bound, since it clearly admits upper bounds---one of which is, for instance, $\mathbf{v}$ itself. This least upper bound would obviously depend on $\mathbf{v}$. Let us then take $\mathbf{v} = \mathbf{y}$. The core of the proof lies in showing that if $\mathbf{w}$ were the least upper bound of the subclass of $\mathbf{x}$ consisting of those $z$ such that $\left(\mathbf{x}\right)\fgeeszett_{\left(\mathbf{y}\right)\left(z\right)}\hspace{-.1cm}\left(\mathbf{y}\right)$, then the least upper bound of the subclass consisting of those $z$ such that $\left(\mathbf{x}\right)\fgeeszett_{\left(\mathbf{y}\sqcup\mathbf{y}\right)\left(z\right)}\hspace{-.1cm}\left(\mathbf{y}\right)$ would be $\mathbf{w}\sqcup\mathbf{y}$. Since these two least upper bounds cannot but coincide, it would follow that $\mathbf{w}\sqcup\mathbf{y} = \mathbf{w}$, implying that $\mathbf{y}$ could not belong to $\mathbf{x}$---so, contradicting the hypothesis. Hence, the members of the series $\mathbf{v}, \mathbf{y}\sqcup\mathbf{v}, \mathbf{y}\sqcup\mathbf{y}\sqcup\mathbf{v}, \ldots$ cannot be all smaller than any element of $\mathbf{x}$ over this positive class, which proves the theorem.

The task of proving that both positive classes and domains of magnitudes are commutative is carried out in Parts III.2.{\greektext{E}}-{\greektext{Z}} (\S~215-244) of the treatise, whose aim is to establish Theorems (674) and (689). When reformulated within $\mathsf{F}^{\mathsf{D}^{\mathsf{PC}}}_{2}$, these theorems take the following form:
\begin{equation}
\forall x,y,z\left[ \left[ \fged\left( x\right) \wedge \ \frown \left(
y,x\right) \wedge \ \frown \left( z,x\right) \right] \Rightarrow z\sqcup
y=y\sqcup z\right], \tag{674[{\sf{F}}$^{\mathsf{D}^{\mathsf{PC}}}_2$]}
\end{equation}
\begin{equation}
\forall x,y,z\left[ \left[ \fged\left( x\right) \wedge \ \frown \left( y,%
\eth x\right) \wedge \ \frown \left( z,\eth x\right) \right] \Rightarrow
z\sqcup y=y\sqcup z\right]. \tag{689[{\sf{F}}$^{\mathsf{D}^{\mathsf{PC}}}_2$]}
\end{equation}

Also in this case, a sketch of the proof will suffice to show that it requires no appeal to impredicative comprehension and can therefore be formalized within $\mathsf{F}^{\mathsf{D}^{\mathsf{PC}}}_{2}$.

The core idea is to exploit the density and Archimedeanicity of a positive class to demonstrate that, if $\mathbf{x}$ is such a class and $\mathbf{y}$ and $\mathbf{z}$ are elements of it, then the difference between $\mathbf{y}\sqcup \mathbf{z}$ and $\mathbf{z}\sqcup \mathbf{y}$ is smaller than any element of the class---hence, they must be equal.

Frege begins by proving two lemmas (in parts III.2.{\greektext{E}}.\textit{a} and \textit{b}, respectively), which assert that if $\mathbf{y}$ and $\mathbf{z}$ belong to a positive class $\mathbf{x}$, then $\mathbf{y}^{-}$ is smaller than $\mathbf{z}^{-}$ if and only if $\mathbf{z}$ is smaller than $\mathbf{y}$:
\begin{equation}
\forall x,y,z\left[ \left[ \fged\left( x\right) \wedge \ \frown \left(
y,x\right) \wedge \ \frown \left( z,x\right) \wedge <_{x}\left(
y^{-},z^{-}\right) \right] \Rightarrow \ <_{x}\left( z,y\right) \right] , 
\tag{638[{\sf{F}}$^{\mathsf{D}^{\mathsf{PC}}}_2$]}
\end{equation}
\begin{equation}
\forall x,y,z\left[ \left[ \fged\left( x\right) \wedge \ \frown \left(
y,x\right) \wedge \ \frown \left( z,x\right) \wedge <_{x}\left(
z,y\right)\right] \Rightarrow \ <_{x}\left(y^{-},z^{-}\right) \right] .
\tag{641[{\sf{F}}$^{\mathsf{D}^{\mathsf{PC}}}_2$]}
\end{equation}
It is precisely in the proof of the second lemma that Frege explicitly invokes condition (\textit{e}$_3$), mentioned above in \S~\ref{sect.PVC}.

Next comes a new lemma (proved in part III.2.{\greektext{E}}.\textit{c}), which asserts that if both $\mathbf{y} \sqcup \mathbf{z}^{-}$ and $\mathbf{z} \sqcup \mathbf{y}^{-}$ are smaller than every element of a positive class, then $\mathbf{y} = \mathbf{z}$:
\begin{equation}
\forall x,y,z\left[ \left[ 
\begin{array}{l}
\fged\left( x\right) \wedge \ \frown \left( y,x\right) \wedge \ \frown
\left( z,x\right) \wedge \medskip  \\ 
\forall _{\left( \frown x\right) }w\left[ <_{x}\left( y\sqcup z^{-},w\right)
\wedge \ <_{x}\left( z\sqcup y^{-},w\right) \right] 
\end{array}%
\right] \Rightarrow y=z\right]. \tag{644[{\sf{F}}$^{\mathsf{D}^{\mathsf{PC}}}_2$]}
\end{equation}%
The commutativity of the positive class then follows by showing that both $\left(\mathbf{y} \sqcup\mathbf{z}\right) \sqcup \left(\mathbf{z} \sqcup \mathbf{y}\right)^{-}$ and $\left(\mathbf{z} \sqcup\mathbf{y}\right) \sqcup \left(\mathbf{y} \sqcup \mathbf{z}\right)^{-}$ are smaller than every element of the class.

Frege describes this strategy as that of ``enclosing $\mathbf{y} \sqcup\mathbf{z}$ and $\mathbf{z} \sqcup\mathbf{y}$ between the same bounds, which we then let approach each other arbitrarily closely'' (\citealt{FregeGG}, \S~II.221; \citeyear{FregeGGE}, p.~211$_2$). To carry out the proof, Frege relies not only on lemmas (638[{\sf{F}}$^{\mathsf{D}^{\mathsf{PC}}}_2$]) and (641[{\sf{F}}$^{\mathsf{D}^{\mathsf{PC}}}_2$]), but also on the density and Archimedeanicity of a positive class, and on the commutativity of $\sqcup$ for $\sqcup$-multiples of the same extension---a property that follows directly from the definition of $\sqcup$ and is expressed within {\sf{F}}$^{\mathsf{D}^{\mathsf{PC}}}_2$ by the following statement, which renders Frege's Theorem 501 (proved in \S~II.170):
\begin{equation}
\forall x,y,z\left[\left(
\left(x\right)^{~\ast}_{\left(x\right)}\hspace{-.1cm}\left(y\right) \wedge \left(x\right)^{~\ast}_{\left(x\right)}\hspace{-.1cm}\left(z\right)\right)\Rightarrow y \sqcup z = z \sqcup y \right]. \tag{501[{\sf{F}}$^{\mathsf{D}^{\mathsf{PC}}}_2$]}
\end{equation} 

To summarize, Frege's argument can be reconstructed as follows. From lemmas (638[{\sf{F}}$^{\mathsf{D}^{\mathsf{PC}}}_2$]) and (641[{\sf{F}}$^{\mathsf{D}^{\mathsf{PC}}}_2$]), it follows that the order on a positive class is not only right-invariant but also left-invariant. Indeed, if $\mathbf{y}$, $\mathbf{z}$, and $\mathbf{t}$ are elements of a positive class $\mathbf{x}$, then asserting $<_{\mathbf{x}}\hspace{-.1cm}\left(\mathbf{t}\sqcup \mathbf{y}, \mathbf{t}\sqcup \mathbf{z} \right)$ is equivalent to asserting $<_{\mathbf{x}}\hspace{-.1cm}\left(\left(\mathbf{t} \sqcup \mathbf{z}\right)^{-}, \left(\mathbf{t}\sqcup \mathbf{y}\right)^{-}\right)$, that is, that
$$
\left(\mathbf{t} \sqcup \mathbf{y}\right)^{-} \sqcup \left(\mathbf{t} \sqcup \mathbf{z}\right) =
\left(\mathbf{y}^{-} \sqcup \mathbf{t}^{-}\right) \sqcup \left(\mathbf{t} \sqcup \mathbf{z} \right) =
\mathbf{y}^{-} \sqcup \mathbf{z}
$$
belongs to the class, i.e., $<_{\mathbf{x}}\hspace{-.1cm}\left(\mathbf{y}, \mathbf{z}\right)$. This is the content of Frege's Theorem 646 (proved in \S~II.222).

With this established, consider $\mathbf{y}$ and $\mathbf{z}$ to be distinct. By the density of the positive class, there is an element $\mathbf{w}$ in $\mathbf{x}$ that is smaller than both $\mathbf{y}$ and $\mathbf{z}$. By Archimedeanicity, there are two $\sqcup$-multiples $\mathbf{v}$ and $\mathbf{u}$ of $\mathbf{w}$ such that:
$$
<_{\mathbf{x}}\hspace{-.1cm}\left( \mathbf{v},\mathbf{y}\right) \wedge
\leq _{\mathbf{x}}\hspace{-.1cm}\left( \mathbf{y},\mathbf{w}\sqcup \mathbf{v}%
\right) \qquad \text{and} \qquad
<_{\mathbf{x}}\hspace{-.1cm}\left( \mathbf{u},\mathbf{z}\right) \wedge \
\leq _{\mathbf{x}}\hspace{-.1cm}\left( \mathbf{z},\mathbf{w}\sqcup \mathbf{u}%
\right) 
$$
(where `$\leq _{\mathbf{x}}\left(x,y\right)$' stands for `$<_{\mathbf{x}}\left(x,y\right) \vee x=y$'). By the right- and left-invariance of $\sqcup$, and in accordance with (641[{\sf{F}}$^{\mathsf{D}^{\mathsf{PC}}}_2$]), it follows that:
$$
\leq _{\mathbf{x}}\hspace{-.1cm}\left( 
\mathbf{y}\sqcup \mathbf{z},\left( \mathbf{w}\sqcup \mathbf{v}\right) \sqcup
\left( \mathbf{w}\sqcup \mathbf{u}\right) \right) \qquad \text{;} \qquad
\leq _{\mathbf{x}}\hspace{-.1cm}\left( 
\mathbf{z}\sqcup \mathbf{y},\left( \mathbf{w}\sqcup \mathbf{u}\right) \sqcup
\left( \mathbf{w}\sqcup \mathbf{v}\right) \right) 
$$
$$
<_{\mathbf{x}}\hspace{-.1cm}\left( \left( \mathbf{y}\sqcup \mathbf{z}
\right) ^{-},\left( \mathbf{v}\sqcup \mathbf{u}\right) ^{-}\right) \qquad \text{;} \qquad
<_{\mathbf{x}}\hspace{-.1cm}\left( \left( \mathbf{z}\sqcup \mathbf{y}%
\right) ^{-},\left( \mathbf{u}\sqcup \mathbf{v}\right) ^{-}\right). 
$$
Therefore, by (501[{\sf{F}}$^{\mathsf{D}^{\mathsf{PC}}}_2$]):
$$
<_{\mathbf{x}}\hspace{-.1cm}\left( \left(\mathbf{y}\sqcup \mathbf{z}\right) 
\sqcup 
\left(\mathbf{z}\sqcup \mathbf{y}\right)^{-},
\mathbf{w}\sqcup \mathbf{w}\right) \qquad \text{and} \qquad
<_{\mathbf{x}}\hspace{-.1cm}\left( \left( \mathbf{z}\sqcup \mathbf{y}%
\right) \sqcup \left( \mathbf{y}\sqcup \mathbf{z}\right) ^{-},\mathbf{w}\sqcup \mathbf{w}\right).
$$
To conclude the proof, observe that the only condition required of $\mathbf{w}$ is that it be smaller than both $\mathbf{y}$ and $\mathbf{z}$. This will also hold for any other element of $\mathbf{x}$ smaller than $\mathbf{w}$, and by the density of $\mathbf{x}$, for any such element there exists another that is smaller still. This implies that the differences $\left(\mathbf{y} \sqcup \mathbf{z}\right) \sqcup \left(\mathbf{z}\sqcup \mathbf{y}\right)^{-}$ and $\left( \mathbf{z}\sqcup \mathbf{y}\right) \sqcup \left( \mathbf{y}\sqcup \mathbf{z}\right) ^{-}$ can be made arbitrarily small, so the theorem follows from (644[{\sf{F}}$^{\mathsf{D}^{\mathsf{PC}}}_2$]).
\vspace{.2cm}

\begin{center}
*~~~*~~~*
\end{center}

\noindent This is where Frege stops. What the foregoing considerations show is that everything he formally accomplishes with regard to real numbers (or, more precisely, as groundwork for their definition) can be faithfully reformulated within a consistent framework and, by a slight abuse of language, can thus be considered consistent.

This, however, still falls short of yielding the intended definition. Three crucial tasks remain to be completed in order to carry out Frege's plan: proving the existence of nonempty positive classes; defining ratios on their domains to be identified with the real numbers themselves; demonstrating that these ratios stand in the appropriate relations to one another---that is, in modern terms, they exemplify the structure of totally ordered and Dedekind-complete fields, under suitable definitions of order, addition, and multiplication over them.

As noted in \S~\ref{Sect.RRM} above, Frege offers a few indications as to how he intended to accomplish the first task (\citealt{FregeGG}, \S~II.164). As for the other two, he provides no guidance: he merely asserts that real numbers are to be defined as ratios of magnitudes, and that it must be shown that, so defined, they themselves form a domain of magnitudes (\textit{ibid}, \S~II.245). As to how this might be achieved in accordance with Frege's perspective, we can only speculate.

\section{About the Existence of Domains of Magnitudes\label{EDM}}

Let us begin with the first task. In \S~\ref{Sect.RRM}, I mentioned the sketch Frege offers of an existence proof for nonempty positive classes and their domains. This is a constructive proof: the existence of such a class is established by constructing an instance of it. Frege considers that, for this purpose, he must first construct ``a class of objects'' on which it would be possible to define the relations whose extensions would constitute a nonempty positive class. He then observes that this class of objects should not only contain infinitely many objects, but that its infinity must be that of ``an infinite \textit{Anzahl} greater than \textit{Endlos}''---that is, greater than the \textit{Anzahl} of the concept of being a  natural number (\citealt{FregeGG}, \S~II.164; \citeyear{FregeGGE}, p.~161$_2$). In modern terms, this means that he was aiming to constructively define a set of cardinality greater that $\aleph_0$ to serve as the underlying domain of objects for the relevant permutations. It is easy to see that this set was, in fact, intended to have cardinality $2^{\aleph_0}$.

This is not strictly necessary: the symmetric group on the natural numbers (or on any other countable set) provably contains a subgroup of permutations with the appropriate structure (\citealt{PanzaBoccuniRN}, \S~6.2). However, the proof of this fact was not (and could not have been) available to Frege and locally requires an appeal to non-constructive methods. If we wish to remain close to Frege's presumed plan, this route is therefore not viable.

\subsection{Frege's Construction within a Predicative Setting} 

A relevant question is whether the construction sketched by Frege can be recovered within {\sf{F}}$^{\mathsf{D}^{\mathsf{PC}}}_2$ or a predicative framework reasonably close to it.

A simplified account of this construction was offered in \S~\ref{Sect.AA}: reasoning heuristically, Frege assumes the availability of real numbers and observes that each positive real number can be represented by a series of like
$$
r + \sum_{k=1}^{\infty}\frac{1}{2^{n_k}},
$$
where $r$ is a natural number and $n_k$ ($k=1,2, \ldots$) are infinitely many positive natural numbers. He then adds that this is enough to show that ``to each positive rational or irrational number [\ldots] corresponds a pair whose first
member ($r$) is a positive whole number or $0$, and whose second member is a class of positive whole numbers (class of $n_k$)'' (\textit{ibidem}). 

Requiring that these latter numbers be infinitely many amounts to requiring that the (Cauchy) series is not truncated after a certain value of $k$, which is essential to avoid the possibility of representing the same (rational) number in multiple ways. 

Rewriting this series as $\displaystyle{\sum_{k=1}^{\infty}\lambda_k\frac{1}{2^{k}}}$, where $\lambda_k$ ($k=1,2,\ldots$) are either $0$ or $1$, but never all $0$ beyond a certain index, makes it clear that Frege's idea can be rendered (in simplified form) by observing that positive real numbers can be put in bijection with the pairs $\left< n, \text{€}N\right>$, where $n$ ranges over the natural numbers and $N$ over their infinite properties. This aligns with Frege's remark that the infinity of the class to be constructed is that of ``the concept [of] class of finite \textit{Anzahlen}'' (\textit{ibidem}), which, in modern terms, corresponds to the concept of being a subset of the set of natural numbers.

Assuming the totality of these pairs is available, Frege suggests defining an addition on them (without appealing to the corresponding real numbers, of course), and using it to define the binary relations $\mathbf{R}_x$, where $x$ ranges over these very pairs, such that for any pairs $y$ and $z$, $y\mathbf{R}_xz$ if and only if $z = x + y$. It is easy to see that each such relation is a permutation on a domain of objects isomorphic to the additive semigroup of the positive real numbers, which ensures that their extensions form a positive class.

This is a simple and elegant idea, and it is not difficult to imagine how Frege might have intended to implement it within his system. The pairs $\left< n, \text{€}N\right>$ could have been identified with extensions of binary relations between a natural number and the extension of an infinite concept under which only positive natural numbers fall. The totality of these pairs could have been identified with the extension of the concept of being such a pair. Defining addition on these pairs might have required some work, but it would not have been difficult to carry out (see \citealt{Dummett1991}, pp.~284-285), and this would have made it straightforward to define the extensions of the relations $\mathbf{R}_x$ and to show that they form a positive class.

This long, yet rather straightforward, construction could be carried out within {\sf{F}}$^{\mathsf{D}^{\mathsf{PC}}}_2$ only if it were possible to somehow recover an appropriate fragment of the arithmetic of natural numbers within it. As already noted in \S~\ref{Sect.GP}, there is no hope of doing so by following Frege's strategy in his definition of these numbers. The approach suggested in \cite{PanzaBoccuniRN}, \S~6.1---namely, defining each positive natural number as the extension of the concept under which only its predecessor falls---is also blocked, as it requires impredicative means. 

One might consider an alternative route: after identifying zero with the extension of $\left[x:x\neq x\right]$, one could define the successor relation in such a way that an object $\mathbf{y}$ is the successor of an object $\mathbf{x}$ if and only if $\exists X \left[\mathbf{x}=\text{€}X \wedge \mathbf{y}=\text{€}X^{+\mathbf{x}}\right]$ (where $\forall X \forall x \forall z \left[X^{+x}z \Leftrightarrow \left(Xz \vee z=x\right)\right]$),  thus mimicking von Neumann's encoding of the natural numbers. This approach, however, would not be in keeping with Frege's spirit, as it would preclude defining natural numbers on the basis of any version of HP.   One might argue that this is not a sufficient reason to reject it, since what we truly need here are not objects Frege would have recognized as the genuine natural numbers, but rather objects he could have regarded as suitable \textit{aliases} of those numbers for the purposes of his construction.

I nevertheless set this possibility aside, since, when working within {\sf FH}$^{\mathsf{D}^{\mathsf{PC}}}_2$, an alternative emerges that is far more in line with Frege's views on the natural numbers. In \S~\ref{Sect.GP}, I also observed that Robinson arithmetic is interpretable within this theory by relativizing its axioms to the formula `$\exists X\left[x=\#X\right]$', which is achieved while ensuring the associativity and commutativity of addition. The bad news, also anticipated in \S~\ref{Sect.GP}, is that this theory provides no means to guarantee that the successor of a given number is distinct from that number, nor to prove any form of induction relativized to the ancestral successors of zero. As discouraging as this might appear, it still leaves room to successfully complete the construction, since the first issue can be resolved and the second shown to be harmless.

Following Frege (and Heck), we may adopt the following abbreviation clause: 
\begin{equation}
\mathcal{S}\left(x,y\right) =_{abbr} \exists X \exists z\left[y=\#X \wedge Xz \wedge x= \#\left[w:Xw \wedge w\neq z\right]\right], \label{eq.4.1}
\end{equation}
and interpret it in such a way that asserting that $\mathcal{S}\left(\mathbf{x},\mathbf{y}\right)$ amounts to asserting that $\mathbf{y}$ is the successor of $\mathbf{x}$. 

Having done so, we may take `$\mathscr{F}\left(X\right)$' to be the abbreviation of a second-order quantified formula expressing the Dedekind-finiteness of a concept---for instance:
\begin{equation}
\mathscr{F}\left(X\right) =_{df} \forall Y\left[Y \subset X \Rightarrow \lnot\left(X \approx Y\right)\right] ,
\end{equation}
where `$Y \subset X$' stands for the usual formula expressing concept-subordination. This makes asserting that $\mathscr{F}\left(\mathbf{X}\right)$ tantamount to asserting that $\mathbf{X}$ is such that only Dedekind-finitely many objects fall under it. This allows us to adopt the following new abbreviation clause: 
\begin{equation} 
\mathcal{N}\left(x\right)=_{abbr} \exists X\left[\mathscr{F}\left(X\right) \wedge x=\#X\right]. 
\end{equation} 
Asserting that $\mathcal{N}\left(\mathbf{x}\right)$ is then tantamount to asserting that $\mathbf{x}$ is a Dedekind-finite cardinal number. 

This makes it easy to prove---without any appeal to induction or comprehension---that if $\mathbf{x}$ is such a number and $\mathcal{S}(\mathbf{x},\mathbf{y})$, then $\mathbf{x} \neq \mathbf{y}$ and $\mathbf{y}$ is also a Dedekind-finite cardinal number: the successor of a Dedekind-finite cardinal number would itself be a distinct Dedekind-finite cardinal number\footnote{One might doubt whether the proof of the second fact can be successfully carried out within {\sf FH}$^{\mathsf{D}^{\mathsf{PC}}}_2$. The concern appears to be addressable, however. While proving that {\sf FH}$^{\mathsf{D}^{\mathsf{PC}}}_2$ interprets Robinson Arithmetic, Heck shows within this system (\citeyear{Heck1996}, p.~219) that if $\mathbf{x}$ is any cardinal number (so that $\exists X\left[\mathbf{x}=\#X\right]$), $\mathbf{X}$ is a concept such that $\mathbf{x}=\#\mathbf{X}$, and $\varnothing$ is the extension of the empty concept, then the successor of $\mathbf{x}$ is $\#\left[x:\exists y\left[\mathbf{X}y\wedge x=\langle\mathbf{y},y\rangle\right] \vee x=\varnothing\right]$, where $\mathbf{y}$ is any given object and, for any $y$, $\langle\mathbf{y},y\rangle$ is the ordered pair of $\mathbf{y}$ and $y$ (which is easily definable within {\sf FH}$^{\mathsf{D}^{\mathsf{PC}}}_2$). But, as observed by Heck, we also have that $\lnot\exists y\left[\mathbf{X}y\wedge\varnothing=\langle\mathbf{y},y\rangle\right]$ and $\mathbf{X}\approx \left[x:\exists y(\mathbf{X}y\wedge x=\langle\mathbf{y},y\rangle)\right]$, so that $\mathbf{x}=\#\left[x:\exists y(\mathbf{X}y\wedge x=\langle\mathbf{y},y\rangle)\right]$. Hence, what is to be proved is that if a concept $\mathbf{Z}$ is Dedekind-finite and $\lnot\mathbf{Z}\varnothing$, then $\mathbf{Z}^{+\varnothing}$ is Dedekind-finite, as well. A simple way to do this is by contrapposition. Suppose $\mathbf{Z}^{+\varnothing}$ is not Dedekind-finite. Then there exists a concept $\mathbf{W}$ and a binary relation $\mathbf{R}$ such that $\mathbf{W}\subset\mathbf{Z}^{+\varnothing}$ and $\mathbf{Z}^{+\varnothing}\overset{(\mathbf{R})}{\longleftrightarrow}\mathbf{W}$ (where `$\mathbf{Z}^{+\varnothing}\overset{(\mathbf{R})}{\longleftrightarrow}\mathbf{W}$' abbreviates the statement that $\mathbf{R}$ induces a bijection between $\mathbf{Z}^{+\varnothing}$ and $\mathbf{W}$). If so, there is an object $\mathbf{w}$ such that $\mathbf{W}\mathbf{w}$, $\varnothing\mathbf{R}\mathbf{w}$, and  $\mathbf{W}^{-\mathbf{w}}\subset\mathbf{Z}$ (where $\forall W\forall w\forall v\left[ W^{-w}v \Leftrightarrow (Wv \wedge v \neq w) \right]$), and $\mathbf{R}$ also induces a bijection between $\mathbf{Z}$ and $\mathbf{W}^{-\mathbf{w}}$, so that $\mathbf{Z}$ is no more Dedekind-finite.}.

To express the order relation, we may then adopt the following abbreviation clause: 
\begin{equation}
<_\mathcal{N}\left(x,y\right) =_{abbr} \mathcal{N}\left(x\right) \wedge \mathcal{N}\left(y\right) \wedge 
\exists X,Y\left[\left(x=\#X \wedge y=\#Y\right) \wedge X \subset Y
\right],
\end{equation}
which makes asserting that $<\mathcal{N}\left(\mathbf{x},\mathbf{y}\right)$ tantamount to asserting that $\mathbf{x}$ and $\mathbf{y}$ are Dedekind-finite cardinal numbers and that $\mathbf{x}$ is smaller than $\mathbf{y}$. 

This allows both proving (again without any recourse to induction or comprehension) that if $\mathcal{S}\left(\mathbf{x},\mathbf{y}\right)$, then  $\forall z \left[<_\mathcal{N}\left(z,x\right)  \Rightarrow z \neq \mathbf{y}\right]$---i.e. the successor of a Dedekind-finite cardinal number is also distinct from all natural numbers smaller than this number---and expressing the infinitude of a concept under which only finite cardinal numbers fall by this new abbreviation-clause:
\begin{equation}
\mathscr{I}_\mathcal{N}\left(X\right) =_{abbr} \forall x\left[Xx \Rightarrow \mathcal{N}\left(x\right) \right]
\wedge \forall x\left[Xx \Rightarrow \exists y\left[Xy\,\wedge <_\mathcal{N}\left(x,y\right) 
\right] \right].
\end{equation}

With all this in place, it become possible to render Frege's pairs $\left< n, \text{€}N\right>$ within {\sf{FH}}$^{\mathsf{D}^{\mathsf{PC}}}_2$ as pairs formed by two objects $x,y$ such that $\mathcal{N}\left(x\right)$ and $\exists X\left[\mathscr{I}_\mathcal{N}\left(X\right) \wedge y= \text{€}_xXx\right]$. This is done this way\footnote{Supposing that $\mathbf{x}$ is not a natural number or that $\mathbf{y}$ is not the extension of an infinite property of natural numbers, $\langle \mathbf{x}, \mathbf{y} \rangle_{\mathcal{F}}$ does not, of course, render any Frege's pair. This is harmless, however, since all that matters is that such pairs can be rendered within {\sf FH}$^{\mathsf{D}^{\mathsf{PC}}}_2$.}:
\begin{equation}
\forall x,y \left[\left< x, y\right>_\mathcal{F} =  
\text{€}_z\left(
\begin{array}{l}
z=\text{€}_w\left(\mathcal{N}\left(w\right) \wedge w=x\right) \vee \medskip \\
z=\text{€}_w\left(
\begin{array}{l}
\left(\mathcal{N}\left(w\right) \wedge w=x\right) \vee \medskip \\
\exists X \left[\mathscr{I}_\mathcal{N}\left(X\right) \wedge w = \text{€}_vXv \wedge w=y\right]
\end{array}
\right)
\end{array} 
\right)
\right]. \label{eq.FP1}
\end{equation}

Alternatively, one might extend {\sf{FH}}$^{\mathsf{D}^{\mathsf{PC}}}_2$ by adding a new abstraction principle openly inspired by {\sc{SchBLV}$^{\mathbf{M}}$}: 
\begin{equation}
\forall x,y \forall X,Y\left[
\left< x, X\right>_{\mathcal{F}} = \left< y, Y\right>_{\mathcal{F}} \Leftrightarrow \left[
\left(\mathcal{N}\left(x\right) \vee \mathcal{N}\left(y\right)\right) \Rightarrow \forall z \left[Xz \Leftrightarrow Yz\right]\right]\right],\label{eq.4.6}
\end{equation}
then adopting the following abbreviation-clause:
\begin{equation}
\mathcal{F}\left(z\right) =_{abbr} \exists x\exists X \left[\mathcal{N}\left(x\right) \wedge \mathscr{F}_\mathcal{N}\left(X\right) \wedge z = \left< x, X\right>_{\mathcal{F}}\right]. \label{eq.4.7}
\end{equation}

According to the first option, each of Frege's pairs is rendered as an ordered pair, which is itself directly rendered as the extension of a formula involving the two members of the pair. According to the second option, each of Frege's pairs is instead rendered as an object satisfying the formula `$\mathcal{F}\left(z\right)$', namely an \textit{abstractum} of the abstraction principle (\ref{eq.4.6}).

In both cases, one could proceed by first following Dummett's indications mentioned above to define an addition on these pairs, then using this addition to render the relevant permutations. This would be tedious, but nothing more than routine, and would ultimately result in fixing a formula `$\pi_{\mathcal{F}}\left(R\right)$' satisfied by all and only these permutations. Once this has been done, it would then be necessary to adopt the following abbreviation-clause:
\begin{equation}
\sigma_{\mathcal{F}}\left(x\right)=_{abbr} \exists R\left[x=\text{€}_{y,z}yRr \wedge \pi_{\mathcal{F}}\left(R\right) \right],
\end{equation}
which would make asserting that $\sigma_{\mathcal{F}}\left(\mathbf{x}\right) $ tantamount to asserting that $\mathbf{x}$ is the extension of one of these permutations. The extension $\text{€}_x\sigma_{\mathcal{F}}\left(x\right)$ would finally render, within  {\sf{FH}}$^{\mathsf{D}^{\mathsf{PC}}}_2$, the class of all these extensions, namely the system that Frege suggests constructing in order to provide an instance of the structure of nonempty positive classes.

At this point, it would still remain to prove that this class actually provides an instance of this structure, and its domain yields the required instance of the structure of non-empty domains of magnitudes, namely that $\fged\left(\text{€}_x\sigma_{\mathcal{F}}\left(x\right) \right) $ and $\mathcal{M}\left(\text{€}_x\sigma_{\mathcal{F}}\left(x\right) \right) $.

\subsection{Further Consideration about the Nature and Necessity of a (Predicative) Existence Proof}

This would be tantamount to proving that the objects that satisfy `$\sigma_{\mathcal{F}}\left(x\right)$' form a totally ordered and Dedekind-complete additive semigroup of permutations. This proof would be long and tedious, and cannot even be outlined here. In \cite{Panza2026}, \S~11.3.1, I have provided a similar proof for another rendering of Frege's pairs within an impredicative theory got by adding to {\sf{FA}} an abstraction principle similar to (\ref{eq.4.6}). The proof is carried out within this same impredicative system. Replicating it within {\sf{FH}}$^{\mathsf{D}^{\mathsf{PC}}}_2$ would therefore require substantial reformulation, which would take up too much space to be addressed here. What I can do instead is briefly discuss the following questions: Does the task of rendering Frege's definition of real numbers---which I am here attempting to carry out---actually require that such a proof be conducted within {\sf{FH}}$^{\mathsf{D}^{\mathsf{PC}}}_2$, or within any other akin impredicative system? Moreover, does it in fact require an existence proof for nonempty domains of magnitudes?

To answer the first question, it is in order to observe that any (consistent) proof showing that a (faithful) rendering of Frege's pairs allows one to define a class of permutations forming a totally ordered and Dedekind-complete additive semigroup \textit{ipso facto} exhibits a model of {\sf FH}$^{\mathsf{D}^{\mathsf{PC}}}_2$---or of an appropriate subsystem of it---that contains the natural numbers, in which the individuals satisfying `$\sigma_{\mathcal{F}}\left(x\right)$' are interpreted as elements of the semigroup and therefore provide an instance of the structure of nonempty positive classes. This is also the case for the proof I gave in \cite{Panza2026}, which exhibits such a model within the mentioned extension of {\sf FA}. The same can be done within Peano Second-Order Arithmetic or {\sf ZFC}. In the absence of an internal existence proof of nonempty positive classes (and domains of magnitudes) directly following from a theorem asserting that they behave as required (as is provided, for instance, within {\sf FA} for natural numbers, given the admission that zero exists as the number of the empty concept), I see no principled reason to require more than this to meet Frege's demand for an existence proof of such classes (and domains).

Although it is reasonable to require that the construction of an instance of the relevant structure be carried out---if not within {\sf F}$^{\mathsf{D}^{\mathsf{PC}}}_2$ itself, at least within a closely related but stronger system such as {\sf FH}$^{\mathsf{D}^{\mathsf{PC}}}_2$---I see no principled reason to further require that the proof of the adequacy of this construction also be conducted within such a system. All that should be required in order to appropriately comply with Frege's demand is that the proof be carried out within a consistent system. The closer such a system were to Frege's original one (except, of course, for its inconsistency), the more faithfully the proof would reflect Frege's views. Still, requiring that the proof be conducted within a predicative system has nothing to do with faithfulness to those views. The predicative character of {\sf F}$^{\mathsf{D}^{\mathsf{PC}}}_2$ and {\sf FH}$^{\mathsf{D}^{\mathsf{PC}}}_2$ plays a role in my rendering of Frege's definition only insofar as it ensures the consistency of these systems.

Not requiring that the proof of the adequacy of the construction be conducted within the same system in which the construction itself is carried out is all the more plausible in light of the fact that there is room for thinking that Frege himself regarded his envisaged existence proof of nonempty domains of magnitudes as an external addition to his own definition. 

The sketch Frege presents in \S~II.164 is, indeed, essentially independent of his very definition of these domains and of positive classes. This definition renders these classes and domains as extensions of concepts under which fall extensions of permutations of binary relations; and Frege's choice to render the informal (and historically quite loaded) notion of magnitudes by means of extensions of permutations did not depend solely on the technical advantages afforded by the logical nature of binary relations---namely, the possibility of easily defining on them an additive operation and an inversion operator---but was also a consequence of his philosophical understanding of that notion\footnote{This is made clear by the quote from Gauss that Frege inserts in \S~II.162 of his treatise. For a critical appraisal of this understanding, see \cite{Dummett1991}, pp.~278--280.}. This independence could, then, not have extended so far as to dispense with the requirement that the relevant instance of such domains be provided by a system of permutations. In my view, the independence is, however, made clear by the fact that, after having so strongly opposed all the arithmetical definitions of real numbers available in his time\footnote{This is the essential point of the \textit{pars destruens} of his argument concerning real numbers, presented in Part III.1 of his treatise.}, Frege showed no reluctance in admitting that this instance be fully arithmetical in nature, thereby allowing his existence proof to rest on the assumption that both the natural numbers and the $2^{\aleph_0}$ infinite classes they may form actually exist. In the absence of any other instance of nonempty domains of magnitudes, this would have openly conveyed the idea that real numbers are arithmetical objects, after all---an idea that Frege was certainly heartily opposed to. The dependence of his instance of domains of magnitudes on natural numbers might therefore have been acceptable to him only insofar as it went together with a tacit admission both of the independence of the existence proof from the definition of the former numbers, and of the availability of other (non-arithmetical) instances of such domains.

This suggests that the aim Frege ascribed to his existence proof was not that of validating his definition, but rather that of providing a model of it easy to define with the means he had at hand, thereby making its non-arbitrariness manifest. \textit{Mutatis mutandis}, this rationale is analogous to that commonly invoked---explicitly or implicitly---when it is accepted that Cantor's and Dedekind's definitions of real numbers (as Cauchy sequences or cuts of rationals) are sufficient to establish their existence, and then to show that the structure of a totally ordered and Dedekind-complete field admits some instances. Frege's opposition to these definitions thus seems not to have stemmed from their failure to accomplish this task, but rather from the fact that they do so without first bringing into view the intrinsic nature of real numbers---namely, their being ratios of magnitudes. As in those cases, the argument appears to take for granted the existence of a paradigmatic countable instance of a more elementary structure, and to claim that this suffices to guarantee the existence of an uncountable instance of a less elementary structure, whose elements are conceived as countable sequences (or sets) of elements drawn from the former instance.

This brings us to the second of the foregoing questions: does the task of rendering Frege's definition of real numbers actually require an existence proof for nonempty domains of magnitudes? There is no doubt that Frege himself was convinced that such a proof ought to be provided. Hence, if the question is whether this task can be accomplished in strict observance of Frege's indications, the answer is surely negative. Still, nothing forbids---at least provisionally, and only for the limited purpose of the final considerations of the present \S---to relax the constraint of faithfulness and to address the question in more general terms: does the definition of real numbers I am here proposing actually require such a proof?

Treating a proof of the sort suggested by Frege---which I have summarily rephrased above---as a genuine existence proof rests on the (quite doubtful) admission not only that natural numbers genuinely exist, but also that, provided they do, the mere definition of Frege's pair suffices to ensure the existence of these very pairs. In our setting, this admission consists either in accepting that writing down a formula such as the right-hand side of (\ref{eq.FP1}) or in adopting an abstraction principle like (\ref{eq.4.6}) is, respectively, sufficient to secure the genuine existence of the objects satisfying that formula or of the \textit{abstracta} introduced by that principle.

But why should this be so? What could lead us to believe not only that either proving the successor axiom, or simply adopting it as such---together with a suitable definition of zero, or its identification with a primitive designated object---secures the genuine existence of a countable infinity of objects such as the natural numbers, but also that the genuine existence of these objects secures the genuine existence of an uncountable infinity of other objects defined in terms of them? The question is not purely rhetorical; rather, it serves to bring out that either genuine existence is to be understood as nothing more than internal existence in a Carnapian sense---namely, as the outcome of a purely intellectual construction without any pretension to establishing facts external to that construction---or its admission ultimately rests on nothing but an act of faith. I certainly do not intend here to enter into the traditional ontological debate about mathematical objects. I confine myself to noting that, in the absence of such an act of faith, regarding the existence of a nonempty positive class or of domains of magnitudes (as well as of the real numbers themselves) as established by the definition of Frege's pairs and of appropriate permutations on them, together with the proof that these permutations satisfy the relevant structural conditions---though not by the very definition of those classes or domains---can only depend on our being psychologically more reassured and intellectually more at ease with a genetic description of a less elementary \textit{in re} structure in terms of a more elementary one than with the mere \textit{ante rem} definition of the former.

Why not, then, pursue a different route, in line with \textit{Ante Rem} structuralism (\citealt{Shapiro1997}), and reject the idea that an existence proof is really necessary? Or at least, why not admit that geometry---and even the empirical world, when suitably idealized---offers numerous examples of magnitudes operating within their respective contexts, and that the formal definitions of the structures of positive classes and domains of magnitudes merely serve to articulate, as precisely as possible, the relational features of these examples, which are themselves given independently of any formal definition?

I need to be clear on this point, in order to avoid any misunderstanding. I am not arguing that it suffices to look at the physical world, or at the practice of elementary geometry, to find such classes or domains \textit{ipso facto} available to our perception or to intellectual insight. I have no doubt that this is not the case. What I mean, rather, is that intellectual achievements other than the mere articulation of a definition of these structures and the construction of particular instances of them can make us acquainted with a theoretical output of which such a definition may be regarded as an appropriate rendering.

Concerning the empirical world, it suffices to look at measurement theory (as presented, for instance, in \citealt{Krantz1971}) to see how concrete and finite ontologies can be faithfully ``represented'' by formal structures such as those of positive classes or domains of magnitudes. This does not mean that the elements of these structures exist within those ontologies as empirical objects, but rather that such structures can be conceived as appropriate completions of those ontologies---and indeed as being suggested by them. If this is admitted, it should also be admitted that the existence of instances of these structures may be taken to be established by proving a ``representation theorem'' showing that this completion functions as an appropriate idealization of an empirical reality.

Concerning geometry, a perspicuous example is provided by the following argument, inspired by Proposition X.2 of Euclid's \textit{Elements}, a piece of mathematics with which Frege was presumably familiar. 

Let $\mathbf{a}$ and $\mathbf{b}$ be two segments whatsoever, such that $\mathbf{b}<\mathbf{a}$. Suppose that segments comply with the Archimedean property (namely, in Euclid's language, that they ``have a ratio to one another'': see \textit{Elements}, def. V.4)\footnote{The prevailing interpretation among historians is that, according to Euclid, ``two magnitudes [\ldots] have a ratio to one another'' (\citealt{EuclidEH}, vol.~2, p.~114) if and only if they are homogeneous. This implies that homogeneous magnitudes of any sort---including segments---comply \textit{ipso facto} with the Archimedean property for him.\label{ft.hom}}. This allows one to iterate the following procedure---the so-called Euclid's algorithm---, where $n_i$ ($i = 0,1,2,\ldots$) are appropriate nonnegative integers:
$$
\begin{array}{l}
\mathbf{a} = \mathbf{n}_0\mathbf{b} + \mathbf{r}_0 \medskip \\
\mathbf{b}  = \mathbf{n}_1\mathbf{r}_0 + \mathbf{r}_1 \medskip \\
\mathbf{r}_0 = \mathbf{n}_2\mathbf{r}_ 1+ \mathbf{r}_2 \medskip \\
\ldots
\end{array}
$$
where $\mathbf{r}_i$ ($i = 0,1,2,\ldots$) are additional segments (all constructible from $\mathbf{a}$ and $\mathbf{b}$, according to Euclid's propositions I.2-3), such that $\mathbf{r}_0 < \mathbf{b}$ and $\mathbf{r}_{i+1} < \mathbf{r}_i$. 

In the case in which, for some value $\mathbf{i}$ of $i$, $\mathbf{r}_{\mathbf{i}-2} = \mathbf{n}_\mathbf{i} \mathbf{r}_{\mathbf{i}-1}$ (where, for the sake of notational simplicity, we stipulate that $\mathbf{r}_{-2} = \mathbf{a}$ and $\mathbf{r}_{-1} = \mathbf{b}$), the procedure terminates at step $\mathbf{i}$, thereby ensuring that $\mathbf{a}$ and $\mathbf{b}$ are commensurable. Nothing, however, guarantees that this occurs. In the case in which it does not, the two segments are incommensurable. The (finite or infinite) sequence of nonnegative integers $\left\{\mathbf{n}_i\right\}_{\left[\mathbf{a},\mathbf{b}\right]}$ associated with the two segments $\mathbf{a}$ and $\mathbf{b}$ encodes the ratio these segments ``have to each another''\footnote{See footnote \ref{ft.hom}, above.}.

Let us now consider any pair of segments. Let us state that these segments bear the binary relation $\mathbf{R}^{\left[\mathbf{a},\mathbf{b}\right]}$ if and only if the ratio they have to each other is encoded by the same (finite or infinite) sequence of nonnegative integers $\left\{\mathbf{n}_i\right\}_{\left[\mathbf{a},\mathbf{b}\right]}$ associated with the two segments $\mathbf{a}$ and $\mathbf{b}$; namely, they have the same ratio as these segments. Using Thales' theorem and appealing to Euclid's definition V.5---with which Frege was presumably also familiar\footnote{See p.~\pageref{p.Eucl}, above.}---we can prove that, for any segment $x$, there is a segment $y$ (smaller than it) such that $x\mathbf{R}^{\left[\mathbf{a},\mathbf{b}\right]}y$, and any other segment $z$ such that $x\mathbf{R}^{\left[\mathbf{a},\mathbf{b}\right]}z$ is equal to $y$. In the same way, we can prove that, for any segment $y$, there is a segment $x$ (greater than it) such that $x\mathbf{R}^{\left[\mathbf{a},\mathbf{b}\right]}y$, and any other segment $z$ such that $z\mathbf{R}^{\left[\mathbf{a},\mathbf{b}\right]}y$ is equal to $x$. The relation $\mathbf{R}^{\left[\mathbf{a},\mathbf{b}\right]}$ is then a permutation on the equivalence classes of segments induced by the equality relation among them.
 
Define the relation $\mathbf{R}^{\left[\mathbf{b},\mathbf{a}\right]}$ by stating that $y\mathbf{R}^{\left[b,a\right]}x \Leftrightarrow x\mathbf{R}^{\left[a,b\right]}y$, for any segments $x,y$ such that $y<x$, and take $\mathbf{R}^{\left[\mathbf{a},\mathbf{a}\right]}$ to be the identity relation---which results from the composition of $\mathbf{R}^{\left[\mathbf{a},\mathbf{b}\right]}$ and $\mathbf{R}^{\left[\mathbf{b},\mathbf{a}\right]}$. Let the extensions of these relations be defined as the totality of pairs $\langle \overline{x}, \overline{y} \rangle$ of the equivalence classes $\overline{x}$, $\overline{y}$ respectively including two segments $x,y$, such that $x\mathbf{R}^{\left[\mathbf{a},\mathbf{b}\right]}y$, $x\mathbf{R}^{\left[\mathbf{b},\mathbf{a}\right]}y$, and $x\mathbf{R}^{\left[\mathbf{a},\mathbf{a}\right]}y$, respectively. The totality of the extensions of all relations $\mathbf{R}^{\left[a,b\right]}$, for $a$ and $b$ varying on segments such that $b<a$, forms a positive class. The corresponding domain of magnitudes is obtained by adding the extensions of the relations $\mathbf{R}^{\left[b,a\right]}$ and $\mathbf{R}^{\left[a,a\right]}$.

The argument can be generalized by replacing segments with any other sort of magnitudes, in Euclid's sense. To better understand this sense, it is worth noting that, in Proposition X.2, Euclid does not refer to segments, but more generally to ``magnitudes [{\greektext{mege'jh}}]'', thereby clearly implying (in keeping with the terminology used in Book V) that a magnitude is simply an element of whatever totality of homogeneous\footnote{See footnote \ref{ft.hom}, above.} items can be subjected to his algorithm. This, however, together with the unavailability of any result able to play the role of Thales' theorem---which would require supposing the existence and uniqueness of the fourth proportional (namely the totality and functionality of the relevant relations) as part of the (tacit) definition of magnitudes---would render the generalization ineffective. Far from providing an instantiation of a general structure, it would merely display such a structure, and would in turn require appropriate instantiations (which Euclid does, in fact, provide in the first four books of the \textit{Elements}). Apart from conceiving magnitudes as the extensions of the relevant relations, rather than as the objects on which these relations are defined, Frege's approach thus seems to fit quite well with Euclid's, and may even have been inspired by it. This is what makes the foregoing example of segments particularly significant.

One might retort that the argument lacks rigor, and that the multiple analytic definitions of the real numbers and theories of magnitudes proposed in the second half of the $19^{th}$ century, including Frege's, were intended precisely to remedy similar deficiencies. Two straightforward replies are, however, available. On the one hand, one may observe that the argument can be rendered fully rigorous by embedding it within Hilbert's axiomatization of Euclidean geometry, as presented in the \textit{Grundlagen der Geometrie} (\citeyear{Hilbert1899}), or within any other suitable formalization of Euclidean geometry. On the other hand, one may repeat, \textit{mutatis mutandis}, the same line of reasoning applied in the case of the empirical world. Frege's definition of positive classes and domains of magnitudes---or, more generally, any consistent rendering of it---may be conceived as a rigorous, generalized account of Euclid's approach. This suggests taking the existence of nonempty such classes and domains to be established simply by showing how this account operates within the new setting.\footnote{One might also object that the argument is not geometrical in nature, since it treats magnitudes as successions of nonnegative integers (that is, natural numbers). This would be misguided, however. Nonnegative integers are introduced here merely to count segments; and it is precisely the prior acceptance that segments---rather than sequences of numbers---are available as such that may warrant viewing the argument as a kind of existence proof. The argument could also be restated so as to dispense with any appeal to Euclid's algorithm, and the corresponding sequences of nonnegative integers, by appealing instead directly to Definition V.5. The formulation given above, however, appears more effective, however.}.

There is no doubt---as noted above---that Frege regarded it as part of his task to provide an existence proof for nonempty domains of magnitudes. It nevertheless remains that his repeated claim that real numbers must be conceived as ratios of magnitudes, in light of their fundamental role in measurement, may also be understood as a tacit endorsement of the view that magnitudes are already there prior to any definition of such domains, and that what remains to be done is merely to construct a model for this definition within his own formal system---a task that may be regarded less as a requirement of existence than as one of autonomy. On this reading, his views would not be so far from those suggested here.

\section{The Real Numbers\label{Sect.RN}}

We can now turn to the second of the three tasks that Frege left unaccomplished: defining ratios on domains of magnitudes, which are to be identified with real numbers. Unlike what he does for the first of these tasks, Frege offers no indication whatsoever of how this one might be carried out.

\subsection{Identifying the Real Numbers\label{Sect.IRN}}

Two natural options, however, seem to have been available to him: either to appeal to a new and suitable abstraction principle to be added to his system as a new basic law, or to define these ratios directly as extensions of appropriate relations. While addressing this issue, Dummett (\citeyear{Dummett1991}, p.~283) suggests that, for this purpose, ``Frege would have had to use the Euclidean definition, or something very like it''. The context makes it clear that Dummett refers to Euclid's definition of proportionality (\textit{Elements}, V.5), which I have already mentioned in \S~\ref{Sect.AA}. Although this suggestion enjoys broad consensus, it is not sufficient to settle the choice between the two options.

Before addressing them, it is appropriate to examine more closely how this definition might be reformulated in the present setting. This raises two problems:
\begin{description}
\item ~--- The definition relies on natural numbers to define equimultiples of different magnitudes, and therefore cannot be reformulated as such without an appropriate definition of these same numbers;
\item ~--- The definition applies only to intrinsically positive magnitudes (since Euclid did not even conceive of nonpositive magnitudes), and thus can only be used, \textit{mutatis mutandis}, to define ratios on positive classes, rather than directly on domains of magnitudes.
\end{description}

The alternative proposal advanced by Roeper (\citeyear{Roeper2020})---also mentioned in \S~\ref{Sect.AA}---avoids both problems, but renders the identity condition for the relevant ratios much less informative, so to speak, about what makes the ratio of two given magnitudes the same as that of two others. According to this definition, the identity depends on the existence of an unspecified isomorphism (or automorphism, if the four magnitudes belong to the same domain). Identifying the relevant isomorphism (or automorphism) that equates the former ratio with the latter ultimately requires reducing this identity condition to that expressed by Euclid's definition. This is why I prefer to follow Dummett (though nothing would prevent one from following Roeper and still accomplishing the same task)\

Suppose that $\mathbf{a}$, $\mathbf{b}$, $\mathbf{a}'$, and $\mathbf{b}'$ are four (intrinsically positive) magnitudes, pairwise homogeneous ($\mathbf{a}$ with $\mathbf{b}$ and $\mathbf{a}'$ with $\mathbf{b}'$). Euclid's definition V.5 can be modernly stated as follows:
\begin{equation}
\mathbf{a} : \mathbf{b} = \mathbf{a}' : \mathbf{b}' \Leftrightarrow \forall n,m \left[
\begin{array}{l}
n\mathbf{a} < m\mathbf{b} \Leftrightarrow 
n\mathbf{a}' < m\mathbf{b}' \, \wedge \medskip \\
n\mathbf{a} = m\mathbf{b} \Leftrightarrow 
n\mathbf{a}' = m\mathbf{b}' \, \wedge \medskip \\
n\mathbf{b} < m\mathbf{a} \Leftrightarrow 
n\mathbf{b}' < m\mathbf{a}'
\end{array}
\right],
\end{equation}
where $n$ and $m$ range over positive natural numbers.
If the relevant magnitudes form an Archimedean domain, the first (or third) conjunct on the right-hand side of this definition provably entails the other two. Hence, what is required to solve the two problems mentioned above is to reformulate the condition that 
\begin{equation}
n\mathbf{a} < m\mathbf{b} \Leftrightarrow n\mathbf{a}' < m\mathbf{b}' \label{CondEucl}
\end{equation}
without appealing to natural numbers, and to adapt it appropriately to the case of magnitudes that may be either positive or nonpositive.

Both tasks can be dismissed, provided that one seeks not only an appropriate definition of certain objects that function as natural numbers in the present setting (as done in §~\ref{EDM}, while rendering Frege's pairs), but also a definition of the (external) multiplication of a magnitude by one of these objects, and accepts the strategy of first defining positive real numbers, then extending the domain to contain nonpositive ones through the usual procedure. 

This would dissolve both problems, but would conflict with Frege's opposition to piecemeal definitions (as spelled out in \S\S~II.57-65), and would make the definition of real numbers dependent on that of natural numbers (or some \textit{aliases} of them)---contrary to Frege's principled separation of the former from the latter. In order to remain as close as possible to Frege's indications and attitudes, it is, then, preferable to confront and solve both problems head-on.

This is possible with the help of appropriate tricks, both consistent with Frege's practice. \textit{Mutatis mutandis}, these tricks have already been applied in \cite{PanzaBoccuniRN}, which allows me to be more concise here.

The first trick is the same one used to state and prove the Archimedeanicity property of positive classes (see \S~\ref{Sect.AetC}, above). It pertains to abbreviation-clause (\ref{Mult}). With this clause at hand, we can easily express the condition that two extensions of binary relations are multiples of the same extension, and that one of them is smaller than or equal to the other over a positive class:
\begin{equation}
_{\left( x\right)}\hspace{-.1cm}\left( y\right) _{\ast }^{\unlhd}\hspace{-.1cm}\left( w,z\right)
=_{abbr.} \fged \left(x\right) \wedge \frown \left(y, x \right) \wedge
\left(y\right)^{~\ast}_{\left(y\right)}\hspace{-.1cm}\left(w\right)
\wedge 
\left(y\right)^{~\ast}_{\left(y\right)}\hspace{-.1cm}\left(z\right)
\wedge \left(<_{x}\hspace{-.1cm}\left(w, z\right) 
\vee
w=z\right) .
\end{equation}
This makes asserting that $_{\left( \mathbf{x}\right)}\hspace{-.1cm}\left( \mathbf{y}\right) _{\ast }^{\unlhd}\hspace{-.1cm}\left( \mathbf{w},\mathbf{z}\right)$ tantamount to asserting that $\mathbf{x}$ is a positive class, both $\mathbf{w}$ and $\mathbf{z}$ are multiples of $\mathbf{y}$ over this class, and $\mathbf{w}$ is smaller than or equal to $\mathbf{z}$.

We can now employ another of Frege's tools---crucially operative within HP---to express the condition that two extensions of binary relations are equimultiples of different bases, either over the same or over distinct positive classes.
To this end, we need only express the fact that there are as many multiples of the first base less than or equal to the first extension as there are multiples of the second base less than or equal to the second extension.
This is captured by the following abbreviation-clause:
\begin{equation}
_{\left( x,y\right) }\mathcal{EM}\left( z,w,z',w'\right)
=_{abbr.} \\ 
\exists R\left[ 
\begin{array}{l}
\forall v\left[ 
\begin{array}{l}
_{\left(x\right)}\hspace{-.1cm}\left(z\right) _{\ast }^{\unlhd}\hspace{-.1cm}\left(v,w\right)
\Rightarrow \medskip  \\ 
~~\exists !v'\left[ 
\begin{array}{l}
\hspace{-.1cm}vRv' \wedge \, _{\left(y\right)}\hspace{-.1cm}\left(z'\right)_{\ast }^{\unlhd}\hspace{-.1cm}\left(v',w'\right) \medskip 
\end{array}%
\right] 
\end{array}%
\right] \wedge \medskip  \\ 
\forall v' \left[ 
\begin{array}{l}
_{\left(y\right)}\hspace{-.1cm}\left(z'\right)_{\ast }^{\unlhd}\hspace{-.1cm}\left( v',w'\right) \Rightarrow \medskip  \\ 
~~\exists !v\left[ 
\begin{array}{l}
vRv'\wedge \, _{\left(x\right)}\hspace{-.1cm}\left(z\right)_{\ast }^{\unlhd}\hspace{-.1cm}\left(v,w\right) 
\end{array}%
\right] 
\end{array}%
\right] 
\end{array}%
\right] . 
\end{equation}
Hence, if $\mathbf{x}$ and $\mathbf{y}$ are two (possibly coinciding) positive classes, $\mathbf{z}$ belongs to the first, and $\mathbf{z}'$ to the second, asserting that $_{\left( \mathbf{x},\mathbf{y}\right) }\mathcal{EM}\left( \mathbf{z},\mathbf{w},\mathbf{z}',\mathbf{w}'\right)$ amounts to asserting that $\mathbf{w}$ and $\mathbf{w}'$ are, respectively, equimultiples of $\mathbf{z}$ and $\mathbf{z}'$ over these positive classes.

This provides us with the appropriate tool to address the first problem. This merely requires adopting the following additional abbreviation-clause:
\begin{equation}
_{\left( x,y\right) }\mathcal{EU}\left( z,w,z',w'\right)
=_{abbr.} \\ 
\forall _{\left( \frown x\right) }v,u\forall _{\left( \frown
y\right) }v',u'\left[ 
\begin{array}{l}
\left( 
\begin{array}{l}
_{\left( x,y\right) }\mathcal{EM}\left( z,v,z',v'\right)
\wedge \medskip  \\ 
_{\left( x,y\right) }\mathcal{EM}\left( w,u,w',u'\right) 
\end{array}%
\right) \Rightarrow \medskip  \\ 
\qquad \qquad \qquad <_{x}\hspace{-.1cm}\left(v, u\right)  \Leftrightarrow \hspace{.15cm} <_{y}\hspace{-.1cm}\left(v',u'\right)
\end{array}%
\right] . 
\label{3.5}
\end{equation} 
If $\mathbf{x}$, $\mathbf{y}$, $\mathbf{z}$, and $\mathbf{z}'$ are as above, $\mathbf{w}$ belongs to $\mathbf{x}$, and $\mathbf{w}'$ to $\mathbf{y}$, asserting that $_{\left( \mathbf{x}, \mathbf{y}\right)} \mathcal{EU}\left( \mathbf{z},\mathbf{w},\mathbf{z}',\mathbf{w}'\right)$ amounts to asserting that for any pair of equimultiples $v$ and $v'$ of $\mathbf{z}$ and $\mathbf{z}'$ over the positive classes $\mathbf{x}$ and $\mathbf{y}$, respectively, and any pair of equimultiples $u$ and $u'$ of $\mathbf{w}$ and $\mathbf{w}'$ over these same classes, $v$ is less than $u$ if and only if $v'$ is less than $u'$.
Informally, this is equivalent to asserting that: 
$$
\forall n,m \left[n\mathbf{z} < m\mathbf{w} \Leftrightarrow n\mathbf{z}' < m\mathbf{w}'\right], \label{eq.5.6}
$$
as required.

We now turn to the second problem.
To address it, we can again appeal to the condition expressed by abbreviation-clause (\ref{3.5}), distinguishing the case in which the relevant ratio involves two elements of a positive class from the case in which it involves the additive inverse of an element of a positive class and an element of that class, and adding an obvious condition for the remaining case, where the ratio involves the extension of the identity relation and any element of the same positive class.
In other words, the solution consists in appealing to (\ref{3.5}) to express the identity condition for ratios of magnitudes, assuming that their denominator is always positive (i.e., belongs to a positive class), and distinguishing three cases: one in which the numerator is also positive; one in which the additive inverse of the numerator is positive; and one in which the numerator is the extension of the identity relation.
Although this involves a case distinction---respectively concerning positive and negative ratios (or real numbers), and the real zero---each case is treated independently of the others, so that their distinction does not amount to a piecemeal definition.

This suggests the following abbreviation-clause:
 \begin{equation}
 _{\left( x,y\right)}\left(z:w:\hspace{.05cm}:z':w'\right) =_{abbr.} 
\left\{
\begin{array}{l}
\left
[\begin{array}{l}
\frown \left( z,x\right) \wedge \frown \left( z',y\right) \wedge 
\\ 
_{\left( x,y\right) }\mathcal{EU}\left( z,w,z',w'\right) 
\end{array}%
\right] \vee \medskip  \\ 
\left[ 
\begin{array}{l}
\frown \left( z^-,x\right) \wedge \frown \left( z'^-,y\right)
\wedge \medskip  \\ 
_{\left( x,y\right) }\mathcal{EU}\left( z^{-},w,z'^-,w\right) 
\end{array}%
\right] \vee \medskip  \\ 
\left[z=w\sqcup w^- \wedge z'=w' \sqcup w'^-\right] 
\end{array}\right. . \label{eq.5.7}
\end{equation}
If $\mathbf{x}$, $\mathbf{y}$, $\mathbf{w}$, and $\mathbf{w}'$ are as above---so that $\mathbf{w}$ and $\mathbf{w}'$ are positive magnitudes---and $\mathbf{z}$ and $\mathbf{z}'$ respectively belong to the corresponding domains of magnitudes, then asserting that $_{\left(\mathbf{x},\mathbf{y}\right)}\left(\mathbf{z}:\mathbf{w}:\hspace{.05cm}:\mathbf{z}':\mathbf{w}'\right)$ is informally tantamount to asserting that either $\mathbf{z}$ and $\mathbf{z}'$ are also positive and condition (\ref{eq.5.6}) holds, or that $\mathbf{z}$ and $\mathbf{z}'$ are negative and this same condition holds when they are replaced by their corresponding positive magnitudes $\mathbf{z}^-$ and $\mathbf{z}'^-$, or that both $\mathbf{z}$ and $\mathbf{z}'$ are null magnitudes, i.e., they are both the extension of the identity relation.

We now have the appropriate tools to explore the two options mentioned at the beginning of this section.

Let us begin with the first. This appears to be the option suggested by Dummett (\citealt{Dummett1991}, pp.~290-291):
\begin{quote}
[\ldots][Frege's] definition would of necessity have been essentially Euclid's, all the same. This definition would give the criterion of identity for ratios; we might therefore naturally expect Frege then to define the real numbers by logical abstraction [\dots].
\end{quote}
This option could be implemented by extending {\sf{F}}$^{\mathsf{D}^{\mathsf{PC}}}_2$ through the addition of the following abstraction principle, as a new proper axiom:
\begin{equation}
\left\{ 
\begin{array}{l}
\forall _{\left( \fged\right) }x,y \\ 
\forall _{\left( \frown \text{ð}x\right) }z\forall _{\left( \frown
x\right) }w \\ 
\forall _{\left( \frown \text{ð}y\right) }z'\forall _{\left(
\frown y\right) }w'%
\end{array}%
\right\} \left[ 
\mathrm{RAT}_{x}\left[z,w\right] =\mathrm{RAT}_{y}\left[ z',w'\right] 
\Leftrightarrow \,
 _{\left( x,y\right)}\left(z:w:\hspace{.05cm}:z':w'\right)%
\right],
\tag{{\sc{EUCL}}[$\sf{FR}_{2}^{\sf{D}^{\sf{PC}}}$]} 
\end{equation}
where  `$\sf{FR}_{2}^{\sf{D}^{\sf{PC}}}$' denotes the new theory obtained from $\sf{F}_{2}^{\sf{D}^{\sf{PC}}}$ by adding this new proper axiom.

Of course, if $\mathbf{x}$ is a positive class, $\mathbf{w}$ belongs to it, and $\mathbf{z}$ to the corresponding domain of magnitudes, then `$\mathrm{RAT}_{\mathbf{x}}\left[\mathbf{z},\mathbf{w}\right]$' is intended to denote the ratio of $\mathbf{z}$ to $\mathbf{w}$ over this domain.
The real numbers can then be straightforwardly identified with the objects satisfying the following open formula:
\begin{equation}
\mathcal{R}\left(y\right) =_{abbr.} \exists_{\left( \fged\right) } x \exists_{\left(\frown \text{ð}x\right) } z
\exists_{\left(\frown x\right) }w \left[y=\mathrm{RAT%
}_{y}\left[ z,w\right] \right] . 
\tag{{\sc{RealNum}}[$\sf{FR}_{2}^{\sf{D}^{\sf{PC}}}$]} 
\end{equation}

As Dummett himself notes (\textit{ibidem}, p.~291), however, this ``would not yield the result [\dots][Frege] demands in [\dots][the] last sentence'' of his treatise---namely, the following (\citealt{FregeGG}, \S~II.245; \citeyear{FregeGGE}, pp.~243$_2$):
\begin{quote}
And we will then also be able to prove that the real numbers themselves belong as magnitudes to the domain of a positive class.
\end{quote} 
Indeed, when real numbers are identified with the objects satisfying the formula {\sc{RealNum}}[$\sf{FR}_{2}^{\sf{D}^{\sf{PC}}}$], they cannot be provably shown to form a domain of magnitudes in Frege's sense, simply because they cannot be provably identified as extensions of binary relations.

According to Dummett (\textit{ibidem}), in order to meet this demand, Frege should have refrained from directly identifying real numbers with ratios of magnitudes, and instead identified them with the extensions of the relations borne by two magnitudes when they stand in the same ratio as two fixed magnitudes.

This suggests adopting the second option. Let us explore it.

To do so, we must first establish a crucial result---a suitable version of the existence-of-the-fourth-proportional theorem:
\begin{equation}
\forall _{\left( \fged\right) }x,y
\forall _{\left( \frown \text{ð}x\right) }z\forall _{\left( \frown
x\right) }w
\forall _{\left(
\frown y\right) }w' \exists!_{\left( \frown \text{ð}y\right) }z'
\left[
 _{\left( x,y\right)}\left(z:w:\hspace{.05cm}:z':w'\right)
\right].\tag{{\sc{4thProp}}[$\sf{FR}_{2}^{\sf{D}^{\sf{PC}}}$]}
\end{equation}
If $\mathbf{x}$ and $\mathbf{y}$ are two (possibly coinciding) positive classes, with $\mathbf{w}$ belonging to the former, $\mathbf{w}'$ to the latter, and $\mathbf{z}$ to the domain of the former, then the theorem asserts that there exists one and only one element $z'$ in the domain of the latter such that
$$
_{\left(\mathbf{x},\mathbf{y}\right)}\left(\mathbf{z}:\mathbf{w}:\hspace{.05cm}:z':\mathbf{w}'\right).
$$
The proof of this theorem does not rely on impredicative comprehension and can therefore be carried out entirely within $\sf{F}_{2}^{\sf{D}^{\sf{PC}}}$.

For the sake of simplicity, let us focus on the case in which $\mathbf{z}$ belongs to $\mathbf{x}$, which makes the theorem assert the existence of a unique element $z'$ in $\mathbf{y}$---rather than, more generally, in its domain---that satisfies the condition above.

A straightforward way to prove the theorem in this restricted case is to appeal to the following abbreviation-clause, which mimics Euclid's definition of the ``greater ratio'' relation (\textit{Elements}, Def. V.7):
\begin{equation}
_{\left( x,y\right) }
\left(z : w > z' : w'\right)
=_{abbr.} \\ 
\exists_{\left( \frown x\right) }v,u\exists_{\left( \frown
y\right) }v',u'\left[ 
\begin{array}{l}
\left( 
\begin{array}{l}
_{\left( x,y\right) }\mathcal{EM}\left( z,v,z',v'\right)
\wedge \medskip  \\ 
_{\left( x,y\right) }\mathcal{EM}\left( w,u,w',u'\right) 
\end{array}%
\right) \wedge \medskip  \\ 
\qquad \qquad \qquad \leq_{x}\hspace{-.1cm}\left(u, v\right)  \wedge <_{y}\hspace{-.1cm}\left(v',u'\right)
\end{array}%
\right] . 
\label{3.5a}
\end{equation} 
If $\mathbf{x}$, $\mathbf{y}$, $\mathbf{z}$, $\mathbf{w}$, and $\mathbf{w}'$ are as above, and $\mathbf{z}'$ belongs to $\mathbf{y}$, then asserting that $_{\left( \mathbf{x}, \mathbf{y}\right)}\left( \mathbf{z} : \mathbf{w} > \mathbf{z}' : \mathbf{w}'\right)$ amounts to asserting that there exists a pair of equimultiples $v$ and $v'$ of $\mathbf{z}$ and $\mathbf{z}'$ over $\mathbf{x}$ and $\mathbf{y}$, respectively, and a pair of equimultiples $u$ and $u'$ of $\mathbf{w}$ and $\mathbf{w}'$ over these same classes, such that $u$ is less than or equal to $v$, while $v'$ is less than $u'$. Informally, this is equivalent to asserting that:  
$$
\exists n,m \left[m\mathbf{w} \leq n\mathbf{z} \wedge n\mathbf{z}' < m\mathbf{w}'\right],
$$
which is the condition that, in Euclidean terms, makes $\mathbf{z}$ ``have a greater ratio to'' $\mathbf{w}$ than $\mathbf{z}'$ to $\mathbf{w}'$ (\citealt{EuclidEH}, vol. 2, p.~114).

Suppose $\mathbf{x}$, $\mathbf{y}$, $\mathbf{z}$, $\mathbf{w}$, and $\mathbf{w}'$ are as above. Then it is readily seen that
$$
\forall_{\left(\frown \mathbf{y}\right)} t,t' \left[\left(_{\left(\mathbf{x},\mathbf{y}\right) }\left(\mathbf{z}:\mathbf{w} > t :\mathbf{w}'\right)
\wedge \leq_{y}\hspace{-.1cm}\left(t', t\right)\right) \Rightarrow \, _{\left(\mathbf{x},\mathbf{y}\right) }\left(\mathbf{z}:\mathbf{w}>t' : \mathbf{w}'\right)\right],
$$  
while the density and Archimedean property of $\mathbf{y}$ respectively ensure that:
$$  
 \exists v_{\left(\frown \mathbf{y}\right)} \left[_{\left(\mathbf{x},\mathbf{y}\right) }\left(\mathbf{z}:\mathbf{w}>v:\mathbf{w}'\right)\right] \qquad \text{and} \qquad
 \exists u_{\left(\frown \mathbf{y}\right)} \left[\lnot \, _{\left(\mathbf{x},\mathbf{y}\right) }\left(\mathbf{z}:\mathbf{w}>u:\mathbf{w}'\right)\right].
$$
There will then be a subclass $\mathbf{y}'$ of $\mathbf{x}$, namely an extension such that:
$$
\forall_{\left(\frown \mathbf{y}' \right)}v\left[\frown \left(v, \mathbf{y}\right) \right],
$$
which is also such that
$$
\forall t \left[ \frown \left(t,\mathbf{y}'\right) \Leftrightarrow \, _{\left(\mathbf{x},\mathbf{y}\right) } \left(\mathbf{z}:\mathbf{w}>t:\mathbf{w}'\right) \right],
$$
and
$$
\exists_{\left(\frown y\right)}v\left[\frown \left(v,\mathbf{y}'\right)\right] \quad \text{,}  \quad
\exists_{\left(\frown y\right)}u\left[\frown \lnot \left(u,\mathbf{y}'\right)\right]  \quad \text{and}  \quad
\exists t\left[\Finv _{\left( \mathbf{y}\right) }\left(\mathbf{y}\right) \left( t\right)\right].
$$
Thus, the completeness of $\mathbf{y}$ ensures the existence of a least upper bound of $\mathbf{y}'$; this is the unique element of $\mathbf{y}$ that satisfies the open formula `$_{\left(\mathbf{x},\mathbf{y}\right) } \left(\mathbf{z}:\mathbf{w}:\hspace{.05cm}:z':\mathbf{w}'\right)$'. 

This establishes {\sc{4thProp}}[$\sf{FR}_{2}^{\sf{D}^{\sf{PC}}}$] under the assumption that $z$ and $z'$ range over positive classes. Extending the proof to the general case, in which $z$ and $z'$ range over the domains of these classes, is straightforward.

With this theorem in hand, we can reason informally as follows. Assuming (that) the existence of nonempty positive classes (has been proved), we can fix $x$ and $w$ by assigning them the values $\mathbf{x}$ and $\mathbf{w}$. For any $z$ in $\mathbf{x}$, there will be a binary functional relation $\mathbf{R}^{[\mathbf{x},\mathbf{w}]}_z$ on the elements of any positive class $y$ (possibly coinciding with $\mathbf{x}$) such that $z'\mathbf{R}^{[\mathbf{x},\mathbf{w}]}w'$ if and only if $_{\left( \mathbf{x},y\right)}\left(z:\mathbf{w}:\hspace{.05cm}:z':w'\right)$. This is a permutation, and one might suppose that Frege's plan was to identify real numbers with the extensions of such permutations, and then prove that these extensions themselves form a positive class.

The problem is that these permutations cannot be defined and proved to exist within any predicative framewok---i.e. neither within $\sf{F}_{2}^{\sf{D}^{\sf{PC}}}$, nor within $\sf{FH}_{2}^{\sf{D}^{\sf{PC}}}$. All we can do within the latter system is write a formula whose extension might be intended to be a ratio on a domain of magnitudes, namely, state that
\begin{equation}
\left\{ 
\begin{array}{l}
\forall _{\left( \fged\right) }x \\ 
\forall _{\left( \frown \text{ð}x\right) }z \\
\forall _{\left( \frown x\right) }w \end{array}%
\right\}
\left[
\begin{array}{l}
\mathrm{RAT}_{x}\left[z,w\right] = \medskip
\\ \text{€}_y \exists R\left[
\begin{array}{l}
y=\text{€}_{v,u}vRu \, \wedge \medskip\\
\forall t,s \left[tRs \Leftrightarrow \exists_{\left( \fged\right)}r \left[
\begin{array}{l}
\frown \left(t,\text{ð}r\right) \wedge \frown \left(s,r\right) \wedge \medskip \\
_{\left( x,r\right)}\left(z:w:\hspace{.05cm}:t:s\right)
\end{array}
\right]\right]
\end{array}
\right]
\end{array}\right],
\end{equation}
then identify the real numbers with the objects satisfying the same formula as {\sc{RealNum}}[$\sf{FR}_{2}^{\sf{D}^{\sf{PC}}}$], understood in accordance with this definition. 

This appears to provide too weak a basis for a (Fregean) foundation of real analysis. This suggests either favoring the first option or locally relaxing the predicative constraint by introducing a single impredicative comprehension axiom suitable for defining the relevant relations. In both cases, Frege's original system must be extended with a new proper axiom---whose consistency, however, appears to be ensured.

\subsection{Showing that the Identification is Appropriate}

This being said, let us turn to the first option. Is it mathematically appropriate to identify the real numbers to be the objects satisfying the formula \textsc{RealNum}[$\mathsf{{FR}_{2}^{{D}^{{PC}}}}$],  understood in accordance with abstraction principle \textsc{EUCL}[$\mathsf{{FR}_{2}^{{D}^{{PC}}}}$]?

The first point to note is that this identification cannot hold unless the existence of nonempty positive classes is either proved or assumed. The arguments I advanced in \S~\ref{EDM} toward this end might be rejected. In my view, the most delicate aspect of the first argument---namely, the one relying on the construction of an arithmetical instance of the relevant structure within \textsf{FH}$^\mathsf{D^{\mathsf{PC}}}_2$---is that it presupposes not only the existence of objects functioning as natural numbers, but also that of all the infinite classes (or successions) they may form. The second argument seems to me far more convincing: the existence of nonempty positive classes should simply be understood as their mathematical availability---that is, the possibility of working productively with and within them without encountering contradiction.
It therefore seems reasonable to grant this existence and proceed by assuming that the second and third existential quantifiers occurring in the formula {\sc{RealNum}}[$\sf{FR}_{2}^{\sf{D}^{\sf{PC}}}$] do not render it unsatisfiable.

Another important observation is that the identity on the left-hand side of \textsc{EUCL}[$\mathsf{{FR}_{2}^{{D}^{{PC}}}}$] suffices to ensure that identifying real numbers with the objects satisfying \textsc{RealNum}[$\mathsf{{FR}_{2}^{{D}^{{PC}}}}$]---understood in accordance with this principle---does not make these numbers distinct objects depending on which positive class instantiates the first quantifier. Any ratio on the domain of a nonempty positive class is, by definition, the same object as a ratio on any other such domain (if any), whose existence is guaranteed by \textsc{4thProp}[$\mathsf{{FR}_{2}^{{D}^{{PC}}}}$].

If we also allow the possibility of designating a specific element within any nonempty positive class, we can invoke \textsc{4thProp}[$\mathsf{{FR}_{2}^{{D}^{{PC}}}}$] to define an order isomorphism between any two domains of magnitudes. Let $\mathbf{x}$ and $\mathbf{y}$ be arbitrary positive classes, and let $\mathbf{w}$ and $\mathbf{w}^{\prime}$ be two designated elements of $\mathbf{x}$ and $\mathbf{y}$, respectively. The function $f_{[\mathbf{w},\mathbf{w}^{\prime }]}: \mathbf{x} \rightarrow \mathbf{y}$ defined by stating that $z^{\prime }=f_{[\mathbf{w},\mathbf{w}^{\prime}]}\left(z\right)$ if and only if $_{\left(\mathbf{x},\mathbf{y}\right)}\left(z:\mathbf{w}:\hspace{.05cm}:z^{\prime }:\mathbf{w}^{\prime}\right)$ provide such an isomorphism.  Moreover, because of \textsc{StOrd}[\textsf{F}$^\mathsf{D^{\mathsf{PC}}}_2$], this isomorphism is also additive. This can also be shown directly by observing that:
\begin{equation}
\forall_{\left(\frown \mathbf{x}\right)} z,v\left[ 
\begin{array}{l}
\left[_{\left(\mathbf{x},\mathbf{y}\right)}\left(z:\mathbf{w}:\hspace{.05cm}%
:f_{[\mathbf{w},\mathbf{w}^{\prime }]}\left(z\right):\mathbf{w}^{\prime
}\right) \wedge\, _{\left(\mathbf{x},\mathbf{y}\right)}\left(v:\mathbf{w}:%
\hspace{.05cm}:f_{[\mathbf{w},\mathbf{w}^{\prime }]}\left(v\right):\mathbf{w}%
^{\prime }\right)\right] \Leftrightarrow \medskip \\ 
\qquad\qquad\qquad\qquad\qquad\qquad\qquad _{\left(\mathbf{x},\mathbf{y}%
\right)}\left(z\sqcup w:\mathbf{w}:\hspace{.05cm}:f_{[\mathbf{w},\mathbf{w}%
^{\prime }]}\left(z\sqcup v\right):\mathbf{w}^{\prime }\right)%
\end{array}
\right].
\end{equation}

These are all important results, yet they do not address the central question. For the identification in question to be mathematically appropriate, it must meet two further conditions:

\begin{description}
\item ~---~It should enable one to prove that (if they exist) the real numbers, as identified through \textsc{RealNum}[$\mathsf{{FR}_{2}^{{D}^{{PC}}}}$], form a Dedekind-complete, totally ordered field. 
\item ~---~~It should enable one to prove that (if they exist), the real numbers as identified through \textsc{RealNum}[$\mathsf{{FR}_{2}^{{D}^{{PC}}}}$], satisfy the principal theorems of real analysis (suitably expressed).
\end{description}

Is this the case?

Proving that the second condition is met is beyond the scope of this paper. Even if the predicative system $\mathsf{{FR}_{2}^{{D}^{{PC}}}}$ is shown to be strong enough to satisfy the first condition, its limitations may still prevent the proof of certain key theorems of real analysis. Determining whether this is so---and, if so, identifying which theorems are affected---is a question for an appropriate sort of reverse mathematics, and must be left for future investigation.

As for the first condition, matters are much more straightforward. The first step is to define addition, multiplication, and order on the real numbers. The preceding considerations allow us to focus on the ratios defined over the domain of a single nonempty positive class: any definition or result concerning this domain may be understood as applying to real numbers in general. For simplicity, we may further restrict attention to the positive class corresponding to this domain, and define these operations and relations only on the ratios within it. Extending the relevant definitions and results to the entire domain would then be routine.

Let $\mathbf{x}$ be such a positive class. From \textsc{4thProp}[$\mathsf{{FR}_{2}^{{D}^{{PC}}}}$] and \textsc{RealNum}[$\mathsf{{FR}_{2}^{{D}^{{PC}}}}$], it immediately follows that:
\begin{equation}
\forall _{\left( \frown \mathbf{x}\right) }z,w,w^{\prime }\exists _{\left(
\frown \mathbf{x}\right) }z^{\prime }\left[ \mathrm{RAT}_{\mathbf{x}}\left[
z,w\right] =\mathrm{RAT}_{\mathbf{x}}\left[ z^{\prime },w^{\prime }\right] %
\right] .
\end{equation}%
This makes it possible to define addition and multiplication as follows: 
\begin{equation}
\forall _{\left( \frown \mathbf{x}\right) }z,w,z^{\prime },w^{\prime
},z^{\prime \prime },w^{\prime \prime }\left[ 
\begin{array}{l}
\mathrm{RAT}_{\mathbf{x}}\left[ z,w\right] +\mathrm{RAT}_{\mathbf{x}}\left[
z^{\prime },w^{\prime }\right] =\mathrm{RAT}_{\mathbf{x}}\left[ z^{\prime
\prime },w^{\prime \prime }\right] \Leftrightarrow \medskip  \\ 
\qquad \quad \forall _{\left( \frown \mathbf{x}\right) }v\left[ 
\begin{array}{l}
\mathrm{RAT}_{\mathbf{x}}\left[ v,w\right] =\mathrm{RAT}_{\mathbf{x}}\left[
z^{\prime },w^{\prime }\right] \Rightarrow \medskip  \\ 
\ \quad \mathrm{RAT}_{\mathbf{x}}\left[ z^{\prime \prime },w^{\prime \prime }%
\right] =\mathrm{RAT}_{\mathbf{x}}\left[ z\sqcup v,w\right] 
\end{array}%
\right] 
\end{array}%
\right] ,  \label{Add}
\end{equation}%
\begin{equation}
\forall _{\left( \frown \mathbf{x}\right) }z,w,z^{\prime },w^{\prime
},z^{\prime \prime },w^{\prime \prime }\left[ 
\begin{array}{l}
\mathrm{RAT}_{\mathbf{x}}\left[ z,w\right] \cdot \mathrm{RAT}_{\mathbf{x}}%
\left[ z^{\prime },w^{\prime }\right] =\mathrm{RAT}_{\mathbf{x}}\left[
z^{\prime \prime },w^{\prime \prime }\right] \Leftrightarrow \medskip  \\ 
\qquad \quad \forall _{\left( \frown \mathbf{x}\right) }v\left[ 
\begin{array}{l}
\mathrm{RAT}_{\mathbf{x}}\left[ v,z\right] =\mathrm{RAT}_{\mathbf{x}}\left[
z^{\prime },w^{\prime }\right] \Rightarrow \medskip  \\ 
\qquad \quad \mathrm{RAT}_{\mathbf{x}}\left[ w^{\prime \prime },v^{\prime
\prime }\right] =\mathrm{RAT}_{\mathbf{x}}\left[ v,w\right] 
\end{array}%
\right] 
\end{array}%
\right] .  \label{A.3}
\end{equation}

From \textsc{4thProp}[$\mathsf{{FR}_{2}^{{D}^{{PC}}}}$] and the closure of a positive class under $\sqcup$, it follows that these operations are total on the ratios over $\mathbf{x}$.
Demonstrating that they satisfy the required conditions relies on standard algebraic and fully predicative arguments.
As an example, let us prove the commutativity of addition. 

Let $\mathbf{z}, \mathbf{w}, \mathbf{z}^{\prime}, \mathbf{w}^{\prime}, \mathbf{z}^{\prime\prime}, \mathbf{w}^{\prime\prime}$ be arbitrary elements of $\mathbf{x}$. From (\ref{Add}), it follows that
\begin{eqnarray*}
\mathrm{RAT}_{\mathbf{x}}\left[ \mathbf{z},\mathbf{w}\right] +\mathrm{RAT}_{%
\mathbf{x}}\left[ \mathbf{z}^{\prime },\mathbf{w}^{\prime }\right]  &=&%
\mathrm{RAT}_{\mathbf{x}}\left[ \mathbf{z}\sqcup \mathbf{v},\mathbf{w}\right]  \\
\mathrm{RAT}_{\mathbf{x}}\left[ \mathbf{z}^{\prime },\mathbf{w}^{\prime }%
\right] +\mathrm{RAT}_{\mathbf{x}}\left[ \mathbf{z},\mathbf{w}\right]  &=&%
\mathrm{RAT}_{\mathbf{x}}\left[ \mathbf{z}^{\prime }\sqcup \mathbf{u},%
\mathbf{w}^{\prime }\right] 
\end{eqnarray*}%
where $\mathbf{v}$ and $\mathbf{u}$ are the elements of $\mathbf{x}$ such that%
\begin{equation*}
\mathrm{RAT}_{\mathbf{x}}\left[ \mathbf{z}^{\prime },\mathbf{w}^{\prime }%
\right] =\mathrm{RAT}_{\mathbf{x}}\left[ \mathbf{v},\mathbf{w}\right] \qquad 
\mathrm{and}\qquad \mathrm{RAT}_{\mathbf{x}}\left[ \mathbf{z},\mathbf{w}%
\right] =\mathrm{RAT}_{\mathbf{x}}\left[ \mathbf{u},\mathbf{w}^{\prime }%
\right] ,
\end{equation*}%
and, by consequence,%
\begin{equation*}
\mathrm{RAT}_{\mathbf{x}}\left[ \mathbf{z},\mathbf{w}\right] +\mathrm{RAT}_{%
\mathbf{x}}\left[ \mathbf{v},\mathbf{w}\right] =\mathrm{RAT}_{\mathbf{x}}%
\left[ \mathbf{z}^{\prime },\mathbf{w}^{\prime }\right] +\mathrm{RAT}_{%
\mathbf{x}}\left[ \mathbf{u},\mathbf{w}^{\prime }\right] .
\end{equation*}%
But from (\ref{Add}), it also follows that%
\begin{equation*}
\begin{array}{c}
\mathrm{RAT}_{\mathbf{x}}\left[ \mathbf{z},\mathbf{w}\right] +\mathrm{RAT}_{%
\mathbf{x}}\left[ \mathbf{v},\mathbf{w}\right] =\mathrm{RAT}_{\mathbf{x}}%
\left[ \mathbf{z}\sqcup \mathbf{v},\mathbf{w}\right] \medskip \\
~~ \mathrm{and}%
~~ \medskip \\ \mathrm{RAT}_{\mathbf{x}}\left[ \mathbf{z}^{\prime },\mathbf{w}%
^{\prime }\right] +\mathrm{RAT}_{\mathbf{x}}\left[ \mathbf{u},\mathbf{w}%
^{\prime }\right] =\mathrm{RAT}_{\mathbf{x}}\left[ \mathbf{z}^{\prime
}\sqcup \mathbf{u},\mathbf{w}^{\prime }\right] 
\end{array},
\end{equation*}%
so that%
\begin{equation*}
\mathrm{RAT}_{\mathbf{x}}\left[ \mathbf{z}\sqcup \mathbf{v},\mathbf{w}\right]=\mathrm{RAT}_{\mathbf{x}}\left[ \mathbf{z}^{\prime }\sqcup \mathbf{u},%
\mathbf{w}^{\prime }\right] .
\end{equation*}

To proceed, we must once again assume the possibility of designating a particular element within $\mathbf{x}$. Let this element be $\mathbf{u}$. The neutral elements for addition and multiplication are, respectively, $\mathrm{RAT}_{\mathbf{x}}\left[ \mathbf{u} \sqcup \mathbf{u}^{-}, \mathbf{u} \right]$ and $\mathrm{RAT}_{\mathbf{x}}\left[ \mathbf{u}, \mathbf{u} \right]$, which, by virtue of {\sc{EUCL}}[$\sf{FR}_{2}^{\sf{D}^{\sf{PC}}}$], are the same ratios as $\mathrm{RAT}_{\mathbf{x}}\left[ z \sqcup z^{-}, w \right]$ and $\mathrm{RAT}_{\mathbf{x}}\left[ z, z \right]$ for any $z$ and $w$ in $\mathbf{x}$.
The additive and multiplicative inverses of any positive ratio $\mathrm{RAT}_{\mathbf{x}}\left[ z, w \right]$ are then $\mathrm{RAT}_{\mathbf{x}}\left[ z^{-}, w \right]$ and $\mathrm{RAT}_{\mathbf{x}}\left[ w, z \right]$, respectively.

What remains is to define the appropriate total order and to show that the semigroup formed by the ratios over $\mathbf{x}$ is Dedekind-complete with respect to it.
This task is as straightforward as possible. 

The order can be defined directly as follows:
\begin{equation}
\forall _{\left( \frown \mathbf{x}\right) }z,w,z^{\prime },w^{\prime },\left[
\begin{array}{l}
\mathrm{RAT}_{\mathbf{x}}\left[ z,w\right] <\mathrm{RAT}_{\mathbf{x}}\left[
z^{\prime },w^{\prime }\right] \Leftrightarrow \medskip  \\ 
\qquad \quad \forall _{\left( \frown \mathbf{x}\right) }v\left[ \left( 
\mathrm{RAT}_{\mathbf{x}}\left[ v,w\right] =\mathrm{RAT}_{\mathbf{x}}\left[
z^{\prime },w^{\prime }\right] \right) \Rightarrow \ <_{\mathbf{x}}\left(
z,v\right) \right] 
\end{array}%
\right] .
\end{equation}%

To prove the Dedekind-completeness of the semigroup, it suffices to define an order isomorphism $f_{[\mathbf{u}]}$ between $\mathbf{x}$ and the semigroup itself.
This can be done straightforwardly as follows:
\begin{equation}
\forall _{\left( \frown \mathbf{x}\right) }z\left[ f_{\left[ \mathbf{u}%
\right] }\left( z\right) =\mathrm{RAT}_{\mathbf{x}}\left[ z,\mathbf{u}\right]
\right] .
\end{equation}%
Proving that%
\begin{equation*}
\forall _{\left( \frown \mathbf{x}\right) }z,z^{\prime }\left[ f_{\left[ 
\mathbf{u}\right] }\left( z\right) <f_{\left[ \mathbf{u}\right] }\left(
z^{\prime }\right) \Leftrightarrow \ <_{\mathbf{x}}\left( z,z^{\prime
}\right) \right] 
\end{equation*}%
is, then, immediate.

\section{Conclusions\label{Conc}}

In \S~\ref{Sect.GP}, I argued that no predicative framework based on second-order logic plus (unrestricted) BLV is adequate for defining the natural numbers and proving that they satisfy the Peano second-order axioms---that is, for interpreting Peano Second-Order Arithmetic. Instead, I demonstrated that---setting aside the issue of whether nonempty positive classes (and domains of magnitudes) exist---$\sf{F}_{2}^{\sf{D}^{\sf{PC}}}$ allows us to: properly define such classes (and domains); prove the existence of the fourth proportional for any nonempty such class (and domain), if any; and, as a direct corollary of this and of the assumption that one can select a designated element from each class, define an order and additive isomorphism between any two such classes (and domains). The addition of a single proper axiom, in the form of the abstraction principle {\sc{EUCL}}[$\sf{FR}_{2}^{\sf{D}^{\sf{PC}}}$], together with the same assumption, also enables to identify the real numbers with the objects that satisfy an appropriate formula, and to prove that these objects form a totally ordered and Dedekind-complete field.
 
This asymmetry might appear surprising. 

One might argue that it is not surprising at all, since ignoring the question of the existence of nonempty positive classes introduces a bias. What cannot be proved in a predicative setting regarding natural numbers is simply the existence of a sequence of objects that satisfy the properties that natural numbers are expected to have---which is precisely what remains unproven about real numbers if the existence of nonempty positive classes is left aside.

This is not correct. Proving the existence of a sequence of objects having the properties that natural numbers are expected to have amounts to proving Peano second-order axioms. By contrast, proving the existence of nonempty positive classes and ratios among them does not amount to proving that these classes and ratios, if any, instantiate the appropriate structures.

Still, I also think that the initial surprise is ultimately unwarranted and should fade in light of the following considerations.
 
There is a crucial difference between the definition of natural numbers and that of domains of magnitudes. The former requires the individual specification of the objects forming the relevant structure, and allows one to prove that each object has a successor only by explicitly defining the successor in terms of its predecessor. The latter, by contrast, requires only the recognition of the extension of the identity relation (as the result of composing any extension belonging to a positival class with its inverse), without the need to specify any additional magnitudes. Even proving the existence of the fourth proportional for nonempty positive classes requires no specification beyond that of the extension of the identity relation. Finally, defining an order and additive isomorphism between any two positive classes does require selecting a designated element from each class---that is, arbitrarily specifying such an element---and this is also necessary to prove that the real numbers, identified with the ratios on a domain of magnitudes, form the expected structure.
 
Once this is done, it becomes straightforward to identify within $\sf{FR}_{2}^{\sf{D}^{\sf{PC}}}$ the natural numbers (or some copies thereof) as particular real numbers, thereby recovering a consistent definition of them. The real zero and the real one can be identified, respectively, as $\mathrm{RAT}_{\mathbf{x}}\left[ \mathbf{u}\sqcup \mathbf{u}^{-},\mathbf{u}\right] $ and $\mathrm{RAT}_{\mathbf{x}}\left[ \mathbf{u},\mathbf{u}\right]$, where $\mathbf{x}$ is any nonempty positive class and $\mathbf{u}$ is the designated element of it. The real two, three, and so on, can then be successively identified respectively as:
$$
\begin{array}{l}
 \mathrm{RAT}_{\mathbf{x}}\left[ \mathbf{u},\mathbf{u}\right] +\mathrm{RAT}_{\mathbf{x}}\left[ \mathbf{u},\mathbf{u}\right]
= \mathrm{RAT}_{\mathbf{x}}\left[ \mathbf{u}\sqcup \mathbf{u},
\mathbf{u}\right] \medskip \\
 \mathrm{RAT}_{\mathbf{x}}\left[ \mathbf{u}\sqcup \mathbf{u},\mathbf{u}\right] + \mathrm{RAT}_{\mathbf{x}}\left[ \mathbf{u},\mathbf{u}\right]
=  \mathrm{RAT}_{\mathbf{x}}\left[\left(\mathbf{u}\sqcup \mathbf{u}\right) \sqcup  \mathbf{u}, \mathbf{u} \right]
\medskip \\
\ldots 
\end{array} ,
$$

This allows us to identify the real nonnegative integers, in general, with the positive ratios of the form $\mathrm{RAT}_{\mathbf{x}}\left[\mathbf{u}',\mathbf{u}\right]$, where $\mathbf{u}'$ is either the extension of the identity relation or a multiple of $\mathbf{u}$---that is, with the objects satisfying the following open formula:
$$
\mathcal{N}_{\mathcal{R}}\left(y\right) =_{abbr.} \exists_{\left( \fged\right)}x
\exists_{\left( \frown x \right)}z,w
\left[
y= \mathrm{RAT}_{x}\left[z,w\right] \wedge 
\left(z= w\sqcup w^- \vee \left(w\right)^{~\ast}_{\left(w\right)}\hspace{-.1cm}\left(z\right)
\right)
\right]
$$

It seems clear that from this identification, induction on the real nonnegative integers follows. Moreover, since a positive class is closed under $\sqcup$, we also trivially have:
$$
\forall y\left[ 
\mathcal{N}_{\mathcal{R}}\left(y\right) \Rightarrow 
\exists_{\left(\fged\right)}x \exists _{\left(\frown x\right)}z,w
\left[\mathrm{RAT}_{x}\left[z,w\right] =y+\mathrm{RAT}_{x}\left[w,w\right]
\right]
\right].
$$

Hence, if the existence of nonempty positive classes is taken to entail the existence of ratios on them, then the successor of a nonnegative integer can be proven to exist. Assuming that nonempty positive classes and the ratios defined on them do exist, it therefore seems clear that natural-number arithmetic can be carried out within $\sf{FR}_{2}^{\sf{D}^{\sf{PC}}}$.

This does not conflict with the decidability of the theory of real closed fields. Tarski's proof of decidability applies to the first-order theory of real closed fields, while $\sf{FR}_{2}^{\sf{D}^{\sf{PC}}}$ includes {\sc{EUCL}}[$\sf{FR}_{2}^{\sf{D}^{\sf{PC}}}$] as a proper axiom---which is not part of this theory---and supports natural-number arithmetic only under strong existential assumptions.

What makes it possible to carry out natural-number arithmetic within $\sf{FR}_{2}^{\sf{D}^{\sf{PC}}}$, then, is not the power of BLV or impredicative comprehension, but rather the strength of {\sc{EUCL}}[$\sf{FR}_{2}^{\sf{D}^{\sf{PC}}}$] combined with those existential assumptions.

This suggests two conclusions:
\begin{description}
\item ~---~The crucial difference between the case of natural numbers and that of magnitudes is not one of cardinality, but rather one of individual specification;
\item ~---~What enables individual specification in the case of real numbers is not impredicative comprehension, but the strength of genuine mathematical assumptions such as {\sc{EUCL}}[$\sf{FR}_{2}^{\sf{D}^{\sf{PC}}}$], the assumption that there exists a nonempty positive class and ratios on it, and the possibility of arbitrarily selecting both such a class and one of its elements.
\end{description}

\noindent \textit{Acnowledgements} --- The results presented in this paper result from many discussions with several colleagues and students. Among them, I please to thanks, in particular, Francesca Boccuni, Jean Dhombres, Robert May, Mario Piazza, Marcus Rossberg, Andrea Sereni, Daniele Struppa, and all my colleagues of the MPP Graduate Program at Chapman University. I'm also indebted with the acute critical remarks of two anonymous referees of two previous versions of the paper. The research bringing to this paper has been generously supported by the Kennedy Chair of Philosophy at Chapman University, which I have the honor to hold.


\end{document}